\documentclass[10pt,a4paper]{article}

\newcommand{\PaperSideMargin}{25mm}
\newcommand{\PaperTopMargin}{25mm}
\newcommand{\PaperBottomMargin}{25mm}
\newcommand{\PaperLineStretch}{1.00}
\usepackage[left=\PaperSideMargin,right=\PaperSideMargin,
  top=\PaperTopMargin,bottom=\PaperBottomMargin,footskip=10mm]{geometry}
\usepackage[T1]{fontenc}
\usepackage{lmodern}
\usepackage{microtype}
\usepackage{amsmath,amssymb,amsthm,mathtools}
\usepackage{graphicx,booktabs}
\usepackage{aliascnt}
\usepackage[hidelinks]{hyperref}
\usepackage[nameinlink,capitalize,noabbrev]{cleveref}
\usepackage{mathrsfs,bm,enumitem,array,xcolor}
\allowdisplaybreaks
\setlist[itemize]{leftmargin=2em,itemsep=2pt,topsep=3pt}
\setlist[enumerate]{leftmargin=2.2em,itemsep=2pt,topsep=3pt}
\numberwithin{equation}{section}

\hypersetup{
  bookmarksdepth=2,
  pdfauthor={Jianfeng Hou and Yixiao Zhang},
  pdftitle={Resolutions of random designs and regular hypergraphs},
  pdfkeywords={Steiner systems, Latin hypercubes, orthogonal arrays, 1-factorizations, Dirac conditions}
}

\newtheorem{theorem}{Theorem}[section]
\newaliascnt{lemma}{theorem}
\newtheorem{lemma}[lemma]{Lemma}
\aliascntresetthe{lemma}
\crefname{lemma}{Lemma}{Lemmas}
\newaliascnt{proposition}{theorem}
\newtheorem{proposition}[proposition]{Proposition}
\aliascntresetthe{proposition}
\crefname{proposition}{Proposition}{Propositions}
\newaliascnt{corollary}{theorem}
\newtheorem{corollary}[corollary]{Corollary}
\aliascntresetthe{corollary}
\crefname{corollary}{Corollary}{Corollaries}
\newaliascnt{claim}{theorem}

\aliascntresetthe{claim}
\crefname{claim}{Claim}{Claims}
\newaliascnt{conjecture}{theorem}

\aliascntresetthe{conjecture}
\crefname{conjecture}{Conjecture}{Conjectures}
\theoremstyle{definition}
\newaliascnt{definition}{theorem}
\newtheorem{definition}[definition]{Definition}
\aliascntresetthe{definition}
\crefname{definition}{Definition}{Definitions}
\newaliascnt{remark}{theorem}
\newtheorem{remark}[remark]{Remark}
\aliascntresetthe{remark}
\crefname{remark}{Remark}{Remarks}
\newaliascnt{example}{theorem}

\aliascntresetthe{example}
\crefname{example}{Example}{Examples}
\newaliascnt{condition}{theorem}

\aliascntresetthe{condition}
\crefname{condition}{Condition}{Conditions}

\newcommand{\eps}{\varepsilon}
\newcommand{\1}{\mathbf 1}
\newcommand{\cH}{\mathcal H}
\newcommand{\cT}{\mathcal T}
\newcommand{\cR}{\mathcal R}
\newcommand{\cB}{\mathcal B}
\newcommand{\cI}{\mathcal I}
\newcommand{\cK}{\mathcal K}

\newcommand{\cF}{\mathcal F}
\newcommand{\cP}{\mathcal P}
\newcommand{\cW}{\mathcal W}
\newcommand{\cA}{\mathcal A}
\newcommand{\cC}{\mathcal C}

\newcommand{\cG}{\mathcal G}

\newcommand{\cO}{\mathcal O}
\newcommand{\cQ}{\mathcal Q}

\newcommand{\R}{\mathbb R}
\newcommand{\N}{\mathbb N}
\newcommand{\Prb}{\mathbb P}
\newcommand{\E}{\mathbb E}

\newcommand{\im}{\operatorname{im}}
\newcommand{\core}{\operatorname{core}}

\newcommand{\PM}{\operatorname{PM}}

\newcommand{\abexp}{\operatorname{ab}}

\newcommand{\dotcup}{\mathbin{\dot\cup}}

\makeatletter
\renewcommand{\@maketitle}{%
  \newpage
  \null%
  \begin{center}%
    {\Large\bfseries\@title\par}%
    \vskip 1.8em
    {\begin{tabular}[t]{c}\@author\end{tabular}\par}%
    \ifx\@date\@empty\else\vskip 1.2em{\small\@date\par}\fi
  \end{center}%
  \par\vspace{0.4em}%
}
\makeatother

\newcommand{\AuthorNote}[3]{%
  \thanks{#1. Email: \href{mailto:#2}{\nolinkurl{#2}}. #3}%
}
\newcommand{\keywords}[1]{%
  \par\smallskip\noindent\textbf{Keywords:} #1%
}

\title{Resolutions of random designs and regular hypergraphs}
\author{%
  Jianfeng~Hou\AuthorNote
    {Center for Discrete Mathematics, Fuzhou University, Fuzhou, China}
    {jfhou@fzu.edu.cn}
    {Supported by the National Key R\&D Program of China (No.~2023YFA1010202).}%
  \and
  Yixiao~Zhang\AuthorNote
    {Center for Discrete Mathematics, Fuzhou University, Fuzhou, China}
    {fzuzyx@gmail.com}{}%
}
\date{\today}

\begin{document}
\maketitle

\begin{abstract}
A resolution of a hypergraph is a partition of its edge set into perfect
matchings. We give a general criterion for a regular $k$-uniform hypergraph
to admit a resolution. Under the same assumptions, we also obtain an
asymptotically sharp lower bound on the number of resolutions. Our results
have the following applications.
\begin{enumerate}[label=\textup{(\roman*)},parsep=0pt]
\item For fixed $2\le t<k<2t$, almost every Steiner system $S(t,k,n)$
is resolvable as $n$ tends to infinity through admissible multiples of $k$.
In particular, almost every Steiner triple system of order
$n\equiv3\pmod6$ is resolvable, proving a conjecture of Ferber and
Kwan~\cite{FerberKwan}.

\item For the same $t$ and $k$, a uniformly random orthogonal array
$\operatorname{OA}(q^t,k,q,t)$ decomposes into $q^{t-1}$ transversals
with high probability. This extends the result of Bowtell and
Montgomery~\cite{BowtellMontgomery} on Latin squares to Latin hypercubes
and more general orthogonal arrays.

\item For fixed $1\le\ell<k$, we give asymptotically sharp Dirac conditions
for the resolvability of regular $k$-uniform hypergraphs in terms of the
minimum $\ell$-degree and the minimum positive $\ell$-degree. We also
treat the balanced $k$-partite case. These results answer a question of
Cheng, Glock and Lane~\cite{ChengGlockLane} and confirm their conjecture
on $1$-factorizations of regular $k$-partite hypergraphs.

\item In each case, our lower bound on the number of resolutions matches
the entropy upper bound of Dai, Divoux and Kelly~\cite{DaiDivouxKelly}
up to a factor of $\exp(o(m))$, where $m$ is the number of edges. This
confirms the counting conjecture of Cheng, Glock and
Lane~\cite{ChengGlockLane} for Dirac hypergraphs and answers two questions
of Tang and Zhao~\cite{TangZhao} on random Steiner triple systems and
Latin squares.
\end{enumerate}
\end{abstract}

\section{Introduction}\label{sec:introduction}

A \emph{perfect matching} in a hypergraph $H$ is a collection of pairwise
disjoint edges covering $V(H)$. A partition of $E(H)$ into perfect
matchings is called a \emph{resolution} or a \emph{$1$-factorization}
of $H$. We say that $H$ is \emph{resolvable} if it admits a resolution.
If a nonempty $k$-uniform hypergraph $H$ on $n$ vertices is resolvable,
then $H$ is regular and $k\mid n$. A classical theorem
of Baranyai~\cite{Baranyai} states that the complete $k$-uniform
hypergraph $K_n^{(k)}$ is resolvable whenever $k\mid n$.

Let $H$ be a $d$-regular $k$-uniform hypergraph on $n$ vertices with
$d>0$ and $k\mid n$. When does $H$ admit a resolution? How many
resolutions does it have? Write $e(H)=|E(H)|=nd/k$ and let $R(H)$
denote the number of unordered resolutions of $H$. Each resolution
consists of $d$ perfect matchings of size $n/k$. Labelling them with
the colours in $[d]$ gives a proper $d$-edge-colouring. Conversely,
in any such colouring each colour appears exactly once at each vertex.
Thus $H$ has exactly $d!R(H)$ proper $d$-edge-colourings.

For fixed $k$, the entropy bound of Dai, Divoux and
Kelly~\cite{DaiDivouxKelly} gives
\[
 R(H)\le \left((1+o(1))\frac{d}{\mathrm e^k}\right)^{e(H)}
\]
whenever $d\to\infty$ and every pair of vertices lies in $o(d)$ edges.
We give a general criterion for resolvability and prove a matching
lower bound. Under the degree, incidence and exchange conditions in
\cref{subsec:main-results}, \cref{thm:deterministic-main,thm:deterministic-counting}
give
\begin{equation}\label{eq:intro-resolution-count}
 R(H)>0\qquad\text{and}\qquad
 \log R(H)=e(H)\bigl(\log d-k+o(1)\bigr).
\end{equation}
We present three applications of this criterion.

\subsection{Steiner systems}\label{subsec:intro-steiner}

A \emph{Steiner system} $S(t,k,n)$ is a collection of $k$-subsets
of an $n$-element set such that every $t$-subset lies in exactly one
member of the collection. Its members are called \emph{blocks}.
Counting the blocks containing a fixed $i$-set gives the necessary
divisibility conditions
\begin{equation}\label{eq:design-divisibility-intro}
 \binom{k-i}{t-i}\mid\binom{n-i}{t-i}\qquad(0\le i<t).
\end{equation}
We call $n$ \emph{admissible} if it satisfies
\eqref{eq:design-divisibility-intro}. A resolution also requires
$k\mid n$.

A Steiner triple system of order $n$, denoted by $\mathrm{STS}(n)$,
is an $S(2,3,n)$. Kirkman's schoolgirl problem asks for a resolvable
$\mathrm{STS}(15)$. Ray-Chaudhuri and Wilson~\cite{RayChaudhuriWilson}
proved that a resolvable $\mathrm{STS}(n)$ exists for every
$n\equiv3\pmod6$.

For such $n$, Kwan~\cite{KwanSTS} proved that almost every
$\mathrm{STS}(n)$ has a perfect matching. Ferber and Kwan~\cite{FerberKwan}
proved that almost every $\mathrm{STS}(n)$ contains $(1/2-o(1))n$
edge-disjoint perfect matchings. They conjectured that almost every
such system decomposes into $(n-1)/2$ perfect matchings.
Tang and Zhao~\cite[Section~8]{TangZhao} further asked whether almost
every $\mathrm{STS}(n)$ has at least
$((1-o(1))n/(2\mathrm e^3))^{n^2/6}$ resolutions.

Our first result concerns uniformly random Steiner systems. Throughout
the paper, all points, coordinates and symbols are labelled.

\begin{theorem}\label{thm:intro-steiner}
Fix $2\le t<k<2t$. Let $n$ tend to infinity through admissible multiples
of $k$, and let $H$ be a uniformly random $S(t,k,n)$. With probability
$1-o(1)$, $H$ is resolvable and
\[
 R(H)=\left((1+o(1))\frac{d}{\mathrm e^k}\right)^{nd/k},
 \qquad d=\frac{\binom{n-1}{t-1}}{\binom{k-1}{t-1}}.
\]
\end{theorem}

The case $(t,k)=(2,3)$ confirms the conjecture of Ferber and
Kwan~\cite[Conjecture~1.1]{FerberKwan} and answers the question of
Tang and Zhao~\cite[Section~8]{TangZhao}.

\begin{corollary}\label{cor:STS}
Let $H$ be a uniformly random Steiner triple system of order
$n\equiv3\pmod6$. With probability $1-o(1)$, $H$ is resolvable and
\[
 R(H)=\left((1+o(1))\frac{n}{2\mathrm e^3}\right)^{n^2/6}.
\]
\end{corollary}

The case $(t,k)=(3,4)$ gives the corresponding result for Steiner
quadruple systems of order $n\equiv4,8\pmod{12}$ (see \cref{cor:SQS}).

\subsection{Latin squares and orthogonal arrays}\label{subsec:intro-arrays}

A \emph{Latin square} of order $q$ is a $q\times q$ array in which
each symbol in $[q]$ occurs exactly once in each row and each column.
A \emph{partial transversal} is a set of cells no two of which share
a row, a column or a symbol. A \emph{transversal} is a partial
transversal of size $q$. Two Latin squares are \emph{orthogonal}
if each ordered pair of symbols occurs exactly once when the two
squares are superimposed.

A Latin square $L$ has an orthogonal mate if and only if it decomposes
into $q$ transversals. Indeed, the cells carrying a given symbol in
the mate form a transversal of $L$. Conversely, assigning distinct
symbols to the transversals in a decomposition gives an orthogonal
mate. Thus $L$ has exactly $q!R(L)$ orthogonal mates, where $R(L)$
counts unordered decompositions of $L$ into transversals.

Bowtell and Montgomery~\cite{BowtellMontgomery} proved that almost
every Latin square decomposes into transversals. The bound of
Boyadzhiyska, Das and Szab\'o~\cite[Corollary~1]{BoyadzhiyskaDasSzabo}
on the number of orthogonal mates gives
\[
 R(L)\le\left((1+o(1))\frac{q}{\mathrm e^3}\right)^{q^2}
\]
for every Latin square $L$ of order $q$. Tang and
Zhao~\cite[Section~8]{TangZhao} asked whether the corresponding
lower bound holds for almost every Latin square.

We view a Latin square as the set of triples $(i,j,L(i,j))$ with
$i,j\in[q]$. Its projection onto any two coordinates is a bijection
onto $[q]^2$. More generally, an \emph{index-one orthogonal array}
$\operatorname{OA}(q^t,k,q,t)$ is a set of $q^t$ words in $[q]^k$
whose projection onto any $t$ coordinates is a bijection onto $[q]^t$.
A transversal consists of $q$ words in which each symbol occurs once
in each coordinate. Identify each word $(x_1,\ldots,x_k)$ with the
edge $\{(1,x_1),\ldots,(k,x_k)\}$. The resulting $k$-partite
$k$-uniform hypergraph is $q^{t-1}$-regular, and its perfect matchings
are precisely the transversals of the array.

When $k=t+1$, each axis-parallel line in $[q]^{t+1}$ contains
exactly one word of the array. These arrays are called
\emph{$t$-dimensional permutations} or \emph{Latin hypercubes}.
The following theorem extends the result of Bowtell and
Montgomery~\cite{BowtellMontgomery} to Latin hypercubes and, more
generally, to index-one orthogonal arrays with $2\le t<k<2t$.

\begin{theorem}\label{thm:oa-main}\label{thm:intro-oa}\label{thm:intro-permutation}
Fix $2\le t<k<2t$. An $\operatorname{OA}(q^t,k,q,t)$ exists for every
sufficiently large $q$. Let $H$ be such an array chosen uniformly
at random. With probability $1-o(1)$, $H$ decomposes into $q^{t-1}$
transversals and
\begin{equation}\label{eq:oa-resolution-count}
 R(H)=\left((1+o(1))\frac{q^{t-1}}{\mathrm e^k}\right)^{q^t}.
\end{equation}
\end{theorem}

Taking $k=t+1$ gives the following corollary. The case $t=2$
answers the counting question of Tang and Zhao~\cite[Section~8]{TangZhao}.

\begin{corollary}\label{cor:Latin}
Fix $t\ge2$ and let $H$ be a uniformly random $t$-dimensional Latin
hypercube of order $q$. With probability $1-o(1)$, $H$ decomposes into
$q^{t-1}$ transversals and
\[
 R(H)=\left((1+o(1))\frac{q^{t-1}}{\mathrm e^{t+1}}\right)^{q^t}.
\]
In particular, if $L$ is a uniformly random Latin square of order $q$,
then with probability $1-o(1)$,
\[
 R(L)=\left((1+o(1))\frac{q}{\mathrm e^3}\right)^{q^2}.
\]
\end{corollary}

Tang and Zhao~\cite[Section~8]{TangZhao} also asked whether deleting
any one cell of any sufficiently large Latin square of order $q$
leaves a partition into $q+1$ partial transversals of size $q-1$.
We prove that almost every Latin square has this property for every
choice of the deleted cell (see \cref{cor:latin-delete-cell}).

\subsection{Dirac conditions for regular hypergraphs}\label{subsec:intro-dirac}

We next consider minimum degree conditions for a resolution in a
regular $k$-uniform hypergraph. For graphs, Ferber, Jain and
Sudakov~\cite{FerberJainSudakov} proved that, for every fixed
$\eps>0$, every $d$-regular graph on an even number $N$ of vertices
with $d\ge(1/2+\eps)N$ has at least
$((1-o(1))d/\mathrm e^2)^{Nd/2}$ distinct $1$-factorizations.

For a set $S\subseteq V(H)$, let $d_H(S)$ denote the number of edges
of $H$ containing $S$. For $1\le\ell<k$, the \emph{minimum $\ell$-degree}
and the \emph{minimum positive $\ell$-degree} of $H$ are
\[
 \delta_\ell(H)=\min_{S\in\binom{V(H)}\ell}d_H(S),
 \qquad
 \delta_\ell^+(H)=\min_{\substack{S\in\binom{V(H)}\ell\\d_H(S)>0}}d_H(S).
\]
For $\ell=k-1$ these are the minimum codegree and the minimum positive
codegree, respectively. For results on minimum positive codegree
conditions for a perfect matching in hypergraphs without isolated
vertices, see Halfpap and Magnan~\cite{HalfpapMagnan} and Mycroft
and Z\'arate-Guer\'en~\cite{MycroftZarateGueren}.

Cheng, Glock and Lane~\cite{ChengGlockLane} proved that, for fixed
$k\ge3$ and $\eps>0$, every regular $k$-uniform hypergraph $H$ on
$N$ vertices with $k\mid N$ and $\delta_{k-1}(H)\ge(1/2+\eps)N$
is resolvable for all sufficiently large $N$. They asked for the
asymptotic minimum $\ell$-degree threshold for resolvability
and conjectured a formula for the number of resolutions under
their codegree condition.

Our next result extends their existence theorem to the minimum
positive $\ell$-degree and determines the number of resolutions
up to a factor of $\exp(o(e(H)))$.

\begin{theorem}\label{thm:dirac-main}
Fix $k\ge2$, $1\le\ell<k$ and $0<\eps<1/2$. Let $N$ be sufficiently
large with $k\mid N$, and let $H$ be a simple $d$-regular $k$-uniform
hypergraph on $N$ vertices with $d>0$. If
\begin{equation}\label{eq:positive-dirac-nonpartite}
 \delta_\ell^+(H)\ge(1/2+\eps)\binom{N-\ell}{k-\ell},
\end{equation}
then $H$ is resolvable and, uniformly over all such $H$,
\begin{equation}\label{eq:dirac-count-nonpartite}
 R(H)=\left((1+o(1))\frac{d}{\mathrm e^k}\right)^{Nd/k}.
\end{equation}
\end{theorem}

Since $\delta_\ell^+(H)\ge\delta_\ell(H)$, both conclusions hold
with $\delta_\ell(H)$ in place of $\delta_\ell^+(H)$. In particular,
the case $\ell=k-1$ of \cref{thm:dirac-main} confirms the counting
conjecture of Cheng, Glock and Lane~\cite[Conjecture~50]{ChengGlockLane}.

For $k\mid N$, let $\delta(N,k,\ell)$ be the least nonnegative integer
$a$ such that every simple regular $k$-uniform hypergraph $H$ on $N$
vertices with $\delta_\ell(H)\ge a$ is resolvable. By \cref{thm:dirac-main}
and the constructions in \cref{prop:dirac-sharpness},
\begin{equation}\label{eq:cgl-problem45-answer}
 \limsup_{\substack{N\to\infty\\k\mid N}}
 \frac{\delta(N,k,\ell)}{\binom{N}{k-\ell}}=\frac12,
\end{equation}
answering a question of Cheng, Glock and Lane~\cite[Problem~45]{ChengGlockLane}.

In a $k$-partite hypergraph, a set is \emph{crossing} if it meets each
part at most once. Write $\delta'_\ell(H)$ and
$\delta_\ell^{\prime+}(H)$ for the corresponding minima over crossing
$\ell$-sets. Cheng, Glock and Lane~\cite{ChengGlockLane}
also conjectured that $\delta'_{k-1}(H)\ge(1/2+\eps)n$ suffices for
a resolution in a regular $k$-partite $k$-uniform hypergraph with
$n$ vertices in each part, for fixed $\eps>0$ and sufficiently large $n$.
We prove the following partite version of \cref{thm:dirac-main}.

\begin{theorem}\label{thm:dirac-partite}
Fix $k\ge2$, $1\le\ell<k$ and $0<\eps<1/2$. Let $n$ be sufficiently
large and let $H$ be a simple $d$-regular $k$-partite $k$-uniform
hypergraph with $n$ vertices in each part and $d>0$. If
\begin{equation}\label{eq:positive-dirac-partite}
 \delta_\ell^{\prime+}(H)\ge(1/2+\eps)n^{k-\ell},
\end{equation}
then $H$ is resolvable and, uniformly over all such $H$,
\begin{equation}\label{eq:dirac-count-partite}
 R(H)=\left((1+o(1))\frac{d}{\mathrm e^k}\right)^{nd}.
\end{equation}
\end{theorem}

Again, both conclusions hold with $\delta'_\ell(H)$ in place of
$\delta_\ell^{\prime+}(H)$. For $\ell=k-1$, this confirms the
partite conjecture of Cheng, Glock and Lane~\cite[Conjecture~49]{ChengGlockLane}.
For both notions of degree the constant $1/2$ is asymptotically sharp
in \cref{thm:dirac-main} and, for $k\ge3$, in
\cref{thm:dirac-partite} (see \cref{prop:dirac-sharpness}).

\subsection{Outline of the proof}\label{subsec:proof-overview}

We outline the proof of \eqref{eq:intro-resolution-count}. We allow a
partition of $V(H)$ such that each edge meets each part in a prescribed
number of vertices. We take one part for Steiner systems and one part
per coordinate for orthogonal arrays.

We view the $d$ perfect matchings as labelled rows. In
\cref{sec:installation} we reserve edges and positions in the rows
and install \emph{switches}. A switch uses two matchings in different
rows with vertex sets $U\cup\{x\}$ and $U\cup\{y\}$, where $x,y$
lie in the same part and $x,y\notin U$. Exchanging them transfers an
incidence from $x$ to $y$ in one row and from $y$ to $x$ in the other.

In \cref{sec:completion} we prove \cref{prop:completion-interface}.
Using the reserves and switches, we can complete any allowed partial
assignment with few vacancies per row and few unassigned edges at each
vertex, keeping each assigned edge in its row.

To find such an assignment, we form an auxiliary hypergraph. For
each allowed assignment of an edge $e$ to row $i$, we add the edge
$\{e\}\cup\{(i,v):v\in e\}$. Using the right inverse in \emph{(H2)},
we construct a fractional perfect matching on the allowed assignments.
We use it to sparsify the auxiliary hypergraph and then apply a weighted
matching theorem. This proves \cref{thm:deterministic-main}.

In \cref{sec:counting} we run a random greedy matching process on
a fresh sparsification. We bound the probability of each good prefix
and extend it by the preceding argument. A labelled resolution fixes
the row of each of the $M$ available edges. Hence at most
$(M)_m=M!/(M-m)!$ ordered prefixes of length $m$ give the same
labelled resolution. We divide by $d!$ to remove the labels.

For random designs we use the block-removal process to find the
pairs of matchings needed for the switches. For each pair $x,y$ in
the same part, we choose the blocks through $x$ and $y$ early and
pack the remaining blocks later. In
\cref{sec:random-framework} we compare completion counts for typical
prefixes to transfer these packings to the uniform model. In
\cref{sec:design-applications} we use a common template to prove
\cref{thm:intro-steiner,thm:oa-main}.

In \cref{sec:dirac-applications} we prove
\cref{thm:dirac-main,thm:dirac-partite}. For each pair $x,y$ in the
same part, we find many vertices $z$ such that the pairs $\{x,z\}$
and $\{y,z\}$ both have large common links. These give four-edge switches.
\Cref{sec:short-corollaries} gives further applications.

\section{Preliminaries and main results}\label{sec:framework}

\subsection{Notation and definitions}\label{subsec:notation}

Fix a number of parts $r$ and a profile $\bm\kappa$ with
\[
 r\ge1,
 \qquad
 \bm\kappa=(\kappa_1,\dots,\kappa_r)\in\N^r,
 \qquad
 k=\sum_{a=1}^r\kappa_a\ge2.
\]
For a positive integer $q$, let
\[
 V=V_1\dot\cup\cdots\dot\cup V_r,
 \qquad
 |V_a|=\kappa_a q.
\]
A $k$-uniform hypergraph $H$ on $V$ has \emph{profile $\bm\kappa$} if
\[
 |e\cap V_a|=\kappa_a
 \qquad(e\in E(H),\ a\in[r]).
\]
A set is \emph{crossing} if it meets each part at most once.
Throughout the deterministic argument $H$ is simple and $d$-regular.
Counting incidences on the $kq$ vertices gives
\begin{equation}\label{eq:edges-qD}
 e(H)=qd.
\end{equation}
Every perfect matching has $q$ edges, so every resolution consists of
$d$ perfect matchings.

As $q\to\infty$ we keep the profile, constants and finite templates
fixed. The estimates are uniform over all hosts and admissible
remainders. We write $a\ll b$ or $b\gg a$ if $a=o(b)$. Logarithms
are natural unless otherwise specified.

For $S\subseteq V$, let $d_H(S)$ count the edges containing $S$ and
put $\Delta_j(H)=\max_{|S|=j}d_H(S)$. Sets incompatible with the
profile have degree zero. We often identify a hypergraph with its
edge set. Write $C_H$ for the point-edge incidence matrix of $H$, so
\[
 C_H\in\{0,1\}^{V\times E(H)}.
\]
The profile determines the subspace
\begin{equation}\label{eq:profile-space}
 \cW_{\bm\kappa}
 =
 \left\{
 y\in\R^V:
 \frac1{\kappa_a}\sum_{v\in V_a}y(v)
 \text{ is independent of }a
 \right\}.
\end{equation}
Every column of $C_H$ belongs to $\cW_{\bm\kappa}$.

To correct two rows without changing their sizes, we use the
following pair of matchings.

\begin{definition}[Rooted transporter]\label{def:rooted-transporter}
Let $x\ne y$ lie in the same part. A rooted transporter from $x$ to $y$ is a quadruple
\[
 \cT=(\cR,\cB;x,y)
\]
where $\cR,\cB\subseteq E(H)$ are edge-disjoint matchings of equal size with
\begin{equation}\label{eq:transporter-degree-difference}
 d_{\cR}-d_{\cB}=\1_x-\1_y.
\end{equation}
The unique edge of $\cR$ containing $x$ and the unique edge of $\cB$
containing $y$ are the root edges. Write $\core(\cT)$ for the set of
all other edges. The internal vertices are the vertices covered by
the two matchings other than $x$ and $y$.
\end{definition}

Both matchings cover each internal vertex exactly once. Exchanging
$\cR$ in one row for $\cB$ in another transfers one incidence from
$x$ to $y$ in the first row and from $y$ to $x$ in the second.
All other degrees are unchanged.

\subsection{Main results}\label{subsec:main-results}

We impose four conditions on $H$.

\medskip
\noindent\textbf{(H1$^+$) Degree and codegree bounds.}
There are constants $c_0,L>0$ such that
\begin{equation}\label{eq:H1-degree}
 c_0q\le d\le q^L
\end{equation}
and, for every $S\subseteq V$ with $2\le |S|\le k$,
\begin{equation}\label{eq:H1-codegree}
 d_H(S)\le L\max\left\{1,\frac{d}{q^{|S|-1}}\right\}.
\end{equation}

\medskip
\noindent\textbf{(H2) Incidence right inverse.}
We have
\begin{equation}\label{eq:H2-image}
 \im C_H=\cW_{\bm\kappa},
\end{equation}
and there is a linear right inverse
\[
 R_H:\cW_{\bm\kappa}\longrightarrow\R^{E(H)}
\]
such that
\begin{equation}\label{eq:H2-right-inverse}
 C_HR_Hy=y,
 \qquad
 \|R_Hy\|_\infty\le \frac{L}{d}\|y\|_\infty.
\end{equation}

\medskip
\noindent\textbf{(H3) Bounded transporters.}
There is $h\in\N$ such that every transporter used below has at most $h$ edges and at most $h$ internal vertices.

\medskip
\noindent\textbf{(H4) Packed rooted transporters.}
For some constant $c>0$ and every ordered pair of distinct points
$x,y$ in the same part, there is a family $\mathfrak T(x,y)$ of
rooted transporters in $H$ from $x$ to $y$ such that, for all
$e\in E(H)$ and $z\in V$,
\begin{align}
 |\mathfrak T(x,y)|&\ge cqd,\label{eq:H4-size}\\
 \#\{T\in\mathfrak T(x,y):e\in\core(T)\}&\le1,\label{eq:H4-core}\\
 \#\{T\in\mathfrak T(x,y):z\text{ is internal in }T\}&\le Ld,\label{eq:H4-internal}\\
 \#\{T\in\mathfrak T(x,y):e\text{ is a root edge of }T\}&\le Lq.
 \label{eq:H4-root}
\end{align}

In fact, \emph{(H4)} alone allows us to bound the size of the
transporters. Fix a pair of roots. By \eqref{eq:H4-core},
\[
 \sum_{T\in\mathfrak T(x,y)}|\core(T)|\le e(H)=qd.
\]
With $b_0=\lceil2/c\rceil$, fewer than $cqd/2$ transporters have
more than $b_0$ core edges. Discard these. Each remaining transporter
has at most $b_0+2$ edges and hence at most $k(b_0+2)$ internal
vertices. The three upper bounds in \emph{(H4)} still hold, so we
may replace $c$ by $c/2$ and $h$ by $\max\{h,k(b_0+2)\}$ before
choosing the auxiliary parameters.

\begin{theorem}\label{thm:deterministic-main}
Fix $r,\bm\kappa,c_0,L,c,h$. There is a $q_0$ such that every simple
$d$-regular hypergraph of profile $\bm\kappa$ with $q\ge q_0$ that
satisfies \emph{(H1$^+$)--(H4)} admits a decomposition
\[
 E(H)=M_1\dot\cup\cdots\dot\cup M_d
\]
into perfect matchings.
\end{theorem}

\begin{theorem}\label{thm:deterministic-counting}
Fix the parameters in \cref{thm:deterministic-main}. For a simple $d$-regular hypergraph $H$ of profile $\bm\kappa$ satisfying \emph{(H1$^+$)--(H4)}, let $R(H)$ count its unordered resolutions. Then, as $q\to\infty$,
\[
 \log R(H)=qd\bigl(\log d-k+o(1)\bigr).
\]
The error is uniform over all such $H$. Equivalently,
$R(H)=((1+o(1))d/\mathrm e^k)^{qd}$.
\end{theorem}

Both proofs use the same completion result.

We construct the $d$ perfect matchings as labelled rows. We first
reserve edges and row positions and install the switches for the
last step. We call these choices the \emph{setup}. They determine
the set $Q$ of bulk edges and the set $X_i$ of available positions
in row $i$. An assignment $(e,i)$ is allowed if $e\in Q$ and
$e\subseteq X_i$. A matching of allowed assignments uses each bulk
edge at most once and assigns pairwise disjoint edges to each row.

The setup is fixed before we choose the partial assignment.

\begin{proposition}\label{prop:completion-interface}
Under the hypotheses of \cref{thm:deterministic-main}, for all
sufficiently large $q$ there is a single setup for $H$ as in
\cref{sec:installation},
with edge reserve $E_0$,
row reserves $R_i$ and installed row graphs $A_i$.
Put $A=\bigcup_i A_i$ and $Q=H\setminus(A\cup E_0)$.
The available positions in row $i$ are
$X_i=\{v\in V:d_{A_i}(v)=0\}\setminus R_i$. At each vertex the number
of available positions across the rows equals its degree in $Q$.
In each row the positions have the original part proportions, as in
\eqref{eq:token-physical-identity} and \eqref{eq:surviving-profile}.
Set $\beta=q^{-1/(6400(k+1)^2)}$.

Given any matching of allowed assignments, let $P_i\subseteq Q$ be
the edges assigned to row $i$. Write $F_i=X_i\setminus V(P_i)$ for the
unfilled positions in that row and $\mathcal L=Q\setminus\dotcup_i P_i$ for the
unassigned edges. If
\[
 |F_i\cap V_a|=\kappa_a f_i\quad(a\in[r]),\qquad
 f_i\in\{0,\ldots,\lfloor\beta q\rfloor\},\qquad
 \Delta(\mathcal L)\le\beta d,\qquad \sum_i\mathbf1_{F_i}=d_{\mathcal L},
\]
then there is a labelled resolution $(M_i)_{i\in[d]}$ of $H$ with $P_i\subseteq M_i$ for every $i$. The setup is fixed before any such matching is chosen.
\end{proposition}

\subsection{Probabilistic tools}\label{subsec:probabilistic-tools}

We use the following concentration bound for the reserves and for
random prefixes of complete designs.

\begin{lemma}\label{lem:dependency-chernoff}
Let $X=\sum_{\alpha\in\cI}X_\alpha$, where the $X_\alpha$ are Bernoulli
variables defined on independent coordinates. Join two variables whose
coordinate sets intersect. If this graph has maximum degree at most
$\Delta$ and $\mu=\E X$, then for $0<\eps\le1$,
\[
 \Prb(|X-\mu|>\eps\mu)
 \le
 2\exp\left(-\frac{c\eps^2\mu}{\Delta+1}\right)
\]
for an absolute constant $c>0$.
\end{lemma}

\begin{proof}
Colour the dependency graph properly with $s=\Delta+1$ colours, allowing
empty classes. Let $X_j$ be the sum of the independent variables in
class $j$. H\"older's inequality gives
\[
 \E e^{\lambda X}
 \le
 \prod_{j=1}^s(\E e^{s\lambda X_j})^{1/s}
 \le
 \exp\left(\frac\mu s(e^{s\lambda}-1)\right).
\]
Optimising over $\lambda>0$ and $\lambda<0$ gives the upper and
lower tails, respectively. In particular, the lower tail is at
most $\exp(-\eps^2\mu/(2s))$.
\end{proof}

The next lemma tracks degrees in the greedy matching process in
\cref{sec:counting} and common neighbourhoods in the block-removal
process in \cref{sec:random-framework}.

\begin{lemma}\label{lem:decreasing-counts}
Let $0\le m\le T<N$ and put $p_i=1-i/N$ for $m\le i\le T$.
Suppose $p_m$ is bounded away from zero. Each of a finite collection of counts
$Y$ has target $y_i=np_i^s$, where $1\le s\le h$ for fixed $h$ and
$n=O(N)$ may depend on the count. Set $e_i=\eta p_i^{-C}=o(1)$
uniformly, with $(Np_i)^{-1}=o(e_i)$ and $\eta>0$.
Initially $|Y_m-y_m|\le e_m y_m/2$.

While all active counts satisfy $|Y_i-y_i|\le e_i y_i$, assume a
next step is possible for $i<T$. Given the history, a count may
retire at this step with probability $O(1/(Np_i))$. Its loss $L_i$,
defined to be zero on retirement, lies in $[0,O(1)]$ and satisfies
\[
 \E[L_i\mid\mathcal F_i]=\frac{sY_i}{Np_i}
        +O(e_i n p_i^{s-1}/N).
\]
If the implicit constants are independent of $C$, then for sufficiently
large fixed $C$ the probability of any violation is at most
$\sum_Y 2\exp(-\Omega(\eta^2 n))$.
\end{lemma}

\begin{proof}
Stop all counts at the first violation or at $T$, including the
step causing a violation. On retirement freeze each process
$Z_i=\pm(Y_i-y_i)-e_i y_i$ at its previous value.
With $b_i=np_i^{s-1}/N$, the deterministic increments before freezing are
\[
 \Delta y_i=(-s+O((Np_i)^{-1}))b_i,\qquad
 \Delta(e_i y_i)=(C-s+o(1))e_i b_i.
\]
In the conditional drift, multiplying these increments by the
survival probability $1-O((Np_i)^{-1})$ changes them by $o(e_i b_i)$.
Since $sY_i/(Np_i)=s b_i+O(h e_i b_i)$, the leading terms cancel
and $Z_i$ is a supermartingale for large enough $C$. Its increments
are bounded and their conditional second moments sum to $O(n)$ by
$L_i^2=O(L_i)$, $b_i=O(1)$ and $\sum_i b_i\le n$. Since
$Z_m\le-\eta n/2$, Freedman's inequality~\cite[Theorem~4.1]{Freedman}
and a union bound over both signs and all counts give the result.
\end{proof}

\section{Reserves and switches}\label{sec:installation}

Throughout \cref{sec:installation,sec:completion,sec:counting}, fix
a hypergraph $H$ satisfying \emph{(H1$^+$)--(H4)}. We construct the
setup in \cref{prop:completion-interface}. The reserves and switches
must be fixed before we choose the partial assignment.

\subsection{Edge and row reserves}\label{sec:random-restrictions}

We divide the rows into families so that we can assign the last
edges separately within each family. Families in the same group
share a set of points for routing the exchanges.

Put $\ell=\log q$ and fix an integer $s_*\ge 2h+2k+10$. We use
the following parameters throughout the deterministic proof.
\begin{equation}\label{eq:explicit-hierarchy}
\begin{gathered}
 \sigma=\ell^{-2},\quad \nu=\ell^{-8},\quad u=\ell^{-12},
 \quad\rho=\ell^{-16},\quad\eps_{\mathrm{set}}=\ell^{-1},\\
 A_*=20(s_*+1)+100,\quad
 J=F=\lceil\ell^{A_*}\rceil,\quad K=JF,\quad
 H_{\mathrm{rt}}=\lceil\ell^3\rceil,\\
 P_*=4A_*+100(k+h+1),\quad p=\ell^{-P_*},\quad
 p_{\mathrm{cov}}=p_1=p_2=p_4=p/4,\\
 b=1/(6400(k+1)^2),\qquad \beta=q^{-b}.
\end{gathered}
\end{equation}
The constants in our estimates and the threshold $q_0$ may depend
on the fixed parameters. The estimates hold uniformly for $q\ge q_0$
and $c_0q\le d\le q^L$.

Here $\beta$ bounds the remainders in \cref{prop:completion-interface}.
The parameters $\sigma,\nu,u$ determine the sizes of the point sets
used for routing, $\rho$ controls the row reserves, and $p$ is the
probability of reserving an edge. We will use the following relations
for every fixed $C>0$.
\begin{equation}\label{eq:parameter-main}
\begin{aligned}
 \frac{u+\nu}{\sigma}H_{\mathrm{rt}}&=o(1),
 &\qquad \frac{H_{\mathrm{rt}}}{F}&=o(1),\\
 (\log q)^{100}\frac{p}{u}&=o\left(\left(\frac{\rho}{u}\right)^{2k}\right),
 &\qquad \beta&\ll p^{C}\rho^{C}u^{C}K^{-C}.
\end{aligned}
\end{equation}

Partition the $d$ rows as evenly as possible into $J$ groups, then
each group as evenly as possible into $F$ nonempty families. The
set $I_\phi$ of rows in family $\phi$ has size
\begin{equation}\label{eq:family-size}
 |I_\phi|=(1+o(1))d/K.
\end{equation}

For each group $\tau$ and point $v$, independently put $v$ in
$S_\tau$ with probability $\sigma$. Given the sets $S_\tau$, partition
$S_\tau$ for each family $\phi$ in group $\tau$ into
$U_\phi,V_\phi,W_\phi$ with respective probabilities
$u/\sigma,\nu/\sigma,1-(u+\nu)/\sigma$, independently over all
family--point pairs. The marginal probabilities are therefore
$u,\nu,\sigma-u-\nu$. We call the sets $S_\tau,U_\phi,V_\phi,W_\phi$
the \emph{common sets}. For a row $i\in I_\phi$ in group $\tau$,
we also denote them by $S_i,U_i,V_i,W_i$, respectively.

Given the common sets, choose the row reserves independently over
pairs $(i,v)$ with $i\in I_\phi$ and $v\in U_\phi$. Put $v$ in
$R_i^{\mathrm{cov}}$, in $R_i^{\mathrm{end}}$, or in neither with
probabilities $\rho/(2u),\rho/(2u),1-\rho/u$, respectively. Set
\[
 R_i=R_i^{\mathrm{cov}}\dot\cup R_i^{\mathrm{end}}.
\]

Independently for each edge of $H$ and independently of the point
choices, decide whether to reserve the edge and, if so, in which
block. The four reserve blocks
\[
 E_{\mathrm{cov}},E_1,E_2,E_4
\]
have respective probabilities
\begin{equation}\label{eq:reserve-probabilities}
 p_{\mathrm{cov}}=p_1=p_2=p_4=p/4,\qquad p_0:=p_{\mathrm{cov}}+p_1+p_2+p_4=p.
\end{equation}
With probability $1-p$ the edge lies outside their union $E_0$.
Given the common sets and the blocks, label each reserve edge $e$
independently and uniformly by a family $\phi$ with $e\subseteq U_\phi$.
We call such a family \emph{eligible} for $e$. Use a dummy label if
none is eligible. The estimates below ensure that every edge has
an eligible family. Write $E_{j,\phi}$ for the edges of block $j$
labelled $\phi$.

\subsection{Reserve estimates and balance}\label{subsec:reserve-estimates}

We first control the edge counts and degrees in random induced
subhypergraphs. We will also apply these bounds to intersections
of two family sets.

\begin{lemma}\label{lem:random-induced}
Let $0<\theta,\eps\le1$ and include each point in $U$ independently
with probability $\theta$. There is a constant $\gamma=\gamma(k,c_0,L)>0$
such that, for every $v\in V$,
\begin{align}
 \Prb\left(\left|e(H[U])-\theta^kqd\right|>\eps\theta^kqd\right)
 &\le 2\exp(-\gamma\eps^2\theta^kq),\label{eq:random-edge-count}\\
 \Prb\left(\left|d_{H[U]}(v)-\theta^{k-1}d\right|>\eps\theta^{k-1}d\mid v\in U\right)
 &\le 2\exp(-\gamma\eps^2\theta^{k-1}q).
 \label{eq:random-degree-count}
\end{align}
\end{lemma}

\begin{proof}
The edge indicators have dependency degree at most $kd$ and total
mean $\theta^kqd$, so \cref{lem:dependency-chernoff} gives
\eqref{eq:random-edge-count}.

For \eqref{eq:random-degree-count}, condition on $v\in U$. All other
points are still retained independently. Two edges through $v$ have
independent indicators unless they meet outside $v$. By
\emph{(H1$^+$)} the dependency degree is at most
\[
 (k-1)\widehat L d/q,\qquad \widehat L=L\max\{1,c_0^{-1}\}.
\]
The sum of these indicators has mean $\theta^{k-1}d$. Since
$1+(k-1)\widehat L d/q\le (c_0^{-1}+(k-1)\widehat L)d/q$,
\cref{lem:dependency-chernoff} gives \eqref{eq:random-degree-count}.
\end{proof}

We need the following estimates for all families at once, before
we choose the positions to cover twice.

\begin{lemma}\label{lem:L1}
With probability $1-q^{-\omega(1)}$, the following statements hold simultaneously.

\begin{enumerate}[label=\rm(\alph*)]
\item For every row group, family, and part,
\[
 |S_\tau\cap V_a|=(1\pm o(1))\sigma\kappa_aq,
 \qquad
 |U_\phi\cap V_a|=(1\pm o(1))u\kappa_aq,
\]
with the corresponding estimates for $V_\phi,W_\phi$.

\item For every point set $A$ with $|A|\le s_*$,
\begin{equation}\label{eq:family-incidence}
 |\{\phi:A\subseteq U_\phi\}|=(1\pm o(1))Ku^{|A|}.
\end{equation}
In particular, every edge of $H$ has $(1\pm o(1))Ku^k$ eligible family labels.

\item For every point $v$, there are $(1\pm o(1))\sigma d$ rows $i$
with $v\in S_i$. In each row group, at most $2F(u+\nu)/\sigma$ families
$\phi$ have $v\in U_\phi\cup V_\phi$.

\item For every family $\phi$,
\begin{align}
 e(H[U_\phi])&=(1\pm o(1))u^kqd,\label{eq:U-edge}\\
 d_{H[U_\phi]}(v)&=(1\pm o(1))u^{k-1}d\qquad(v\in U_\phi).
 \label{eq:U-degree}
\end{align}
For distinct families $\phi,\psi$, if $w_{\phi\psi}=\Prb(v\in U_\phi\cap U_\psi)$, then
\begin{align}
 e(H[U_\phi\cap U_\psi])&=(1\pm o(1))w_{\phi\psi}^kqd,\label{eq:intersection-edge}\\
 d_{H[U_\phi\cap U_\psi]}(v)&=(1\pm o(1))w_{\phi\psi}^{k-1}d
           \qquad(v\in U_\phi\cap U_\psi).
 \label{eq:intersection-degree}
\end{align}
In particular, $e(H[U_\phi\cap U_\psi])\ge u^{2k}qd/2$.

\item For every row $i\in I_\phi$ and every part $V_a$,
\begin{align}
 |R_i^{\mathrm{cov}}\cap V_a|&=(1\pm o(1))\rho\kappa_aq/2,\label{eq:Rcov-size}\\
 |R_i^{\mathrm{end}}\cap V_a|&=(1\pm o(1))\rho\kappa_aq/2.
 \label{eq:Rend-size}
\end{align}
For every $v\in U_\phi$,
\begin{equation}\label{eq:reservoir-column}
 |\{i\in I_\phi:v\in R_i\}|=(1\pm o(1))\rho|I_\phi|/u.
\end{equation}

\item For every reserve block $j$, family $\phi$, and $v\in U_\phi$,
\begin{align}
 e(E_{j,\phi})&=(1\pm o(1))p_jqd/K,\label{eq:reserve-edge}\\
 d_{E_{j,\phi}}(v)&=(1\pm o(1))p_jd/(Ku).
 \label{eq:reserve-degree}
\end{align}
Moreover,
\begin{equation}\label{eq:whole-reserve}
 e(E_j)=(1\pm o(1))p_jqd,
 \qquad
 \Delta(E_j)\le2p_jd.
\end{equation}

\item For every ordered pair of distinct families, the source pool
\[
 \cQ_{\phi\psi}=\{e\in E_{1,\phi}:e\subseteq U_\psi\}
\]
satisfies
\begin{equation}\label{eq:source-pool-size}
 |\cQ_{\phi\psi}|\ge c_1p_1u^kqd/K
\end{equation}
for a fixed $c_1>0$.

\item Conditional on the common sets, the $E_{4,\phi}$ indicators
are independent across edges of $H$ and independent of the sets
$R_i^{\mathrm{end}}$. For fixed common sets satisfying (a)--(d) and every
eligible edge,
\begin{equation}\label{eq:E4-probability}
 \frac{p_4}{2Ku^k}
 \le
 \Prb(e\in E_{4,\phi}\mid \text{the common sets})
 \le
 \frac{2p_4}{Ku^k}.
\end{equation}
\end{enumerate}
\end{lemma}

\begin{proof}
Take relative error $\eps_{\rm set}$ in the individual estimates.
For $s\le s_*$, \eqref{eq:explicit-hierarchy} gives
\[
 \eps_{\rm set}^2J\sigma^s\ge\ell^{A_*-2s_*-2},\qquad
 \eps_{\rm set}^2Ku^s\ge\ell^{2A_*-12s_*-2},\qquad
 F(u+\nu)/\sigma=\Theta(\ell^{A_*-6}).
\]
All three quantities dominate $\ell^3$. The remaining tail exponents
are at least $q/\ell^{O(1)}$ since $d\ge c_0q$, and there are only
$q^{O(1)}K^{O(1)}$ tests in total.

For (a)--(c) we use Chernoff's inequality. Each size in (a) is
binomial. For (b), fix $A$ of size $s\le s_*$. The number of
groups with $A\subseteq S_\tau$ has distribution
$\operatorname{Bin}(J,\sigma^s)$. Conditional on the sets $S_\tau$,
the tests $A\subseteq U_\phi$ in all families of these groups are
independent, each with probability $(u/\sigma)^s$. If the group count
is typical, the conditional mean is $(1\pm o(1))Ku^s$. For (c),
count the groups with $v\in S_\tau$ and use the fact that each
group has $(1+o(1))d/J$ rows. Given $S_\tau$ containing $v$, the
events $v\in U_\phi\cup V_\phi$ are independent over its families,
each with probability $(u+\nu)/\sigma$.

For (d), apply \cref{lem:random-induced} to $U_\phi$ and
$U_\phi\cap U_\psi$. Membership in either set is independent across
points. We have $w_{\phi\psi}=u^2$ for different groups and
$w_{\phi\psi}=u^2/\sigma$ for the same group. In particular,
$w_{\phi\psi}\ge u^2$ in both cases.

For (e), condition on the common sets. For a fixed row and
a fixed one of its two reserve sets, the points of $U_\phi$ belong
to that set independently with probability $\rho/(2u)$. For a fixed point of
$U_\phi$, membership in $R_i$ is independent over rows in $I_\phi$,
with probability $\rho/u$.

For (f)--(h), condition on common sets satisfying (a)--(d).
With $a_e=|\{\psi:e\subseteq U_\psi\}|$, for $e\subseteq U_\phi$ we have
\begin{equation}\label{eq:label-probability-proof}
 \Prb(e\in E_{j,\phi}\mid (U_\psi)_\psi)
 =\frac{p_j}{a_e}=(1\pm o(1))\frac{p_j}{Ku^k}.
\end{equation}
For each test the indicators are independent over edges. To obtain
(f), sum over $H[U_\phi]$ and over its edges through $v$, using (d)
to compute the means. For an entire block the probability is $p_j$.
For (g), summing over $H[U_\phi\cap U_\psi]$ gives mean
$(1\pm o(1))p_1w_{\phi\psi}^kqd/(Ku^k)\ge(1-o(1))p_1u^kqd/K$.
For families in the same group the mean is larger by a factor
$\sigma^{-k}$. The lower bound alone is $qd/\ell^{O(1)}$, so
Chernoff's inequality gives \eqref{eq:source-pool-size}.

Finally, \eqref{eq:label-probability-proof} gives
\eqref{eq:E4-probability}. Given the common sets, the edge choices
and labels are independent of the row reserves. All conditional
failure bounds are uniform over common sets satisfying (a)--(d).
A union bound now gives total failure probability $q^{-\omega(1)}$.
\end{proof}

Assume the event of \cref{lem:L1}. The installation will cover
each point of a set $T_i$ twice in row $i$. In each family we choose
these sets so that the vacancies in the $R_i$ minus the extra
incidences in the $T_i$ give exactly the reserve degree at each
point. In each row the same difference must respect the profile.

Fix a family $\phi$ and let $E_{0,\phi}$ be the set of reserve edges
labelled $\phi$. Divide $e(E_{0,\phi})$ as evenly as possible into
integer quotas $q_i^0$ for $i\in I_\phi$, so that
\begin{equation}\label{eq:q0-sum}
 \sum_{i\in I_\phi}q_i^0=e(E_{0,\phi}).
\end{equation}
For $v\in U_\phi\cap V_a$, write
\[
 r_v=|\{i\in I_\phi:v\in R_i\}|,
 \qquad
 d_v=d_{E_{0,\phi}}(v),
 \qquad
 t_v=r_v-d_v.
\]
The next lemma realises the column sums $t_v$ and the required row
sums simultaneously, avoiding the reserved positions.

\begin{lemma}\label{lem:exact-prebalance}
For every family $\phi$, there are sets $T_i\subseteq U_\phi\setminus R_i$ for $i\in I_\phi$ such that
\begin{equation}\label{eq:exact-prebalance}
 \sum_{i\in I_\phi}(\1_{R_i}-\1_{T_i})=d_{E_{0,\phi}}
\end{equation}
pointwise and, for every $i\in I_\phi$ and $a\in[r]$,
\begin{equation}\label{eq:part-balance}
 |R_i\cap V_a|-|T_i\cap V_a|=\kappa_aq_i^0.
\end{equation}
Moreover,
\begin{equation}\label{eq:prebalance-sizes}
 |R_i|,|T_i|=O(\rho q),
 \qquad
 \max_v|\{i\in I_\phi:v\in R_i\cup T_i\}|=O(\rho |I_\phi|/u).
\end{equation}
\end{lemma}

\begin{proof}
Write $M=|I_\phi|$ and fix a part $V_a$. Put $W=U_\phi\cap V_a$,
$n_a=|W|$ and $s_i^a=|R_i\cap V_a|-\kappa_aq_i^0$.
By \cref{lem:L1} and \eqref{eq:q0-sum}, rounding the quotas changes
them by a negligible amount since $p_0q\to\infty$. Thus
\begin{align}
 r_v&=(1\pm o(1))\frac{\rho M}{u},&
 d_v&=(1\pm o(1))\frac{p_0M}{u},\label{eq:prebalance-column-asymptotics}\\
 |R_i\cap V_a|&=(1\pm o(1))\rho\kappa_aq,&
 q_i^0&=(1\pm o(1))p_0q.\label{eq:prebalance-row-asymptotics}
\end{align}
Put $\lambda=(\rho-p_0)/u=o(1)$. Uniformly in $v$ and $i$,
$t_v=(1\pm o(1))\lambda M$ and $s_i^a=(1\pm o(1))\lambda n_a$.
These are nonnegative integers for large $q$. Since each edge of
$E_{0,\phi}$ meets $V_a$ in $\kappa_a$ points, the two degree sums
agree, that is, $\sum_{v\in W}t_v=\sum_i s_i^a$.

Pair half-edges arbitrarily to realise these degrees in a bipartite
multigraph with parts $I_\phi$ and $W$. Choose one that maximises
the number of distinct pairs $iv$ with $v\notin R_i$. Suppose that
an edge $iv$ is forbidden or repeated. We can find an edge $jw$ for
which both $iw$ and $jv$ are allowed and absent. Indeed, forbidden
pairs and existing neighbours exclude only $o(n_a)$ choices of $w$
and $o(M)$ choices of $j$. By the degree bounds on the two sides,
the excluded vertices meet only $o(\lambda M n_a)$ of the
$(1+o(1))\lambda M n_a$ edges. Replacing $iv,jw$ by $iw,jv$
increases the number of distinct allowed pairs, a contradiction.

Taking the neighbours of each row over all parts gives $T_i$.
The row sizes are $O(\rho q)$ by \eqref{eq:prebalance-row-asymptotics},
and the load at each point is $r_v+t_v=O(\rho M/u)$.
\end{proof}

\subsection{Balanced flows and routing}\label{sec:routing-prebalance}

The switches must be fixed before we know the vacancy sets
$R_i'\subseteq R_i$. We require them to work whenever, in each
row, every part has as many vacancies as doubled points and,
in each family, every point is vacant as often as it is doubled.

A coordinate $(i,x)$ specifies a row and a point. An instruction
\[
 f=\{(i,x),(j,y)\},\qquad i\ne j,
\]
removes one incidence from each of its \emph{owner coordinates}
$(i,x)$ and $(j,y)$ and adds one to each of $(i,y)$ and $(j,x)$.
We represent it by the arc $x\to y$ in row $i$ paired with the
reverse arc $y\to x$ in row $j$.

\begin{definition}[Legal and compatible instructions]\label{def:activation}
Fix disjoint sets $R_i,T_i\subseteq S_i$ in each row. An instruction
$\{(i,x),(j,y)\}$ is legal if $x$ and $y$ are distinct points of the same
part and both lie in $S_i\cap S_j$. In each row it uses, the instruction
must remove an incidence outside the $R$-set and add one outside the
$T$-set. A set of instructions is \emph{compatible} if, at
each coordinate, it makes at most one removal and at most one addition.
A removal and an addition may occur at the same coordinate outside
$R_i\cup T_i$ in row $i$. These two bounds
define compatibility even before $R_i,T_i$ are specified.
\end{definition}

To find a fixed set of instructions for all admissible vacancy
sets $R_i'\subseteq R_i$, we adapt the balanced flow, layered
router, space router and helper-row construction of Bowtell and
Montgomery~\cite{BowtellMontgomery}.

We first allow the instructions to depend on the vacancies.
The following decomposition pairs arcs while preserving the
divergence of each label. We use it again to correct degree
errors between families in \cref{sec:completion}.

\begin{lemma}\label{lem:pair-arcs}
Let a loopless directed multigraph have equal indegree and outdegree
at every vertex, and give each arc a label. Write $d_x$ for the number
of arc ends at $x$. By adding oppositely directed pairs and directed
triangles, each with a single label, we can pair all arcs with reverse
arcs. The additions preserve the divergence of every label and involve
each $x$ in at most $5d_x/2$ additions. Each new label may be chosen
when its two or three vertices are specified.
\end{lemma}

\begin{proof}
Decompose the arcs into simple directed cycles and pair the arcs of
each two-cycle. For each longer cycle, list its vertices in cyclic
order and triangulate by cutting off the first and last vertices
of the remaining list alternately until three remain. Add both
orientations of each chord with a common label. The triangular
faces, oriented consistently with the cycle, use each original
arc and each orientation of a chord exactly once. Add the reverse
of each triangle with a single label and pair corresponding arcs.

Each addition has zero divergence in its label. The alternating
order puts each vertex on at most two chords and in at most three
triangles in each of its $d_x/2$ cycles.
\end{proof}

With rows as labels, we can make the additions at distinct
coordinates outside the reserved sets.

\begin{lemma}\label{lem:balanced-flow}
Let $I$ consist of $m$ rows with disjoint sets $R_i,T_i\subseteq U$
in each row. Suppose each point of $U$ belongs to $R_i\cup T_i$
in at most $m/100$ rows.
For every collection $R_i'\subseteq R_i$ satisfying
\begin{equation}\label{eq:balanced-flow-input}
 |R_i'|=|T_i|,
 \qquad
 \sum_{i\in I}\1_{R_i'}=\sum_{i\in I}\1_{T_i},
\end{equation}
there is a set of instructions with the following degrees in each
row $i$.
\begin{enumerate}[label=\rm(\roman*)]
\item One outgoing arc and no incoming arc at every point of $T_i$.
\item One incoming arc and no outgoing arc at every point of $R_i'$.
\item No arc at any point of $R_i\setminus R_i'$.
\item Equal incoming and outgoing degrees, each at most one, at every other coordinate.
\end{enumerate}
\end{lemma}

\begin{proof}
Reserve the coordinates $(i,x)$ with $x\in R_i\cup T_i$ for the
initial arcs, leaving those at $R_i\setminus R_i'$ unused. In each
row choose a bijection from $T_i$ to $R_i'$. Direct its pairs from
$T_i$ to $R_i'$ and label the arcs by $i$. By
\eqref{eq:balanced-flow-input}, every point has equal indegree
and outdegree.

Apply \cref{lem:pair-arcs}, choosing for each addition a row with
unused, unreserved coordinates at all its vertices. Since
$d_x\le m/100$, the reservations and earlier additions at the two
or three vertices exclude at most $3(m/100+5m/200)<m$ rows.

The two arcs of a two-cycle have distinct labels since
$R_i\cap T_i=\varnothing$. Each triangle arc is paired with an
arc in a row unused at its endpoints. Thus each pair gives an
instruction. Each new coordinate receives one incoming and one
outgoing arc, and reserved coordinates retain their initial degrees.
\end{proof}

Two bounded-degree graphs allow us to realise every such flow
using a fixed set of instructions. The first routes a matching
on a sparse set of terminals.

\begin{lemma}\label{lem:layered-router}
Let $N\ge16$ and put $L=\lceil\log_2N\rceil$. Let $U$ be a specified
$m$-set in an $N$-vertex set, where
\[
 m\le \frac{N}{1000(L+1)^2}.
\]
There is a graph $G$ on this vertex set with maximum degree at most
four in which $U$ is independent. For any matching on $U$, the pairs
can be joined in $G$ by vertex-disjoint paths with interiors outside
$U$.
\end{lemma}

\begin{proof}
If $m=0$, take the edgeless graph. Otherwise let $M=2^h$ be the
largest power of two at most $N/[2(L+1)]$. Take $h+1$ disjoint
layers, each indexed by $\mathbb Z_M$, and join
\[
 (j,a)\quad\text{to}\quad (j+1,2a)\ \text{ and }\ (j+1,2a+1)
\]
for $0\le j<h$, taking second coordinates modulo $M$. The layers
use at most $N$ vertices, each of degree at most four. Leave all
remaining vertices isolated and identify $U$ with the first $m$
vertices of layer zero.

The descendants of a root $z$ in layer zero occupy the cyclic
interval in layer $j$ given by
\[
 I_j(z)=\{2^jz,\ldots,2^j(z+1)-1\}\pmod M.
\]
Before the last layer, each interval has length at most $M/2$,
so its vertices have disjoint sets of children. Thus every
non-root vertex in the descendant tree $T_z$ has a unique parent.
Two level-$j$ intervals coincide if their roots are congruent
modulo $M/2^j$ and are disjoint otherwise. Among the first $m$
roots, the number of others with the same level-$j$ interval
as a given root is therefore at most
\[
 \left\lceil\frac{m}{M/2^j}\right\rceil-1\le\frac{m2^j}{M}.
\]

Route the pairs successively. For a pair $z,z'$, seek a path
in $T_z\cup T_{z'}$ through a common leaf in the last layer.
Each earlier path uses at most two vertices per layer and can
meet $T_z$ at level $j$ only if one of its terminals has the same
level-$j$ interval as $z$. Since the pairs form a matching,
earlier paths occupy at most $2m2^j/M$ vertices of $T_z$ at
level $j$. Each blocks at most $M/2^j$ leaves reachable from
$z$. The total number of blocked leaves is at most
\[
 \sum_{j=0}^h \frac{2m2^j}{M}\frac{M}{2^j}=2m(h+1)<\frac M4
\]
by $M>N/[4(L+1)]$ and $m\le N/[1000(L+1)^2]$. The same bound
holds for $z'$, so some leaf is reachable from both roots without
meeting an earlier path. Join the roots through this leaf and
erase any cycle. Only the endpoints lie in layer zero.
\end{proof}

For the graph on points, only requests sharing a row need paths
with disjoint interiors.

\begin{lemma}\label{lem:space-router}
Let $U,V$ be disjoint finite point sets, with $V$ sufficiently large and
\[
 5|U|\le \frac{|V|}{1000(\lceil\log_2|V|\rceil+1)^2}.
\]
There is a graph $K$ on $U\cup V$ with maximum degree at most five in
which $U$ is independent. Given any row set $I$, let $\mathscr C$ be a
collection of instructions whose point endpoints lie in $U$. Suppose
each coordinate is used at most once for removal and at most once for
addition. Then the endpoints of each instruction can be joined in $K$
by a path with internal vertices in $V$. Paths for instructions sharing
a row meet only at common endpoints. The graph is fixed before $I$ and
$\mathscr C$ are given.
\end{lemma}

\begin{proof}
If $U=\varnothing$, take the edgeless graph. Otherwise construct
the layered graph of \cref{lem:layered-router} on $V$ with $5|U|$
specified roots in layer zero. For each $x\in U$ join five entry
roots $z_{x,1},\ldots,z_{x,5}$ to $x$, using each root once.
The resulting graph $K$ has maximum degree at most five and
$U$ is independent.

Regard each instruction as a path request. Use the path $\{x\}$
when $x=y$. It lies in $U$ and can meet another path only at a
common endpoint.

Join two remaining requests in a conflict graph if they share a
row and a point endpoint. Each request uses four coordinates,
each available to at most one other request in the opposite
direction. Thus the graph has maximum degree at most four.
Colour it properly with five colours. Give a request of colour
$a$ with endpoints $x,y$ the entry roots $z_{x,a},z_{y,a}$.

Route the requests successively. Within $V$ avoid earlier paths
whose requests share either row of the current request. The
colouring allows each entry root at most one use per row.
Thus each entry root occurs at most twice among the paths to
avoid, and neither current entry root occurs.

Repeat the count in \cref{lem:layered-router} with $m=5|U|$.
With at most two paths per entry root and two vertices per path
per layer, at most $4m2^j/M$ vertices are forbidden at level $j$
of either entry tree. Over all levels they block at most
$4m(h+1)<M/4$ leaves since $4m(h+1)/M<16/1000$. Join the entry
roots through a common unblocked leaf, erase any cycle and extend
the path to $x,y$. Paths sharing a row then meet only at common
endpoints in $U$.
\end{proof}

We reserve helper rows for each edge of each family's graph on
points. Once the vacancies are known, we route the requests along
point paths and use these helpers to realise each step. Put
\[
 \eta=\frac{u+\nu}{\sigma}.
\]

\begin{lemma}\label{lem:tribe-router}
Consider a row group with row set $I_\tau$, partitioned into $F$
nonempty families whose sizes differ by at most one. Fix a part $V_a$ and, for
each family $\phi$, write
\[
 S_\tau^a=S_\tau\cap V_a,
 \quad U_\phi^a=U_\phi\cap V_a,
 \quad V_\phi^a=V_\phi\cap V_a,
 \quad W_\phi^a=W_\phi\cap V_a.
\]
Assume the following.
\begin{enumerate}[label=\rm(\roman*)]
\item In every family, \cref{lem:balanced-flow} applies on $U_\phi^a$ with the sets $R_i\cap V_a,T_i\cap V_a$.
\item Every pair $U_\phi^a,V_\phi^a$ satisfies the size condition of \cref{lem:space-router}.
\item Every $x\in S_\tau^a$ belongs to $U_\phi^a\cup V_\phi^a$ for at most $2\eta F$ families.
\item There is an integer $H\ge1$ such that
\[
 H\ge1000(\lceil\log_2|I_\tau|\rceil+1)^2,
 \qquad
 8\eta+\frac2F+40\eta H+\frac{2H}{F}<1.
\]
\end{enumerate}
There is a fixed set of legal instructions in this row group and
part. Each owner coordinate belongs to at most twenty instructions,
with distinct partner rows. For each choice of vacancies satisfying
\eqref{eq:balanced-flow-input} in every family, some
compatible subset realises that choice.
\end{lemma}

\begin{proof}
For each family $\phi$ take a graph $K_\phi$ as in
\cref{lem:space-router} on the sets in (ii). Index each edge by
its family. The union has maximum degree at most $10\eta F$,
since a point lies in $U_\phi\cup V_\phi$ for at most $2\eta F$
families and each graph has maximum degree five.

For each indexed edge $e=(\phi,xy)$ of $K_\phi$ choose a set
$J_e$ of $Hk_{\max}$ helper rows outside $I_\phi$, where
$k_{\max}$ is the largest family size. Require $x,y\in W_j$
for every $j\in J_e$ and disjoint helper sets for indexed edges
sharing an endpoint.

Choose the sets greedily. At most $4\eta F$ families have one
or both of $x,y$ outside their $W$-set. Since family sizes differ
by at most one, these exclude at most $8\eta|I_\tau|$ rows,
and $I_\phi$ excludes at most $2|I_\tau|/F$ rows. By the degree
bound, earlier helper sets for edges meeting $x$ or $y$ exclude
at most $40\eta H|I_\tau|$ further rows. The required size satisfies
\[
 Hk_{\max}\le \frac{2H}{F}|I_\tau|.
\]
Thus (iv) leaves enough rows at every step.

By the lower bound on $H$, \cref{lem:layered-router} gives
a graph $L_e$ on $I_\phi\cup J_e$ with terminals $I_\phi$.
For each edge $ij$ of $L_e$, consider the instructions
\[
 \{(i,x),(j,y)\},\qquad \{(i,y),(j,x)\}
\]
and retain those that are legal. This fixes the instruction set
as soon as $R_i,T_i$ are given, before we know $R_i'$.

At an owner coordinate $(i,x)$ with $x\in U_i\cup V_i$, row $i$
can occur only as a terminal for its own family. At most five
edges of the family's graph meet the point, each giving at most
four partner rows. The terminals in $L_e$ are independent, so
every partner is a helper. Since incident edges have disjoint
helper sets, all partner rows are distinct. If $x\in W_i$, row
$i$ can only be a helper, for at most one indexed edge incident
with $x$. This gives at most four distinct partner rows.

Given the vacancies, apply \cref{lem:balanced-flow} in each family
and route the requests in $K_\phi$ by \cref{lem:space-router}.
Replace $x\to y$ in one row by its point path and $y\to x$ in
the other by the reverse path. Each internal point lies in
$V_\phi$, outside the $R$- and $T$-sets, and receives one incoming
and one outgoing arc in each of the two rows.

For each indexed edge $e=(\phi,xy)$ the pairs of rows using it
form a matching. Indeed, the terminals of the point graph are
independent, so at least one endpoint of $xy$ is internal to
every path using $xy$. Paths sharing a row meet only at common
endpoints.

Route this matching by vertex-disjoint paths in $L_e$. For a
request $\{(i,x),(j,y)\}$ on this edge, write the row path as
$i=i_0,\ldots,i_s=j$ and use the instructions
$\{(i_{a-1},x),(i_a,y)\}$ along it. Row $i$ keeps the arc $x\to y$
and row $j$ keeps the arc $y\to x$. Each helper row receives
both arcs, with both points in its $W$-set. Since incident indexed
edges have disjoint helper sets, each helper coordinate used
receives one arc in each direction. The terminal coordinates
retain the arcs of the point paths. Thus the selected instructions
are compatible, legal and in the fixed set.
\end{proof}

The reserve estimates allow us to combine these instruction sets
over all parts and row groups.

\begin{proposition}\label{prop:universal-router}
Fix an outcome in the event of \cref{lem:L1} and the sets given by
\cref{lem:exact-prebalance}. For every row group and part $V_a$, there
is a fixed set of legal instructions with the following properties.
\begin{enumerate}[label=\rm(\roman*)]
\item Each owner coordinate belongs to at most $\Delta_{\mathrm{ins}}$
instructions for a fixed constant $\Delta_{\mathrm{ins}}$, with
distinct partner rows.
\item For every collection $R_i'\subseteq R_i$ satisfying, in every family and every part,
\begin{equation}\label{eq:universal-router-terminal}
 |R_i'\cap V_a|=|T_i\cap V_a|,
 \qquad
 \sum_{i\in I_\phi}\1_{R_i'\cap V_a}
 =
 \sum_{i\in I_\phi}\1_{T_i\cap V_a},
\end{equation}
the union contains a compatible subset whose net effect
in row $i$ is to remove one incidence at each point of $T_i$ and add
one at each point of $R_i'$, with zero change elsewhere.
\end{enumerate}
The instruction sets are fixed before the sets $R_i'$ are known.
\end{proposition}

\begin{proof}
We check the hypotheses of \cref{lem:tribe-router}.
For \cref{lem:balanced-flow}, the number of rows in a family
with a given point in $R_i\cup T_i$ is
$O(\rho |I_\phi|/u)=o(|I_\phi|)$ by \eqref{eq:prebalance-sizes}.
The size condition of \cref{lem:space-router} follows from the
reserve estimates since $u/\nu$ is of smaller order than the
inverse square of $\log q$. The bound on the number of families
with a given point in $U_\phi\cup V_\phi$ gives (iii) with
$\eta=(u+\nu)/\sigma$.

Take $H=H_{\mathrm{rt}}$. Condition (iv) follows from
\eqref{eq:parameter-main}, since
$H_{\rm rt}=\lceil\ell^3\rceil>1000(\lceil\log_2 d\rceil+1)^2$
for large $q$ and $F=\lceil\ell^{A_*}\rceil$.

Apply \cref{lem:tribe-router} to each row group and part, using
\eqref{eq:universal-router-terminal} for the balances in each
family. The templates use disjoint coordinate sets, so their union
preserves the owner bound and distinctness of partner rows, and
the union of the selected subsets is compatible.
\end{proof}

We choose $T_i$ and the instructions of \cref{prop:universal-router}
on the event in \cref{subsec:global-event}. Until then, each
probability refers to the original experiment with only the
conditioning specified for that estimate.

\subsection{Installing the switches}\label{subsec:install-switches}

We choose edge-disjoint transporters to carry out the instructions.
The load bounds in \emph{(H4)} control the loss of transporters
when we forbid edges or internal points.

\begin{lemma}\label{lem:transporter-deletion}
Assume \emph{(H4)}. Fix distinct points $x,y$ in the same part, a
set $F\subseteq E(H)$ of forbidden edges, and a set $W\subseteq V$ of
forbidden internal points. The number of transporters in
$\mathfrak T(x,y)$ that use an edge of $F$ or an internal point of $W$
is at most
\begin{equation}\label{eq:transporter-deletion}
 |F|+Lq\bigl(d_F(x)+d_F(y)\bigr)+Ld|W|.
\end{equation}
\end{lemma}

\begin{proof}
Each edge of $F$ occurs as a core edge in at most one transporter
by \eqref{eq:H4-core}. A forbidden root edge meets $x$ or $y$
and occurs in at most $Lq$ transporters by \eqref{eq:H4-root}.
Each point of $W$ is internal to at most $Ld$ transporters by
\eqref{eq:H4-internal}. Summing these bounds gives the claim.
\end{proof}

We use the same greedy argument to choose disjoint edges for
installation, covering and balancing. Each candidate consists
of a bounded number of edges. We call its vertices other than
the specified roots internal.

\begin{lemma}\label{lem:greedy-choices}
Consider $O(\omega qd)$ requests, where $\omega=o(1)$ and
$\sqrt\omega d\to\infty$. Each specifies at most two roots, and each
vertex is specified $O(\sqrt\omega d)$ times. Let $C_*>0$ satisfy
$C_*\sqrt\omega=o(1)$. Suppose that each request has a distribution
on candidates in $H$ such that
\[
 \Prb(v\text{ internal})\le C_*/q,\qquad
 \Prb(e\text{ used})\le
 \begin{cases}
 C_*/d&\text{if $e$ meets a specified root},\\
 C_*/(qd)&\text{otherwise}.
 \end{cases}
\]
Given an initial forbidden edge set of maximum degree $O(\sqrt\omega d)$,
we can choose pairwise edge-disjoint candidates avoiding it, with
union of maximum degree $O(\sqrt\omega d)$. At each step we may
additionally forbid $O(\sqrt\omega q)$ internal vertices depending on
earlier choices.
\end{lemma}

\begin{proof}
A vertex is saturated after $\lceil\sqrt\omega d\rceil$ internal
uses. Forbid all further internal uses of such vertices. There
are $O(\sqrt\omega q)$ saturated vertices by the request bound
and the bounded size of each candidate. Together with the bound
on root uses, this cap keeps the maximum degree of the chosen
edges at $O(\sqrt\omega d)$.

Let $F$ consist of the initially forbidden edges and those already
chosen. Write $R$ for the current roots, $S$ for the saturated
vertices and $U$ for the additional forbidden internal vertices.
Since $\Delta(F)=O(\sqrt\omega d)$ and $|F|=O(\sqrt\omega qd)$,
the excluded probability is at most
\[
 \frac{C_*}d\sum_{x\in R}d_F(x)+\frac{C_*|F|}{qd}
       +\frac{C_*}{q}(|S|+|U|)=O(C_*\sqrt\omega)=o(1).
\]
The last term concerns only internal uses of $S\cup U$. Thus an
admissible choice remains at every step.
\end{proof}

For a single edge through a prescribed root, uniform choice among
$\Omega(d/C')$ possibilities gives these bounds with $C_*=O(C')$
since $\Delta_2(H)=O(d/q)$. For prescribed transporter roots,
uniform choice among $\Omega(qd/C')$ members of $\mathfrak T(x,y)$
gives the same bounds by \emph{(H4)}.

For installation we use $\omega$ of order $\sigma$ and $C_*=O(1)$.
For $\omega\in\{\beta,\sqrt\beta,\beta^{1/4}\}$ we may take any
$C_*=\ell^{O(1)}$, since $\beta$ is a fixed negative power of $q$
and $d=\Omega(q)$.

Let $\cI$ be the instruction set of \cref{prop:universal-router}.
We install edges for all its instructions before the final
vacancies are known. In row $i$ we leave $R_i$ vacant and give
each point of $T_i$ two incidences. Put
\[
 Z_i=S_i\setminus R_i.
\]
On the event of \cref{lem:L1} we can take $s=O(\sigma)$ such that
\begin{equation}\label{eq:small-common-sets}
 |S_i|\le sq,
 \qquad
 \max_{v\in V}|\{i:v\in S_i\}|\le sd.
\end{equation}
Let $L_i$ count the instructions involving row $i$. Each has an
owner in $Z_i$ in this row. By \cref{prop:universal-router} each
owner belongs to at most $\Delta_{\mathrm{ins}}$ instructions, so
\begin{equation}\label{eq:number-instructions}
 L_i\le \Delta_{\mathrm{ins}}|Z_i|=O(sq),
 \qquad
 |\cI|=O(sqd).
\end{equation}

We choose the installed edges so that any compatible subset of
instructions can be carried out simultaneously.

\begin{lemma}\label{lem:L2}
There are pairwise edge-disjoint subhypergraphs $A_1,\dots,A_d$ of $H$,
all disjoint from $E_0$, with
\begin{equation}\label{eq:installer-degree-profile}
 d_{A_i}(v)=
 \begin{cases}
 2,&v\in T_i,\\
 0,&v\in R_i,\\
 1,&v\in S_i\setminus(R_i\cup T_i),
 \end{cases}
\end{equation}
and $d_{A_i}(v)\in\{0,1\}$ for $v\notin S_i$. Their union
$A=\dotcup_iA_i$ satisfies
\begin{equation}\label{eq:installer-size-degree}
 e(A)=O(sqd),
 \qquad
 \Delta(A)=O(\sqrt{s}\,d).
\end{equation}
Each instruction can be carried out by exchanging a bounded number
of edges of $A$ between its two rows. This makes the required degree
changes and preserves the partition of $A$ and the size of each row.
The exchanges for any compatible set of instructions can
be made simultaneously.
\end{lemma}

\begin{proof}
Put $r_{\mathrm{ins}}=\Delta_{\mathrm{ins}}$ and fix $s=C_s\sigma$
as in \eqref{eq:small-common-sets}. For large $q$,
\eqref{eq:whole-reserve} and $p=o(\sigma)$ give $e(E_0)\le sqd$ and
$\Delta(E_0)\le sd$. We give each point of $Z_i$ in row $i$ an
anchor edge, even if no instruction uses it. When we exchange
two anchors, transporters called modules cancel the degree
changes at their other vertices. A seed edge gives each point
of $T_i$ its second incidence.

For each $x\in Z_i$ we need an anchor $e_{i,x}\ni x$ in row $i$.
Let $K_{i,x}$ consist of $i$ and all partner rows of instructions
owned by $(i,x)$, at most $r_{\mathrm{ins}}+1$ rows in all.
Reserve the leaves $e_{i,x}\setminus\{x\}$ in every one of these
rows, avoiding the common set and all previously reserved leaves
in each row. Row $i$ reserves leaves for its own $|Z_i|$ anchors
and at most $L_i$ anchors from partner rows. Its set of reserved
leaves $\mathcal L_i^{\mathrm{anc}}$ therefore satisfies
\begin{equation}\label{eq:anchor-row-cell-bound}
 |\mathcal L_i^{\mathrm{anc}}|\le(k-1)(|Z_i|+L_i)
 \le(k-1)(1+r_{\mathrm{ins}})sq.
\end{equation}
Apply \cref{lem:greedy-choices} with $\omega=s$, initially
forbidding $E_0$ and using the uniform distribution on edges
through each root. There are at most $sqd$ requests, at most
$sd$ at any root. By \eqref{eq:anchor-row-cell-bound} the common
sets and earlier reservations in the rows of $K_{i,x}$ exclude
only $O(sq)$ possible leaves. Thus the union of the anchors has
maximum degree $O(\sqrt s d)$.

For an instruction $f=\{(i,x),(j,y)\}$, write
$e_{i,x}=\{x\}\cup X_f$ and $e_{j,y}=\{y\}\cup Y_f$.
Both rows reserve the leaves of both anchors, so $X_f$ and
$Y_f$ are disjoint and avoid $S_i\cup S_j$. Since the anchors
have the same profile and $x$ and $y$ lie in the same part,
we can fix a part-preserving bijection $\pi_f:X_f\to Y_f$.

For each $z\in X_f$ prescribe a module with roots $z,w=\pi_f(z)$,
its side at $w$ in row $i$ and its side at $z$ in row $j$.
The positions $(i,w)$ and $(j,z)$ are reserved for leaves of
the other row's anchor, so neither is occupied by an anchor.
Different anchors have disjoint leaf reservations within a row,
and each anchor has distinct partner rows. Thus no two modules
require the same root position. Of the $(k-1)|\cI|$ modules,
$(k-1)L_i$ use row $i$.

Apply \cref{lem:greedy-choices} again with $\omega=s$, initially
forbidding $E_0$ and all anchors. Choose the modules from the
families for their prescribed roots, then a seed edge through
each $x\in T_i$ in row $i$. There are $O(sqd)$ requests. Each
anchor with leaf $v$ prescribes $v$ as a module root at most
$r_{\rm ins}$ times, and at most $sd$ seeds have root $v$.
The degree bound on the anchors thus gives $O(\sqrt s d)$
requests rooted at $v$.

In each participating row forbid internal use of the common set,
all reserved anchor leaves, earlier module interiors and earlier
seed leaves. These sets have total size $O(sq)$ since the row
uses $(k-1)L_i$ modules and $|T_i|$ seeds. The leaf reservations
protect the root positions of modules still to be chosen.

Within $S_i$, each point of $Z_i$ has one anchor and each point
of $T_i$ also has one seed. Outside $S_i$, the row's own anchor
leaves, module roots reserved for other rows' anchors, module
interiors and seed leaves occupy distinct positions. This proves
\eqref{eq:installer-degree-profile}. Counting edges in row $i$ gives
\begin{equation}\label{eq:installer-row-edge-count}
 e(A_i)\le |Z_i|+h(k-1)L_i+|T_i|=O(sq).
\end{equation}
Summing over the rows gives $e(A)=O(sqd)$. The two applications
of \cref{lem:greedy-choices} give the maximum degree bound in
\eqref{eq:installer-size-degree}.

To carry out instruction $f$, exchange its anchors and swap the
two sides of each of its modules. The anchor exchange changes the degree
vector of row $i$ by
$-\1_x+\1_y-\sum_{z\in X_f}\1_z+\sum_{w\in Y_f}\1_w$.
The modules cancel the leaf sums, leaving $-\1_x+\1_y$ in
row $i$ and its negative in row $j$. All exchanges preserve row
sizes since the two sides of each module have equal size.
All anchors, modules and seeds are edge-disjoint. A compatible
set uses each owner coordinate, hence each anchor, at most once.
Its exchanges therefore use disjoint sets of edges and their
degree changes add.
\end{proof}

We count the positions available for the bulk edges, first at
each point and then in each row. Write
\[
 o_i(v)=\1_{\{d_{A_i}(v)>0\}}.
\]
The installed degrees satisfy
\begin{equation}\label{eq:installer-pointwise}
 d_{A_i}(v)=o_i(v)+\1_{T_i}(v).
\end{equation}
Since every edge of $A_i$ has profile $\bm\kappa$, summing over
a part gives
\begin{equation}\label{eq:installer-support-profile}
 \sum_{v\in V_a}o_i(v)=\kappa_ae(A_i)-|T_i\cap V_a|.
\end{equation}

Put $Q=H\setminus(A\cup E_0)$, $X_i=\{v:d_{A_i}(v)=0\}\setminus R_i$
and $r_i=q-e(A_i)-q_i^0$. The allowed assignment hypergraph $\cH$
has one vertex for each $e\in E(Q)$ and one for each position
$(i,v)$ with $v\in X_i$. An allowed assignment $(e,i)$ with
$e\in Q$ and $e\subseteq X_i$ corresponds to the $(k+1)$-edge
$\{e\}\cup\{(i,v):v\in e\}$.

At a point $v$, the number of available positions is
$f_v=d-\sum_io_i(v)-\sum_i\1_{R_i}(v)$. The number of edges of
$Q$ through $v$ is $d_Q(v)=d-\sum_i(o_i(v)+\1_{T_i}(v))-d_{E_0}(v)$.
Summing \eqref{eq:exact-prebalance} over the families gives
\begin{equation}\label{eq:token-physical-identity}
 f_v=d_Q(v).
\end{equation}
In each row, combining \eqref{eq:installer-support-profile}
with \eqref{eq:part-balance} gives
\begin{equation}\label{eq:surviving-profile}
 |X_i\cap V_a|=|V_a|-\sum_{v\in V_a}o_i(v)-|R_i\cap V_a|
 =\kappa_ar_i,\qquad r_i\ge q/2.
\end{equation}
The last inequality follows since $e(A_i)$ and $q_i^0$ are both
$o(q)$ by \eqref{eq:installer-row-edge-count} and
\eqref{eq:prebalance-row-asymptotics}.

For a matching $\mathcal P$ in $\cH$, let $P_i$ be the set of
edges of $Q$ assigned to row $i$. Write $F_i=X_i\setminus V(P_i)$
for its unfilled positions and $\mathcal L=Q\setminus\dotcup_iP_i$
for the unassigned edges. Put $f_i=r_i-|P_i|$.

Each assignment in row $i$ uses $\kappa_a$ positions in part $a$,
so \eqref{eq:surviving-profile} gives
\begin{equation}\label{eq:Fi-profile}
 |F_i\cap V_a|=\kappa_a f_i\quad(a\in[r]),\qquad |F_i|=kf_i.
\end{equation}
Each assigned edge through $v$ fills one position at $v$.
Subtracting the assigned incidences from both sides of
\eqref{eq:token-physical-identity} gives
\begin{equation}\label{eq:leftover-identity}
 \sum_i\1_{F_i}=d_{\mathcal L} .
\end{equation}
Thus to apply \cref{prop:completion-interface} it suffices to show
\begin{equation}\label{eq:leftover-degree}
 0\le f_i\le\beta q\quad(i\in[d]),\qquad
 \Delta(\mathcal L)\le\beta d,\qquad e(\mathcal L)\le\beta qd,
\end{equation}
where the edge bound follows by summing the degree bound over
all vertices.

\section{The Proof of Theorem~\ref{thm:deterministic-main}}\label{sec:completion}

We first prove \cref{prop:completion-interface}. We then use a
weighted matching to find a partial assignment satisfying its
hypotheses.

\subsection{Covering vacancies and assigning edges to families}\label{sec:family-balancing}

Fix a matching of allowed assignments as in
\cref{prop:completion-interface} and assume the estimates of
\cref{lem:L1}. Each edge of $P_i$ stays in row $i$ throughout.
In \cref{subsec:global-event} we show that the setup can be chosen
before the matching.

The installed edges $A_i$ cover $S_i\setminus R_i$, and $X_i$ is
disjoint from $R_i$. Hence every vacancy in $F_i$ lies outside
$S_i$. A covering edge for $(i,v)$ contains $v$ and has all its
other vertices, called companions, in $R_i^{\mathrm{cov}}$.
We count these edges for all possible vacancies at once.

\begin{lemma}\label{lem:covering-supply}
With probability $1-q^{-\omega(1)}$, every $(i,v)$ with $v\notin S_i$
has at least $p_{\mathrm{cov}}(\rho/2)^{k-1}d/2$ covering edges in
$E_{\mathrm{cov}}$.
\end{lemma}
\begin{proof}
Condition only on $v\notin S_i$. Each other point lies in
$R_i^{\mathrm{cov}}$ with probability $\rho/2$. These events are
independent of one another and of the edge reserves. The mean is
$p_{\mathrm{cov}}(\rho/2)^{k-1}d$. Two edges through the root can
have dependent indicators only if they share a companion, so the
dependency degree is at most $(k-1)\Delta_2(H)=O(d/q)$.
Apply \cref{lem:dependency-chernoff} and sum the failure probabilities
over all $kqd$ pairs.
\end{proof}

Request one covering edge for each $v\in F_i$, with root $v$.
There are $ke(\mathcal L)\le k\beta qd$ requests in all and at most
$\beta d$ at any root by \eqref{eq:leftover-degree} and
\eqref{eq:leftover-identity}. In each row forbid the companions
already used there, at most $(k-1)|F_i|=O(\beta q)$ points.
The roots lie outside $S_i$ and the companions inside it.
Using the uniform distribution on the covering edges for each
request, apply \cref{lem:greedy-choices} with $\omega=\beta$ and
$C_*=\ell^{O(1)}$. This gives pairwise edge-disjoint matchings $C_i$
whose union $C$ satisfies
\begin{equation}\label{eq:covering-degree}
 \Delta(C)=O(\sqrt\beta d).
\end{equation}
Since $C$ lies in $E_{\mathrm{cov}}$, it shares no edge with $A$
or any $P_i$. The covering leaves $R_i^{\mathrm{end}}$ vacant in
every row $i$.

The vacant reserve positions in row $i$ now form the set
$Q_i=R_i\setminus V(C_i)$. By \eqref{eq:Fi-profile}, the $kf_i$
covering edges use $\kappa_a kf_i$ points of $V_a$, of which
$\kappa_af_i$ are roots and $\kappa_a(k-1)f_i$ are companions.
The switches require exactly $|T_i\cap V_a|$ vacancies in each
part $V_a$. Each further edge fills $\kappa_a$ positions in $V_a$,
so by \eqref{eq:part-balance} the number $q_i$ of edges still
needed in row $i$ satisfies
\begin{align}
 q_i&=q_i^0-(k-1)f_i,\label{eq:row-quota}\\
 |Q_i\cap V_a|-|T_i\cap V_a|&=\kappa_aq_i,\label{eq:row-quota-profile}\\
 q_i&=(1+o(1))pq>0,\label{eq:quota-asymptotic}
\end{align}
where the last line uses $q_i^0=(1+o(1))pq$ and $\beta\ll p$.

For each family $\phi$, let $\gamma_\phi(v)$ count how often $v$
serves as a companion in the rows of $I_\phi$. To meet the row quotas
and balance the vacancies at each point, the family must receive
$Q_\phi$ edges with degree vector $b_\phi$, where
\begin{align}
 Q_\phi&=\sum_{i\in I_\phi}q_i,\label{eq:family-quota}\\
 b_\phi(v)&=\sum_{i\in I_\phi}\bigl(\1_{Q_i}(v)-\1_{T_i}(v)\bigr),\label{eq:family-target}\\
 b_\phi&=d_{E_{0,\phi}}-\gamma_\phi.\label{eq:family-target-reserve}
\end{align}
Indeed, $R_i\setminus Q_i$ consists of the companions in row $i$,
so subtracting their contributions from \eqref{eq:exact-prebalance}
gives the last identity. On $U_\phi$, \eqref{eq:covering-degree} and
\eqref{eq:reserve-degree} give $\gamma_\phi(v)\le\Delta(C)=o(pd/(Ku))$
and $d_{E_{0,\phi}}(v)=(1+o(1))pd/(Ku)$. Both terms vanish outside
$U_\phi$. Combining these bounds with the sums of
\eqref{eq:row-quota} and \eqref{eq:row-quota-profile} over the family
gives
\begin{align}
 \sum_{v\in V_a}b_\phi(v)&=\kappa_aQ_\phi,\label{eq:family-target-part-sum}\\
 Q_\phi&=e(E_{0,\phi})-(k-1)\sum_{i\in I_\phi}f_i
 =e(E_{0,\phi})-\tfrac{k-1}{k}\sum_{i\in I_\phi}|F_i|,\label{eq:family-quota-explicit}\\
 0&\le b_\phi(v)\le 2pd/(Ku).\label{eq:family-target-positive}
\end{align}
The roots of the covering edges contribute $d_{\mathcal L}$ by
\eqref{eq:leftover-identity}, so $\sum_\phi\gamma_\phi=d_C-d_{\mathcal L}$.
Hence the degree targets sum to the degree vector of the remaining
hypergraph.
\begin{align}
 H_{\mathrm{left}}&=(E_0\setminus C)\dot\cup \mathcal L,\label{eq:H-left}\\
 \sum_\phi b_\phi&=d_{H_{\mathrm{left}}}.\label{eq:global-target-identity}
\end{align}

We partition $H_{\mathrm{left}}$ by first balancing the edge counts
with transfers from $E_1$ and then correcting the degrees with
exchanges from $E_2$. An edge retains its original label when it
changes families. All edges of $E_{4,\phi}$ stay in $\phi$.

Initially assign each edge of $E_0\setminus C$ to its original family.
For each edge $e$ of $\mathcal L$, choose any family $\phi$ with
$e\subseteq U_\phi$, as guaranteed by \eqref{eq:family-incidence}.
Let $\mathcal L_\phi$ consist of the edges of $\mathcal L$ assigned
to $\phi$. The set $C^{\rm lab}_\phi=C\cap E_{0,\phi}$ records the
covering edges with this original label, regardless of their rows.
The initial edge sets and their degree errors are
\[
 H_\phi^0=(E_{0,\phi}\setminus C)\dot\cup \mathcal L_\phi,\qquad
 \lambda_\phi^0=d_{H_\phi^0}-b_\phi
 =d_{\mathcal L_\phi}-d_{C^{\rm lab}_\phi}+\gamma_\phi
\]
by \eqref{eq:family-target-reserve}. Each term in the expression
for the error is supported on $U_\phi$. Since the sets
$C_\phi^{\rm lab}$ partition $C$ and each use of a companion
contributes once,
\[
 W^0:=\max_v\sum_\phi|\lambda_\phi^0(v)|
 \le\Delta(\mathcal L)+2\Delta(C)=O(\sqrt\beta d).
\]
The signed surpluses $s_\phi=e(H_\phi^0)-Q_\phi$ satisfy
$ks_\phi=\sum_v\lambda_\phi^0(v)$ and sum to zero by
\eqref{eq:global-target-identity}. Pair the surplus units arbitrarily
with the deficit units. Since $k\sum_\phi|s_\phi|\le kqW^0$,
the resulting list has at most $qW^0$ transfers.

For each transfer from $\phi$ to $\psi$, use the uniform distribution
on $\cQ_{\phi\psi}$. By \eqref{eq:source-pool-size}, each edge has
probability at most $C_*/(qd)$ and each point has probability at most
$C_*/q$ of being used, where $C_*=K/(c_1p_1u^k)$. The latter bound
uses $d_H(v)=d$. Apply \cref{lem:greedy-choices} with no roots and
$\omega=\sqrt\beta$. The chosen edges are distinct and have maximum
degree $O(\beta^{1/4}d)$. Each starts in its source family
and lies in both family sets. Transferring these edges
meets all quotas and leaves $E_2$ and $E_4$ untouched.

Write $H_\phi^1$ for the edges now in each family and put
\begin{equation}\label{eq:lambda-balanced}
 \lambda_\phi=d_{H_\phi^1}-b_\phi.
\end{equation}
The quotas, part sums, global degree identity and support
restrictions give
\begin{align}
 e(H_\phi^1)&=Q_\phi,\label{eq:H1-family-size}\\
 \sum_{v\in V_a}\lambda_\phi(v)&=0\qquad(a\in[r]),\label{eq:lambda-part-zero}\\
 \sum_\phi\lambda_\phi(v)&=0,\label{eq:lambda-global-zero}\\
 \lambda_\phi(v)&=0\qquad(v\notin U_\phi).
 \label{eq:lambda-support}
\end{align}
Each transfer changes two family degrees by one at each point
of the transferred edge. The maximum degree bound therefore gives
\begin{equation}\label{eq:lambda-load-bounds}
 W:=\max_v\sum_\phi|\lambda_\phi(v)|
 \le W^0+O(\beta^{1/4}d)=O(\beta^{1/4}d).
\end{equation}

To correct the degrees, work in each part separately. Within each
family $\phi$, pair the positive units of $\lambda_\phi$ with the
negative units. Draw an arc labelled $\phi$ from the positive point
to the negative point of each pair. By
\eqref{eq:lambda-part-zero}--\eqref{eq:lambda-support}, the arcs
of this family lie in $U_\phi$ and the union over families is
Eulerian. Apply \cref{lem:pair-arcs}. For each added
pair or triangle, choose a family whose $U$-set contains all its
vertices. Such a family exists by \eqref{eq:family-incidence}.

Discard pairs of opposite arcs with the same label. Each remaining
pair $x\to y$ in $\phi$ and $y\to x$ in $\psi$ prescribes an exchange
$(\phi,\psi;x,y)$. It removes one incidence at $x$ and adds one at $y$
in $\phi$, with the reverse change in $\psi$. Both roots lie in
$U_\phi\cap U_\psi$. Since the additions preserve the divergence of
each label, the net degree change in each family is $-\lambda_\phi$.
At each point there are at most $W$ original arc ends and $5W$ added
arc ends. Hence there are $O(W)$ exchanges at each root and
$O(qW)$ in all.

To realise $(\phi,\psi;x,y)$, transfer the red edges of a transporter
from $\phi$ to $\psi$ and its blue edges from $\psi$ to $\phi$.
For $\phi\ne\psi$ and distinct $x,y\in U_\phi\cap U_\psi$ in the same
part, consider the transporters in $\mathfrak T(x,y)$ with all
internal points in the intersection, red edges in $E_{2,\phi}$ and
blue edges in $E_{2,\psi}$. We need enough such transporters for
every eligible tuple before the degree errors are known.

\begin{lemma}\label{lem:filtered-transporters}
With probability $1-q^{-\omega(1)}$, every eligible tuple
$(\phi,\psi;x,y)$ has at least
$\tfrac c2 u^{2h}(p_2/K)^h qd$ such transporters.
\end{lemma}
\begin{proof}
Fix a tuple and condition only on membership vectors of $x,y$
that make it eligible. The remaining points have independent vectors,
and each belongs to $U_\phi\cap U_\psi$ with probability at least
$u^2$. If all internal points of a transporter lie in this
intersection, each of its edges is eligible for the required label.
Given the membership vectors, each edge then receives its required
reserve type and label with probability at least $p_2/K$,
independently across edges. The bounds on transporter size and
the number of transporters give an expected count of at least
$c u^{2h}(p_2/K)^h qd$.

Generate each edge label from an independent uniform random number
and the membership vectors of its vertices. Given the root vectors,
the indicator for a transporter depends only on the vectors of its
internal points and the draws for its edges. Every edge contains an
internal point since $k\ge2$ and neither matching contains both roots.
Thus transporters with disjoint sets of internal points depend on
disjoint coordinates. By \emph{(H4)} the dependency degree is at most
$hLd$. Apply \cref{lem:dependency-chernoff} and take a union bound
over all tuples.
\end{proof}

Apply \cref{lem:greedy-choices} with $\omega=\beta^{1/4}$, using the
uniform distribution on the filtered family for each prescribed
exchange. We may take $C_*=\ell^{O(1)}$ by \emph{(H4)} and
\cref{lem:filtered-transporters}. The bounds on the total number of
requests and on the number at each root follow from
\eqref{eq:lambda-load-bounds}. The resulting transporters are
edge-disjoint. Every unused edge of $E_2$ still belongs to its
original family, so we may perform the exchanges in any order.
The two matchings in each transporter have equal size and lie in
both family sets. Thus the exchanges correct the degrees, preserve
all quotas and leave $E_4$ untouched. This gives
\begin{equation}\label{eq:exact-family-partition}
 H_{\mathrm{left}}=\dotcup_\phi H_\phi,
\end{equation}
with
\begin{equation}\label{eq:exact-family-targets}
 e(H_\phi)=Q_\phi,\qquad d_{H_\phi}=b_\phi,\qquad
 E_{4,\phi}\subseteq H_\phi\subseteq H[U_\phi].
\end{equation}

\subsection{Assigning edges to rows}\label{subsec:row-slots}

Within each family we must partition $H_\phi$ into matchings on
the vacant sets $R_i^{\mathrm{end}}\subseteq Q_i$. Give row $i$
exactly $q_i$ slots. A perfect matching between edges and slots
meets the quotas. The next lemma ensures that the edges assigned to
each row can also be made pairwise disjoint.

\begin{lemma}\label{lem:compatible-slots}
Let $G$ be a simple $k$-uniform hypergraph with $m=e(G)>0$ and
$\Delta(G)\le h$. Let $q_1,\dots,q_s$ be positive integers with
$\sum_iq_i=m$, and put $q^*=\max_iq_i$. For each $i$, give row $i$
a set $W_i$ of $q_i$ slots. The sets $W_i$ are pairwise disjoint.
Put $W=\bigcup_iW_i$.

Let $B$ be a bipartite graph with classes $E(G)$ and $W$. Suppose
that the parameters $0<\zeta\le \alpha/4\le1/4$ satisfy
\begin{align}
 \delta(B)&\ge \alpha m,\label{eq:slot-min-degree}\\
 e_B(X,Y)&\ge \alpha|X||Y|\quad\text{whenever }|X|,|Y|\ge\zeta m,\label{eq:slot-cut}\\
 khq^*&\le \alpha\zeta m/4,\label{eq:slot-delete}\\
 \alpha^3m^2/8&>m+3khq^*.
 \label{eq:slot-augment}
\end{align}
Then $B$ has a perfect matching in which the edges of $G$ assigned
to each row are pairwise vertex-disjoint.
\end{lemma}

\begin{proof}
Choose a maximum matching $\mathcal M$ subject to the condition that
the edges of $G$ assigned to each row are pairwise disjoint.
Put $a_0=khq^*$. Form $B_{\mathcal M}$ by deleting $(e,s)$ with
$s\in W_i$ whenever $e$ meets another edge assigned to row $i$.
Each edge of $G$ meets at most $kh$ assigned edges, each of which
blocks at most $q^*$ slots. Conversely, the row of any slot contains
at most $q^*$ assigned edges, each blocking at most $kh$ edges of
$G$. Thus each vertex loses at most $a_0$ neighbours, and
$B_{\mathcal M}$ still contains $\mathcal M$.
By \eqref{eq:slot-delete}, $\delta(B_{\mathcal M})\ge \alpha m/2$ and
\[
 e_{B_{\mathcal M}}(X,Y)\ge \alpha|X||Y|-a_0|X|
 \ge \tfrac12\alpha|X||Y|\qquad(|X|,|Y|\ge\zeta m).
\]
Suppose $\mathcal M$ is imperfect. Choose an unmatched edge $x$ of
$G$ and an unmatched slot $y$. Every neighbour of $x$ or $y$ in
$B_{\mathcal M}$ is matched, since an unmatched neighbour would give
an immediate augmentation. Let $A$ consist of the edges of $G$
matched to neighbours of $x$, and let $Z$ consist of the slots
matched to neighbours of $y$. Both sets have size at least
$\alpha m/2\ge\zeta m$. The cut bound gives at least $\alpha^3m^2/8$ edges
$az$ between them, each yielding a walk $x,s_1,a,z,b,y$ with
$s_1=\mathcal M(a)$ and $b=\mathcal M^{-1}(z)$. Discard the at most
$m$ choices with $a=b$. All remaining walks are alternating paths.

On such a path, consider replacing $as_1,bz$ by $xs_1,az,by$. By the
definition of $B_{\mathcal M}$, no new assignment conflicts with an
unchanged one. Moreover, $x\cap a=a\cap b=\varnothing$ since $a$
and $b$ occupied $s_1$ and $z$, respectively. A conflict can therefore
arise only if $x$ meets $b$ and $s_1,y$ belong to the same row.
There are at most $kh$ choices for $b$ and, for each, at most $q^*$
choices for $s_1$. Each pair determines $az$. Since
\eqref{eq:slot-augment} gives more than $m+a_0$ initial choices for
$az$, some path augments $\mathcal M$, a contradiction.
\end{proof}

The leftover hypergraph and the quotas depend on the reserve draws.
We therefore need a single event on which the slot argument works
for all admissible choices. In the following theorem $Y_i$ denotes
the random set available to row $i$.

\begin{theorem}\label{thm:uniform-reservoir}
Fix $k\ge2$ and constants $0<A\le B$.  Let $J$ be a simple $k$-uniform hypergraph with
\[
 m_0=e(J),
 \qquad
 \Delta(J)\le h_0.
\]
For each row $i\in[s]$, include each vertex in $Y_i\subseteq V(J)$
with probability $\theta$, independently over row--vertex pairs.
Independently of these draws, include each $e\in E(J)$ in a protected
reserve $E^*$ with probability $t_e\in[t,1]$ for $t>0$, independently over edges.

Let $h>0$ and put
\begin{align*}
 \alpha_0&=\min\{A/(2B),1/(4B)\}\theta^k,\\
 \alpha&=\min\{\alpha_0/4,\theta^k/8\},
 \qquad
 \zeta=\alpha/4,
 \qquad
 \iota=\zeta A/(4B),\\
 f_0&=\zeta Atm_0,
 \qquad
 \Gamma=\frac{\theta^k\iota s}{8(kh+1)}.
\end{align*}
Assume
\begin{align}
 \theta^ks&\gg\log(m_0+s),\label{eq:UR1}\\
 \frac{\theta^km_0}{kh_0+1}&\gg\log s,\label{eq:UR2}\\
 t\theta^km_0&\gg\log s,\label{eq:UR3}\\
 \Gamma&\gg\log(\mathrm e m_0/f_0),\label{eq:UR4}\\
 \Gamma f_0&\gg s+\log m_0,\label{eq:UR5}\\
 \frac{khB}{As}&=o(\alpha\zeta),\label{eq:UR6}\\
 \alpha^3tm_0&\longrightarrow\infty.
 \label{eq:UR7}
\end{align}
Then, with probability $1-o(1)$, the following holds simultaneously
for every $G\subseteq J$ and every vector $(q_i)_{i\in[s]}$ of positive
integers satisfying
\begin{align}
 E^*&\subseteq G,
 &\Delta(G)&\le h,\label{eq:UR-instance1}\\
 Atm_0&\le e(G)\le Btm_0,
 &Atm_0/s&\le q_i\le Btm_0/s,\label{eq:UR-instance2}\\
 &&\sum_iq_i&=e(G).
 \label{eq:UR-instance3}
\end{align}
There is a partition
\[
 E(G)=B_1\dot\cup\cdots\dot\cup B_s
\]
where each $B_i\subseteq J[Y_i]$ is a matching with $|B_i|=q_i$.
Both $G$ and the quotas may depend arbitrarily on the entire reservoir
experiment.
\end{theorem}

\begin{proof}
For the minimum degree bound we count the reservoirs containing
each edge and the protected edges in each reservoir.
By Chernoff's inequality and \eqref{eq:UR1}, with high probability
every edge lies in at least $\theta^ks/2$ row reservoirs.
For a fixed row, the edge indicators have dependency degree at most
$kh_0$. Thus \cref{lem:dependency-chernoff} gives at least
$\theta^km_0/2$ edges of $J$ in the reservoir except with probability
$\exp(-\Omega(\theta^km_0/(kh_0+1)))$. Given a reservoir containing
this many edges of $J$, each belongs to $E^*$ independently with
probability at least $t$. Chernoff's inequality gives at least
$t\theta^km_0/4$ protected edges there. The bounds
\eqref{eq:UR2}--\eqref{eq:UR3} allow a union bound over the rows.

For the cut bound we show that, with high probability,
\begin{equation}\label{eq:uniform-cut-event}
 \sum_{i\in I}e(F[Y_i])\ge \tfrac12\theta^k|I|e(F)
\end{equation}
for every $F\subseteq J$ with $\Delta(F)\le h$ and $e(F)\ge f_0$
and every $I\subseteq[s]$ with $|I|\ge\iota s$. For fixed $F,I$,
the indicators that edges of $F$ lie in $Y_i$, for $i\in I$, have
dependency degree at most $kh$ because different rows use independent
draws. By the lower tail bound in \cref{lem:dependency-chernoff}, the
failure probability is at most
$\exp(-\theta^k|I|e(F)/(8(kh+1)))\le e^{-\Gamma e(F)}$.
For $f=e(F)$ there are at most $(\mathrm e m_0/f)^f 2^s$ pairs.
Summing over $f\ge f_0$ gives a total failure probability of $o(1)$
by \eqref{eq:UR4}--\eqref{eq:UR5}.

Fix an outcome satisfying the above bounds and take any admissible
$G,(q_i)$. Put $m=e(G)$ and give row $i$ its $q_i$ slots. Form the
bipartite graph $\mathcal B$ by joining each edge $e\in E(G)$ to
all slots in each row $i$ with $e\subseteq Y_i$. The bound on the
number of reservoirs containing $e$ gives it at least
$(\theta^ks/2)(Atm_0/s)\ge (A/(2B))\theta^km$ neighbours.
Since $G$ contains every protected edge, each slot has at least
$t\theta^km_0/4\ge\theta^km/(4B)$ neighbours. This proves
\eqref{eq:slot-min-degree}.

For \eqref{eq:slot-cut}, take $X\subseteq E(G)$ and $Y\subseteq W$
with $|X|,|Y|\ge\zeta m$. Since $|X|\ge f_0$ and $\Delta(X)\le h$,
fewer than $\iota s$ rows satisfy $e(X[Y_i])<\theta^k|X|/2$.
Otherwise these rows would violate \eqref{eq:uniform-cut-event}.
They account for at most $\iota s q^*\le\zeta Atm_0/4\le|Y|/4$
slots of $Y$. The remaining slots give
$e_{\mathcal B}(X,Y)\ge(3/8)\theta^k|X||Y|\ge \alpha|X||Y|$.
Now $khq^*/m\le khB/(As)=o(\alpha\zeta)$ gives \eqref{eq:slot-delete}.
Since $\alpha^3m\ge A \alpha^3tm_0\to\infty$ and $khq^*\le m/16$,
\eqref{eq:slot-augment} also holds. \Cref{lem:compatible-slots}
gives the partition for every admissible $G$ and $(q_i)$ on this
same outcome.
\end{proof}

\subsection{The Proof of Proposition~\ref{prop:completion-interface}}\label{subsec:global-event}

We first show that the estimates for all families hold on a single
event. We then fix the setup and complete any admissible assignment.

Condition only on the common sets and suppose they satisfy the
estimates in \cref{lem:L1} that involve them alone.
For each family $\phi$, apply
\cref{thm:uniform-reservoir} with $J_\phi=H[U_\phi]$,
$s=|I_\phi|$, $E^*=E_{4,\phi}$ and $Y_i=R_i^{\mathrm{end}}$.
Under this conditioning the row--point draws are independent, with
$\Prb(v\in R_i^{\mathrm{end}})=\theta=\rho/(2u)=\tfrac12\ell^{-4}$
for $i\in I_\phi$ and $v\in U_\phi$. The indicators of protection
are independent across edges and independent of the row--point
draws. By \eqref{eq:E4-probability}, each edge is protected with
probability at least $t=p_4/(2Ku^k)=p/(8Ku^k)$. The common sets give
\begin{align}
 m_0=e(J_\phi)&=(1+o(1))u^kqd,\label{eq:completion-m0}\\
 h_0=\Delta(J_\phi)&\le2u^{k-1}d.\label{eq:completion-h0}
\end{align}
In \cref{thm:uniform-reservoir} take $h=2pd/(Ku)$, $A=4$ and $B=16$.
Since $s=(1+o(1))d/K$, we have
\[
 \alpha\asymp\theta^k,\quad\zeta\asymp\theta^k,\quad
 f_0\asymp\theta^k p qd/K,\quad
 \Gamma\asymp\theta^{2k}u/p.
\]
For \eqref{eq:UR1}--\eqref{eq:UR7}, we use
\eqref{eq:explicit-hierarchy} to obtain
\begin{align*}
 \theta^k d/K&\gg\log q,& \theta^k u q&\gg\log q,\\
 \theta^k p qd/K&\gg\log q,&
 \Gamma&=\Theta(\ell^{P_*-12-8k})\gg\log q,\\
 \Gamma f_0/s&\asymp\theta^{3k}u q\longrightarrow\infty,&
 \theta^{3k}p qd/K&\longrightarrow\infty.
\end{align*}
Here $\log(\mathrm e m_0/f_0)=O(\log\ell)$, and
\begin{equation}\label{eq:completion-key-condition}
 \frac{khB}{As}=O(p/u)=o(\theta^{2k})=o(\alpha\zeta)
\end{equation}
since $(p/u)/\theta^{2k}=O(\ell^{-P_*+12+8k})$.
After the union bound over cuts, the tail exponent is still
$\Omega(\Gamma f_0)$. For the edge and row estimates it is at least
$q/\ell^{O(1)}$. Hence the conditional probability of failure in
any of the $K$ families is $q^{-\omega(1)}$.

In the original experiment each of the events in
\cref{lem:L1,lem:covering-supply,lem:filtered-transporters} fails
with probability $q^{-\omega(1)}$. Combining these bounds with the
reservoir estimate on good common sets gives a simultaneous event
$\mathcal E_{\mathrm{global}}$ of probability $1-q^{-\omega(1)}$
without conditioning the reservoir draws on the covering edges
or the choice of companions.

Fix an outcome in $\mathcal E_{\mathrm{global}}$. Choose $T_i$ by
\cref{lem:exact-prebalance}, fix the instruction sets given by
\cref{prop:universal-router} and install $A_i$ by \cref{lem:L2}.
With $Q$ and all $X_i$ now fixed, take any matching of allowed
assignments satisfying the hypotheses of \cref{prop:completion-interface}.
Construct $C_i$, $H_\phi$ and the quotas as above. These choices
may depend on the entire outcome.

Each edge of $C_i$ has one root outside $S_i$ and all its companions
in $R_i^{\mathrm{cov}}$. Thus $Q_i=R_i\setminus V(C_i)$ still
contains $R_i^{\mathrm{end}}$. By \eqref{eq:exact-family-targets}
and the bounds on $b_\phi$ and $Q_\phi$, we have
$\Delta(H_\phi)\le2pd/(Ku)$ and $e(H_\phi)=(1+o(1))pqd/K$.
Using $p_4=p/4$ and \eqref{eq:quota-asymptotic}, we obtain
$e(H_\phi)/(tm_0)=8+o(1)$ and $q_i/(tm_0/s)=8+o(1)$.
Also, by \eqref{eq:exact-family-targets}, $H_\phi$ lies in $J_\phi$,
contains $E_{4,\phi}$ and satisfies $\sum_{i\in I_\phi}q_i=e(H_\phi)$.
This verifies \cref{eq:UR-instance1,eq:UR-instance2,eq:UR-instance3},
so we obtain matchings $B_i\subseteq H[R_i^{\mathrm{end}}]$ with
\begin{equation}\label{eq:family-completion}
 E(H_\phi)=\dotcup_{i\in I_\phi}B_i,
 \qquad
 |B_i|=q_i.
\end{equation}
After assigning $B_i$, the vacant positions form the set
$R_i'=Q_i\setminus V(B_i)$. Since the matching $B_i$ fills exactly
$\kappa_a q_i$ positions in $V_a$, \eqref{eq:row-quota-profile} gives
\begin{equation}\label{eq:terminal-part-cardinality}
 |R_i'\cap V_a|=|T_i\cap V_a|
\end{equation}
in every part. Within family $\phi$ the matchings $B_i$ have
combined degree vector $d_{H_\phi}=b_\phi$. Subtracting this vector
from the sum of the indicators of $Q_i$ over the family and using
the definition of $b_\phi$ gives
\begin{equation}\label{eq:terminal-multiset}
 \sum_{i\in I_\phi}\1_{R_i'}
 =
 \sum_{i\in I_\phi}\1_{T_i}.
\end{equation}
Together with \eqref{eq:terminal-part-cardinality}, the restriction
of this identity to each part gives the two balances required in
\eqref{eq:universal-router-terminal}.

Before switching, row $i$ consists of
\[
 M_i^0=A_i\dot\cup P_i\dot\cup C_i\dot\cup B_i.
\]
These rows partition $E(H)$ by
\cref{eq:H-left,eq:exact-family-partition,eq:family-completion}.
The number of edges in row $i$ is
\[
 e(A_i)+(r_i-f_i)+kf_i+\bigl(q_i^0-(k-1)f_i\bigr)=q.
\]
The row has degree two on $T_i$, zero on $R_i'$ and one elsewhere.
Apply \cref{prop:universal-router} in each part and perform the
selected switches simultaneously by \cref{lem:L2}. They remove one
incidence at each doubled point and add one at each vacancy while
preserving the row sizes and the edge partition. Every row is now
a perfect matching. Only installed edges of $A$ move, so
$P_i\subseteq M_i$ for every $i$, where $M_i$ is the resulting
matching in row $i$. This proves \cref{prop:completion-interface}.

\subsection{Fractional assignments and weighted matchings}\label{sec:bulk}

Fix the setup from \cref{subsec:global-event}. We construct a
fractional perfect matching on the allowed assignments and use it
to sparsify the assignment hypergraph.

The full assignment hypergraph has one vertex for each $e\in E(H)$
and one for each $(i,v)\in[d]\times V$. Assigning $e$ to row $i$
corresponds to the $(k+1)$-edge $\{e\}\cup\{(i,v):v\in e\}$.
Let $B$ be the incidence operator of the full hypergraph. In a target vector
$r=(x,y_1,\dots,y_d)\in\R^{E(H)}\times(\R^V)^d$, $x$ is
indexed by the edges of $H$ and $y_i$ by the points in row $i$.

The right inverse in \emph{(H2)} lets us adjust the row degrees
while keeping the total weight on each edge fixed.

\begin{lemma}\label{lem:assignment-image}
The vector $r$ belongs to $\im B$ if and only if
\begin{equation}\label{eq:assignment-compatible}
 y_i\in\cW_{\bm\kappa}\quad(i\in[d]),
 \qquad \sum_{i=1}^dy_i=C_Hx.
\end{equation}
In this case there is $z=(z_{e,i})$ with $Bz=r$ and
\begin{equation}\label{eq:assignment-rightinverse}
 \|z\|_\infty\le \frac{1+2L}{d}\|r\|_\infty.
\end{equation}
\end{lemma}

\begin{proof}
Each column of $B$ satisfies \eqref{eq:assignment-compatible}.
Conversely, under these conditions put $z_i=x/d+R_H(y_i-C_Hx/d)$.
Both $y_i$ and $C_Hx$ lie in $\cW_{\bm\kappa}$, the domain of $R_H$.
By linearity and \eqref{eq:assignment-compatible}, the corrections
sum to zero, so $\sum_i z_i=x$. Also \emph{(H2)} gives $C_Hz_i=y_i$.
Since $H$ is $d$-regular, $\|C_Hx/d\|_\infty\le\|x\|_\infty$.
Now \eqref{eq:assignment-rightinverse} follows from \emph{(H2)}.
\end{proof}

We next bound the error from discarding forbidden assignments.

\begin{lemma}\label{lem:local-loss}
Each vertex of $\cH$ has degree $d$ in the full assignment
hypergraph. At most $\delta d$ assignments through it are forbidden, where
$\delta=O(\sqrt\sigma+p)=o(1)$.
\end{lemma}

\begin{proof}
In the full hypergraph, $e$ has one assignment per row and $(i,v)$
has one per edge of $H$ through $v$. For an edge $e$ of $Q$, a row
$i$ is forbidden precisely when some point of $e$ lies in $R_i$
or is covered by $A_i$. The bounds on the common sets and on
$\Delta(A)$ rule out at most $O(\sigma d+\sqrt\sigma d)$ rows.

For $(i,v)$ with $v\in X_i$, deleting $A\cup E_0$ removes
$O((\sqrt\sigma+p)d)$ assignments. We must also exclude edges through
$v$ meeting any of the $O(\sigma q)$ points outside $X_i$.
By \emph{(H1$^+$)}, each such point lies in at most $O(d/q)$ edges
with $v$, accounting for at most $O(\sigma d)$ further assignments.
\end{proof}

This local bound allows us to correct the weights iteratively.

\begin{proposition}\label{prop:positive-fractional}
The allowed assignment hypergraph $\cH$ has a fractional perfect
matching $w$ with
\begin{equation}\label{eq:fractional-uniform}
 w_{e,i}=\frac{1+O(\delta)}{d}
\end{equation}
on every allowed assignment.
\end{proposition}

\begin{proof}
Let $b$ be the indicator of $V(\cH)$ in the full assignment hypergraph.
By \eqref{eq:token-physical-identity}, \eqref{eq:surviving-profile}
and \cref{lem:assignment-image}, we have $b\in\im B$.
Give each allowed assignment weight $1/d$ and all others weight
zero. The residual $r=b-Bw$ is supported on $V(\cH)$, lies in
$\im B$ and satisfies $\|r\|_\infty\le\delta$ by \cref{lem:local-loss}.

Solve $Bz=r$ with $\|z\|_\infty\le K_0\|r\|_\infty/d$, where
$K_0=1+2L$. Add to $w$ only the restriction $z_{\rm allow}$ to
allowed assignments. The new residual $r'=r-Bz_{\rm allow}=Bz_{\rm forb}$
again lies in $\im B$ and is supported on $V(\cH)$, since both
$b$ and the updated weighted degrees vanish elsewhere. At each vertex
of $\cH$, at most $\delta d$ forbidden assignments contribute to $r'$.
Hence $\|r'\|_\infty\le K_0\delta\|r\|_\infty$. For large $q$ we have
$K_0\delta<1/2$, so the sum of the absolute corrections on each
allowed assignment is $O(\delta/d)$. The limiting weights are positive and
satisfy $Bw=b$.
\end{proof}

For the sparsification and the weighted matching, set
\begin{equation}\label{eq:bulk-explicit-parameters}
\begin{gathered}
 \xi=1/8,\quad d_*=q^\xi,\quad \delta_0=1/2,\quad r_0=k+1,\quad
 \eps_0=1/(100(k+1)^2),\\
 \zeta_*=d_*^{-1/4},\qquad b=\eps_0/64,\qquad \beta=q^{-b}.
\end{gathered}
\end{equation}
Write $N_0=qd$ and $M=e(Q)$. Combining \eqref{eq:installer-size-degree}
with $e(E_0)=O(pqd)$ and $p=o(\sigma)$ gives
\begin{equation}\label{eq:counting-bulk-size}
 N_0-M=e(A)+e(E_0)=O(\sigma N_0),\qquad \sigma=(\log q)^{-2}.
\end{equation}
Summing \eqref{eq:token-physical-identity} over the points shows
that $\cH$ has $(k+1)M$ vertices.

With the reserves and the $A_i$ fixed, form $\cH'$ by retaining each
allowed assignment $f$ independently with probability
$\pi_f=d_*w_f$. By \cref{lem:local-loss} and
\eqref{eq:fractional-uniform},
\begin{equation}\label{eq:counting-retention-probability}
 \delta=O((\log q)^{-1}),\qquad
 \pi_f\le(1+C\delta)d_*/d.
\end{equation}

The fractional matching fixes the expected degrees, while the
retention bound controls the codegrees.

\begin{lemma}\label{lem:sparsified-assignment}
For each fixed choice of the reserve and installation data, with
probability $1-o(1)$ uniformly in those data, we have
\begin{align}
 d_{\cH'}(z)&=(1\pm d_*^{-1/4})d_*\quad\text{for every vertex }z,
   \label{eq:sparsified-degrees}\\
 \Delta_2(\cH')&\le C_0
   \label{eq:sparsified-codegree}
\end{align}
for a constant $C_0$ depending only on the fixed framework parameters.
\end{lemma}

\begin{proof}
The probabilities are less than one by
\eqref{eq:counting-retention-probability} and $d=\Omega(q)$.
The fractional matching gives each vertex expected degree $d_*$
in $\cH'$. By Chernoff's inequality, \eqref{eq:sparsified-degrees}
fails with probability at most $2\exp(-c d_*^{1/2})$ at each of
the $q^{O(1)}$ vertices.

A pair involving a vertex indexed by an edge of $Q$ lies in at
most one assignment. Two row--point vertices in different rows
lie in none. For a pair in the same row, the codegree is $O(d/q)$
in $\cH$ by \emph{(H1$^+$)}, so its expectation in $\cH'$ is at
most $Cq^{-7/8}$. With $L$ as in \emph{(H1$^+$)}, choose an integer
$C_0$ with $7C_0/8>L+4$. The factorial moment bound gives probability
at most $(Cq^{-7/8})^{C_0}/C_0!$ that the codegree reaches $C_0$.
A union bound over the vertices and the $O(q^{L+2})$ relevant pairs
proves both estimates.
\end{proof}

The weighted matching theorem of Ehard, Glock and
Joos~\cite[Theorem~1.2]{EGJ} lets us control the vacancies in each
row and the unassigned edges through each point simultaneously.

\begin{theorem}\label{thm:EGJ}
Fix $r_0\ge2$ and $\delta_0\in(0,1)$. Put $\eps_0=\delta_0/(50r_0^2)$.
There is $\Delta_0$ such that the following holds for $\Delta\ge\Delta_0$.
Let $\cG$ be an $r_0$-uniform hypergraph with
\[
 \Delta(\cG)\le\Delta,\qquad
 \Delta_2(\cG)\le\Delta^{1-\delta_0},\qquad
 e(\cG)\le\exp(\Delta^{\eps_0^2}).
\]
Let $\mathscr W$ be a collection of at most $\exp(\Delta^{\eps_0^2})$
nonnegative edge-weight functions. Then there is a matching $M$ such that
every $\omega\in\mathscr W$ with
$\omega(E(\cG))\ge\Delta^{1+\delta_0}\max_e\omega(e)$ satisfies
\[
 \omega(M)=(1\pm\Delta^{-\eps_0})\frac{\omega(E(\cG))}{\Delta}.
\]
\end{theorem}

We preserve a prescribed prefix by applying the theorem to the
hypergraph on the uncovered vertices.

\begin{lemma}
\label{lem:weighted-residual-completion}
Fix an assignment matching $\mathcal P_0$ in $\cH$ and let
$U=V(\cH)\setminus V(\mathcal P_0)$ be the vertices it does not cover.
Let $\mathcal G$ be a spanning subhypergraph of $\cH[U]$. For
$(\log q)^{-2}\le\alpha\le1$, $0\le\zeta\le q^{-1/64}$ and
$\widehat d=d_*\alpha^k$, suppose that
\[
 d_{\mathcal G}(z)=(1\pm\zeta)\widehat d\quad(z\in U),
 \qquad\Delta_2(\mathcal G)\le C_0.
\]
Then $\mathcal P_0$ extends to an assignment matching $\mathcal P$
satisfying \eqref{eq:Fi-profile}, \eqref{eq:leftover-degree} and
\eqref{eq:leftover-identity}, with the original row of each assignment in $\mathcal P_0$ preserved.
The estimates are uniform over $\mathcal P_0,\mathcal G,\alpha,\zeta$.
\end{lemma}

\begin{proof}
Take $r_0,\delta_0,\eps_0$ as in \eqref{eq:bulk-explicit-parameters}
and put $\Delta=\lceil(1+\zeta)\widehat d\rceil$. Then
$\mathcal G$ has maximum degree at most $\Delta$, and
$C_0\le\Delta^{1/2}$ for large $q$.

For each row $i$ take $S_i^{\rm row}=\{(i,x):x\in X_i\}$ and for
each point $v$ take $S_v^{\rm pt}=\{e\in E(Q):v\in e\}$.
Both are vertex sets in $\cH$, where we identify an edge of $Q$
with its corresponding vertex. For each such set $S$, give
$f\in E(\mathcal G)$ weight $W_S(f)=|f\cap S|$.
There are at most $d+kq$ weight functions and at most $qd^2$ edges
in $\mathcal G$. Both bounds suffice for \cref{thm:EGJ} since
$\Delta\ge q^{1/8}(\log q)^{-2k}$.

Put $g=|S\cap U|$. Summing degrees over $S\cap U$ gives
$W_S(E(\mathcal G))=(1\pm\zeta)\widehat d g$.
For $g\ge4r_0\sqrt\Delta$ the total weight is at least
$\Delta g/2\ge\Delta^{3/2}\max_f W_S(f)$.
By \cref{thm:EGJ}, a single matching $\mathcal M$ satisfies the
weight estimate for every such set. Since $W_S(\mathcal M)$ counts
the vertices of $S\cap U$ covered by the matching and
$\Delta=(1+O(\zeta+\widehat d^{-1}))\widehat d$, at most $\tau_q g$
vertices of $S\cap U$ remain uncovered, where
\[
 \tau_q=C(\zeta+\widehat d^{-\eps_0}+\widehat d^{-1})=o(\beta).
\]
The last estimate follows from $\widehat d\ge q^{1/8}(\log q)^{-2k}$
and $b=\eps_0/64$.

If no set has $g\ge4r_0\sqrt\Delta$, take $\mathcal M=\emptyset$.
For every set below the threshold,
$g<4r_0\sqrt\Delta=O(q^{1/16})=o(\beta\min\{q,d\})$
even before we add $\mathcal M$. Since $\mathcal M$ uses only
vertices of $U$, the union $\mathcal P=\mathcal P_0\cup\mathcal M$
is a matching. Combining the two bounds gives
\begin{equation}\label{eq:bulk-total-error}
 |S_i^{\rm row}\setminus V(\mathcal P)|\le k\beta q,\qquad
 |S_v^{\rm pt}\setminus V(\mathcal P)|\le\beta d,
\end{equation}
since $|S_i^{\rm row}|\le kq$ and $|S_v^{\rm pt}|\le d$.

By \eqref{eq:Fi-profile}, the first bound gives $f_i\le\beta q$.
The second bounds $d_{\mathcal L}(v)$ by $\beta d$ for each $v$.
Together with \eqref{eq:leftover-identity}, these verify the
conditions of \cref{prop:completion-interface}.
\end{proof}

\begin{proof}[Proof of Theorem~\ref{thm:deterministic-main}]
Choose a sparsification as in \cref{lem:sparsified-assignment} and
apply \cref{lem:weighted-residual-completion} with the empty prefix,
$\mathcal G=\cH'$, $\alpha=1$ and $\zeta=\zeta_*$.
The resulting assignment extends to a resolution by
\cref{prop:completion-interface}.
\end{proof}

\section{The Proof of Theorem~\ref{thm:deterministic-counting}}\label{sec:counting}

Keep the setup and the weights $w_f$ from \cref{sec:bulk}.
Write $N_0=qd$, $M=e(Q)$ and $d_*=q^{1/8}$ as in
\eqref{eq:bulk-explicit-parameters} and \eqref{eq:counting-bulk-size}.
We count ordered prefixes and bound the number that lead to each
labelled resolution.

Let $\mathcal R_{\mathrm{lab}}(H)$ count
resolutions with rows labelled by $[d]$. Thus
\begin{equation}\label{eq:counting-labelled}
 \mathcal R_{\mathrm{lab}}(H)=d!R(H).
\end{equation}

\subsection{Random greedy prefixes}\label{subsec:greedy-prefixes}

We apply \cref{lem:decreasing-counts} to control the residual
degrees and hence the number of choices at each greedy step.

\begin{lemma}\label{lem:counting-greedy-prefix}
Fix an integer $r_0\ge2$ and constants $C_0,C_*,c_*>0$. Let
$\mathcal G$ be an $r_0$-uniform hypergraph on $r_0M$ vertices, with
\[
 c_*q^2\le M\le q^{C_*},\qquad d_*=q^{1/8},\qquad
 d_{\mathcal G}(x)=(1\pm d_*^{-1/4})d_*,\qquad \Delta_2(\mathcal G)\le C_0.
\]
Put $\vartheta=(\log q)^{-2}$, $m=\lfloor(1-\vartheta)M\rfloor$,
$p_j=1-j/M$ and $\varepsilon_q=q^{-1/64}$. Starting with
$\mathcal G_0=\mathcal G$, at each step choose a uniformly random edge
of the current hypergraph and delete its vertices. With probability
$1-q^{-\omega(1)}$, uniformly over all such $\mathcal G$, the process
reaches step $m$ and for every $0\le j\le m$ we have
\begin{align}
 d_{\mathcal G_j}(x)
    &=(1\pm\varepsilon_q)d_* p_j^{r_0-1}
       &&(x\in V(\mathcal G_j)),\label{eq:counting-greedy-degree}\\
 e(\mathcal G_j)
    &=(1\pm\varepsilon_q)Md_* p_j^{r_0}.
       \label{eq:counting-greedy-edge}
\end{align}
\end{lemma}

\begin{proof}
Apply \cref{lem:decreasing-counts} with $N=M$, $n=d_*$, $s=a=r_0-1$,
$\eta=2d_*^{-1/4}$ and time interval $[0,m]$. For any fixed $C$,
$e_j=\eta p_j^{-C}\le2q^{-1/32}(\log q)^{2C}=o(\varepsilon_q)$
and $(Mp_j)^{-1}+(d_*p_j^a)^{-1}=o(e_j)$. The initial degrees satisfy
the required bound. Track each degree until the corresponding vertex
is deleted. While all active degrees satisfy their bounds, summing
them over the $r_0Mp_j$ remaining vertices gives
$e(\mathcal G_j)=(1\pm e_j)Md_* p_j^{r_0}>0$.

For a remaining vertex $x$, put $h_x=d_{\mathcal G_j}(x)$. Choosing
an edge $f$ avoiding $x$ removes $L_x(f)\le r_0C_0$ edges through $x$.
For each edge $e$ through $x$, count the choices of $f$ meeting it
by summing degrees over $e\setminus\{x\}$. Choices containing $x$
or meeting $e\setminus\{x\}$ more than once contribute an overcount
of $O(C_0)$ per edge $e$ by the pair codegree bound. Thus
\begin{equation}\label{eq:counting-loss-identity}
 U_x:=\sum_{f:\,x\notin f}L_x(f)
   =\sum_{e\ni x}\sum_{y\in e\setminus\{x\}} d_{\mathcal G_j}(y)
       +O(C_0h_x)
   =a h_xd_* p_j^a\bigl(1+O(e_j+(d_* p_j^a)^{-1})\bigr).
\end{equation}
The count retires with probability
$h_x/e(\mathcal G_j)=O(1/(Mp_j))$. With zero loss on retirement,
the conditional expected loss is
\[
 \frac{U_x}{e(\mathcal G_j)}
 =\frac{a h_x}{Mp_j}+O(e_j d_* p_j^{a-1}/M).
\]
The tracking lemma bounds the failure probability by
$2r_0M\exp(-\Omega(d_*^{1/2}))=q^{-\omega(1)}$. Summing the degrees
of the remaining vertices gives the edge counts.
\end{proof}

Take a fresh sparsification by retaining each allowed assignment $f$
independently with probability $\pi_f=d_*w_f$ and run the greedy
process. By \cref{lem:sparsified-assignment},
the degree and codegree bounds hold with probability $1-o(1)$.
Conditional on any such hypergraph, apply
\cref{lem:counting-greedy-prefix} with $r_0=k+1$.
The bounds on $M$ follow from \eqref{eq:counting-bulk-size} and
\emph{(H1$^+$)}.

Call the joint outcome \emph{good} if the sparsification meets the
degree and codegree bounds and the process reaches step $m$ with
the greedy estimates valid throughout. By uniformity this event has probability $1-o(1)$.
An ordered prefix $\boldsymbol h=(h_1,\dots,h_m)$ is \emph{good}
if it occurs in some good outcome.

The next lemma ensures that the row of each prefix edge can be
read off from the completed resolution.

\begin{lemma}\label{lem:counting-prefix-completion}
Every good prefix extends to a labelled resolution of $H$ that
retains the row assignment of every $h_j$.
\end{lemma}

\begin{proof}
Fix a good outcome in which the prefix occurs and put
$\mathcal P_0=\{h_1,\ldots,h_m\}$. After $m$ steps the residual
hypergraph spans the vertices of $\cH$ left uncovered by
$\mathcal P_0$ and contains only allowed assignments.
By \eqref{eq:counting-greedy-degree} and the inherited codegree
bound $C_0$, we may apply \cref{lem:weighted-residual-completion}
with $\alpha=p_m\ge\vartheta$ and $\zeta=\varepsilon_q$.
This extends $\mathcal P_0$ to a matching satisfying the hypotheses
of \cref{prop:completion-interface}, which completes the matching
without changing any assigned row.
\end{proof}

\subsection{Counting resolutions}\label{subsec:counting-resolutions}

\begin{proof}[Proof of Theorem~\ref{thm:deterministic-counting}]
Fix a good prefix. By \eqref{eq:counting-retention-probability}
and independence, all its assignments are retained
with probability at most $((1+C\delta)d_*/d)^m$. Given a retained
hypergraph on which this prefix gives a good outcome, the probability
of choosing it is the product of the reciprocal edge counts, at most
$\prod_{j<m}((1-\varepsilon_q)Md_* p_j^{k+1})^{-1}$ by
\eqref{eq:counting-greedy-edge}. On every other retained hypergraph
the conditional probability of a good outcome with this prefix is
zero. Averaging bounds the joint probability by the product of
the two bounds.

Map each good prefix to a labelled resolution given by
\cref{lem:counting-prefix-completion}. Each labelled resolution fixes one
assignment for each of the $M$ bulk edges. Since completion preserves
the assigned rows, every prefix mapped to this resolution is an
ordered list of distinct assignments from that set. There are at
most $(M)_m=M^m\prod_{j<m}p_j$ such lists. Summing over the good
prefixes and cancelling $d_*$ gives
\[
 1-o(1)\le \mathcal R_{\mathrm{lab}}(H)(M)_m
 \left(\frac{1+C\delta}{(1-\varepsilon_q)Md}\right)^m
 \prod_{j<m}p_j^{-(k+1)}.
\]
The multiplicity bound cancels one power of the remaining fraction
at each step. Taking logarithms and using $(\delta+\varepsilon_q)m=o(M)$
gives
\begin{equation}\label{eq:counting-resolution-lower}
 \log\mathcal R_{\mathrm{lab}}(H)
   \ge m\log d+k\sum_{j=0}^{m-1}\log p_j-o(M).
\end{equation}
By \eqref{eq:counting-bulk-size} and $d\le q^L$, the edges
outside the prefix cost $(N_0-m)\log d=O(N_0(\log q)^{-2}\log d)=o(N_0)$
in the logarithm. Integral comparison gives
\[
 \sum_{j=0}^{m-1}\log p_j
 =M\int_0^{m/M}\log(1-t)\,dt+O(\log(1/p_m))
 =-M+o(M),
\]
since the omitted tail contributes $O(Mp_m\log(1/p_m))$ and
$p_m=\vartheta+O(M^{-1})$. The sum therefore contributes $-kM+o(M)$
to \eqref{eq:counting-resolution-lower}. As $M=N_0-o(N_0)$ and
$(N_0-m)\log d=o(N_0)$, we conclude that
\begin{equation}\label{eq:counting-lower-final}
 \log\mathcal R_{\mathrm{lab}}(H)\ge qd(\log d-k-o(1)).
\end{equation}

Dai, Divoux and Kelly~\cite[Theorem~3]{DaiDivouxKelly} show that,
for fixed $k$, a $k$-uniform $d$-regular hypergraph on $n$ vertices
with maximum codegree $o(c)$ has at most $((1+o(1))c/\mathrm e^k)^{dn/k}$
proper $c$-edge-colourings when $c=(1+o(1))d$. Here $c=d$ and
$n=kq$. By \emph{(H1$^+$)}, $\Delta_2(H)/d\le L\max\{d^{-1},q^{-1}\}
=O(q^{-1})$. In a proper $d$-edge-colouring every colour appears
exactly once at each vertex. These colourings therefore correspond
bijectively to labelled resolutions. This upper bound matches the lower
bound in \eqref{eq:counting-lower-final}. By \eqref{eq:counting-labelled},
removing the labels costs $\log(d!)=O(d\log d)=o(qd)$, giving
$\log R(H)=qd(\log d-k+o(1))$ uniformly over hosts with the fixed
data in \cref{thm:deterministic-main}.
\end{proof}

\section{Resolutions of random designs}\label{sec:random-framework}

We give a criterion for a uniformly random design to satisfy
\emph{(H3)} and \emph{(H4)} with high probability. We apply it to
Steiner systems and orthogonal arrays in \cref{sec:design-applications}.

\subsection{Random designs and rooted templates}\label{subsec:rooted-template-legality}

Fix $2\le t<k$, a positive integer profile $\bm\kappa$, and a nonempty set
$\mathscr P\subseteq\{\bm\alpha\in\mathbb Z_{\ge0}^r:|\bm\alpha|=t,\
\bm\alpha\le\bm\kappa\}$. These data define a complete-profile Steiner
scheme $\Sigma$.
Each part $V_a$ has size $\kappa_aq$. Write $n=|V|$ in the
nonpartite clique model. Let $\cB_q$ be the set of potential blocks,
consisting of all $k$-sets of profile $\bm\kappa$, and let $\cA_q$ be
the set of atoms, consisting of all $t$-sets with profiles in $\mathscr P$. We require every position in a block
to belong to at least one of its atoms. Thus a block $B$ is determined
by its atom set $\partial_\Sigma B=\{A\in\cA_q:A\subseteq B\}$ of size
$Q=\sum_{\bm\alpha\in\mathscr P}\prod_a\binom{\kappa_a}{\alpha_a}\ge2$.

For Steiner systems there is one part of size $kq$. All $t$-sets
are atoms and all $k$-sets are potential blocks. For orthogonal
arrays there are $k$ parts of size $q$. The atoms and potential
blocks are the crossing $t$-sets and $k$-sets, respectively.

A complete design is a collection of blocks whose atom sets partition
$\cA_q$. A prefix is an ordered sequence of blocks with pairwise
disjoint atom sets. Its \emph{leave} is the set of uncovered atoms.
Write $\cB(G)$ for the set of blocks available in $G$, that is,
those whose atoms all lie in $G$. We let $q\to\infty$ through orders
admitting complete designs. At each such order we choose a labelled
complete design uniformly at random.

Fix a family of distinct $(t-1)$-sets $\cF=(F_1,\ldots,F_s)$ and
a target part $V_a$ such that adding a new vertex from $V_a$ to
each $F_j$ gives a legal atom profile. The full set of common targets is
\begin{equation}\label{eq:full-neighborhood-exact}
 N_{\mathrm{full}}(\cF)=V_a\setminus\bigcup_{j=1}^sF_j,
 \qquad |N_{\mathrm{full}}(\cF)|=|V_a|+O_{s,t}(1).
\end{equation}
For $G\subseteq\cA_q$ of density $p=|G|/|\cA_q|$, let $N_G(\cF)$
be the set of $z\in N_{\mathrm{full}}(\cF)$ such that
$F_j\cup\{z\}\in G$ for all $j$. We call $G$ $(\eps,h)$-typical if,
for every such family and target part with $1\le s\le h$,
\begin{equation}\label{eq:typed-typicality}
 |N_G(\cF)|=(1\pm\eps)p^s|N_{\mathrm{full}}(\cF)|.
\end{equation}
We impose four conditions on the fixed scheme.

\medskip
\noindent\textbf{(T1) Atom regularity.}
Every atom lies in exactly $R=\Theta(q^{k-t})$ potential blocks, so
\begin{equation}\label{eq:N-atoms}
 N=|\cA_q|/Q=\Theta(q^t),\qquad |\cB_q|=RN.
\end{equation}
Every complete design has $N$ blocks.

\medskip
\noindent\textbf{(T2) Atom codegrees.}
Two distinct atoms lie together in at most $Rq^{-\chi}$ potential blocks
for some fixed $\chi>0$.

\medskip
\noindent\textbf{(T3$^+$) Tested atoms in the same block.}
For a family $\cF$ and a target $z\in N_{\mathrm{full}}(\cF)$,
the tested atoms at $z$ are the sets $F_j\cup\{z\}$.
For some fixed $\chi_0>0$, every complete design has at most
$O(q^{1-\chi_0})$ targets at which two tested atoms lie in the same
block. For each fixed bound on the family size, the estimate is
uniform over all designs, families and target parts.

\medskip
\noindent\textbf{(T4) Completion of an integer-admissible leave.}
Let
\[
 \mathcal L_\Sigma(q)=\operatorname{span}_{\mathbb Z}
       \{\1_{\partial_\Sigma B}:B\in\cB_q\}
       \subseteq\mathbb Z^{\cA_q}.
\]
We call $G$ integer-admissible if $\1_G\in\mathcal L_\Sigma(q)$.
Assume there are fixed $\gamma_0,L_{\mathrm{ext}},c_{\mathrm{ext}}>0$ and
$h_0\in\mathbb N$ such that every integer-admissible
$(\eps,h_0)$-typical leave of density $p\ge q^{-\gamma_0}$ with
$\eps\le c_{\mathrm{ext}}p^{L_{\mathrm{ext}}}$ admits a block
decomposition.

In the two applications, integer admissibility gives the divisibility
or balance conditions needed to complete a prefix.

\begin{lemma}\label{lem:leave-invariants}
An integer-admissible leave $G\subseteq\cA_q$ has the same density
in every legal atom profile. In the nonpartite clique model, $G$ is
$K_k^{(t)}$-divisible. In the fully partite clique model, $G$ is
$K_k^{(t)}$-balanced. If a complete design exists, these conclusions
hold for the leave of any collection of pairwise atom-disjoint
potential blocks.
\end{lemma}
\begin{proof}
A complete design $\mathcal D_0$ covers each atom exactly once. Thus
for any collection $P$ of pairwise atom-disjoint potential blocks,
the leave $G$ satisfies
\[
 \1_G=\sum_{B\in\mathcal D_0}\1_{\partial_\Sigma B}
       -\sum_{B\in P}\1_{\partial_\Sigma B}
       \in\mathcal L_\Sigma(q).
\]
Write $\1_G=\sum_{B\in\cB_q}z_B\1_{\partial_\Sigma B}$ for an arbitrary
integer-admissible $G$, where $z_B\in\mathbb Z$ and $Z=\sum_B z_B$.
Each block contains $Q_{\bm\alpha}=\prod_a\binom{\kappa_a}{\alpha_a}$
atoms of legal profile $\bm\alpha$. Use subscripts to denote
restriction to this profile. Summing the identity over these atoms
and counting their incidences with potential blocks by \emph{(T1)}
give, respectively,
\[
 |G_{\bm\alpha}|=Q_{\bm\alpha}Z,\qquad
 |\cA_{q,\bm\alpha}|=Q_{\bm\alpha}N.
\]
Thus every legal profile has density $Z/N=|G|/|\cA_q|$.

In the nonpartite clique model, each block contributes either $0$ or
$\binom{k-j}{t-j}$ to the degree of a given $j$-set with $j<t$.
Since the coefficients are integers, $G$ is $K_k^{(t)}$-divisible.

In the fully partite clique model, fix a crossing set $S$ on
coordinate set $I$. For each $t$-set $J$ of coordinates containing
$I$, let $G_J(S)$ consist of the atoms of $G$ on $J$ that contain
$S$. Each block $B$ contributes $\mathbf1_{\{S\subseteq B\}}$ to
this count, so
\begin{equation}\label{eq:oa-leave-balance}
 |G_J(S)|=\sum_{B\supseteq S}z_B
 \qquad (|S|\le t,\ J\supseteq I,\ |J|=t).
\end{equation}
The count is independent of $J$, including when $S=\varnothing$.
Hence $G$ is $K_k^{(t)}$-balanced.
\end{proof}

Counting the atoms through one vertex gives the degree used in the
resolution criterion.

\begin{lemma}\label{lem:scheme-regularity}
Assume the complete-profile model and \emph{(T1)}, and suppose that a
complete design exists.  Every complete design is $d$-regular, where
\begin{equation}\label{eq:scheme-degree-scale}
 d=N/q\in\mathbb N,\qquad e(H)=N=qd,\qquad d=\Theta(q^{t-1}).
\end{equation}
This degree is the same in every part.
\end{lemma}
\begin{proof}
With $Q_{\bm\alpha}$ as in \cref{lem:leave-invariants}, each position
of type $a$ in a block lies in $Q_a$ of its atoms, where
$Q_a=\sum_{\bm\alpha}(\alpha_a/\kappa_a)Q_{\bm\alpha}>0$.
Within each atom profile all vertices in $V_a$ have the same degree.
Since $|\cA_{q,\bm\alpha}|=Q_{\bm\alpha}N$,
\[
 d_{\cA_q}(v)=\sum_{\bm\alpha}\frac{\alpha_a}{\kappa_a q}
 |\cA_{q,\bm\alpha}|=(N/q)Q_a\qquad(v\in V_a).
\]
The design blocks through $v$ partition these atoms into sets of
size $Q_a$, giving $d_H(v)=N/q$. The estimate for $d$ follows
from \eqref{eq:N-atoms}.
\end{proof}

We next specify the transporters that we seek in a random design.

A rooted transporter template with vertex types from $\Sigma$ is
\emph{legal relative to the scheme $\Sigma$} if every block has profile
$\bm\kappa$ and the sets $\partial_\Sigma B$ are pairwise disjoint
as $B$ ranges over both root blocks and all core blocks. Here
$\partial_\Sigma B$ consists of the $t$-subsets of $B$ with profiles
in $\mathscr P$. All embeddings are injective and preserve part types.
Every atom of a type-labelled complex must have a profile in $\mathscr P$.

Let $\cT$ be a finite rooted transporter template legal relative to
$\Sigma$, with two root blocks and $c$ core blocks. Write $v=v(\cT)$
for its number of vertices and $b=c+2$ for its number of blocks. Put
\begin{equation}\label{eq:template-exponents}
 A(\cT)=v-2-2(k-t),
 \qquad
 \abexp(\cT)=v-2-b(k-t)=A(\cT)-c(k-t).
\end{equation}
For fixed roots, \emph{(T5$^*$)} below specifies the exponent $A(\cT)$
in the candidate count. If we sample each available block
independently with probability $\Theta(q^{t-k})$, the expected number
of candidates with all core blocks sampled is $\Theta(q^{\abexp(\cT)})$.

The points of a root block other than its root are its \emph{root leaves}.
For two copies sharing core blocks, an overlap specification $\omega$
lists the roles of the shared blocks in each copy and the bijection
between the two lists. It also records the compatible identifications
of vertex positions and the resulting constraints on the root leaves.
Write $s_\omega$ for the number of shared core blocks.

\medskip
\noindent\textbf{(T5$^*$) Rooted copies and their overlaps.}
Fix a template legal relative to $\Sigma$ and constants $0<\alpha_0<1$,
$\eps_T>0$, $h_T\in\mathbb N$ and $C_{\mathrm{rep}}$. Fix a lexicographic
order on template representations in advance. For each ordered pair
$x,y$ of distinct roots in the prescribed part and each prefix $P$ of
length $\lfloor\alpha_0N\rfloor$ with $(\eps_T,h_T)$-typical terminal
leave, consider the copies with these roots, both root blocks in $P$
and all core atoms in the leave. Each set of core blocks has at most
$C_{\mathrm{rep}}$ such representations. Keeping the first representation
of each set gives the canonical family $\cC_{xy}(P)$. We require
\begin{equation}\label{eq:T5-main-count}
 |\cC_{xy}(P)|=\Theta(q^{A(\cT)}).
\end{equation}
For each consistent nonempty overlap specification $\omega$, we require
\begin{align}
 &O(q^{2A(\cT)-\delta_\omega})\label{eq:T5-overlap-count}
 \quad\text{ordered pairs of distinct candidates with exact overlap }\omega,\\
 &\delta_\omega-s_\omega(k-t)\ge t.\label{eq:T5-rank}
\end{align}
Both estimates must hold uniformly over all such root pairs and
prefixes, with the same $\alpha_0,\eps_T,h_T$ for the finitely many
templates.

To apply the resolution criterion, we also impose transporter load
bounds. In any complete design, fix a template and an ordered root
pair. In every family of copies with these roots and pairwise
edge-disjoint cores, each root edge occurs in $O(q)$ copies and each
vertex occurs as an internal point in $O(d)$ copies. The bounds are
uniform over all complete designs and ordered root pairs.

\begin{theorem}\label{thm:random-main}
Let $\Sigma$ be a complete-profile Steiner scheme satisfying
\emph{(T1)--(T4)}. For each root type $a$ in the block profile,
suppose there is a rooted transporter template $\cT_a$ legal relative
to $\Sigma$ in the sense of \cref{subsec:rooted-template-legality}, with
both roots of type $a$ and
\[
 \abexp(\cT_a)\ge t,
\]
with \emph{(T5$^*$)} holding uniformly over this finite collection and
each template satisfying the transporter load bounds. Suppose also that every
complete $\Sigma$-design satisfies \emph{(H1$^+$)} and \emph{(H2)}
with uniform constants. Let $H$ be a uniformly random complete
$\Sigma$-design of degree $d=N/q$. With probability $1-o(1)$, $H$
satisfies \emph{(H3)} and \emph{(H4)} with fixed constants. On this
event, $H$ has a resolution into perfect matchings and
$\log R(H)=qd(\log d-k+o(1))$.
\end{theorem}

The proof of \cref{thm:random-main} in \cref{sec:template-packing}
uses the comparison of prefix laws proved in \cref{sec:random-transfer}.

\subsection{Typical prefixes}\label{subsec:typical-prefixes}

Assume \emph{(T1)--(T4)} for the rest of this section. First fix the
scheme and the constants in \emph{(T4)}. If templates are used, fix
them and the constants in \emph{(T5$^*$)}, taking $h_T$ large enough
for the embeddings. Then choose
\begin{equation}\label{eq:common-typicality-parameters}
 h\ge\max\{Q,h_0,h_T\},\qquad
 0<a<\frac1{100}\min\{1,\chi,\chi_0\}.
\end{equation}
Omit $h_T$ from the bound on $h$ if no template is used. Otherwise,
a $(q^{-a},h)$-typical leave at the prescribed early time meets
the required typicality bound for all large $q$ by the choice of
parameters in \emph{(T5$^*$)}.

The block-removal process starts with all atoms. At each step it
chooses an available block uniformly at random and deletes its atoms.
Write $\mathbf R_m$ for its ordered prefix of length $m$ if it reaches
$m$. For the ordered-design law, choose a complete design uniformly
at random and give its blocks an independent uniform ordering. Write
$\mathbf D_m$ for its prefix of length $m$.

For an ordered atom-disjoint prefix $P$, let $\cO^*(P)$ be the set
of ordered complete designs extending $P$. We compare the two laws
on the class $\Omega_m(a,h)$ of ordered prefixes of length $m$ whose
leaves are $(q^{-a},h)$-typical at every step through $m$.

We count extensions one vertex at a time, both for individual
blocks and for the cores of rooted templates.

\begin{lemma}\label{lem:sequential-extension}
Let $G$ be an $(\eps,h)$-typical atom leave in the complete-profile model,
where $0\le\eps\le1/2$ and $p^h q\to\infty$.
Fix a type-labelled complex $\cF$ of legal atoms and an injective
type-preserving embedding of its root set $Z$ that maps every atom
contained in $Z$ into $G$.
Suppose the remaining vertices can be ordered $z_1,\ldots,z_m$ so
that at most $h$ atoms first become complete at each step. Then the
number of injective type-preserving extensions into $G$ is
\begin{equation}\label{eq:sequential-extension}
 \left(1\pm O_{\cF}\left(\eps+\frac1{p^h q}\right)\right)
 p^{e(\cF)-e(\cF[Z])}\prod_{j=1}^m|V_{\operatorname{type}(z_j)}|.
\end{equation}
If a root atom has image outside $G$, there are no extensions. The
estimate is uniform over all admissible embeddings of the roots.
\end{lemma}
\begin{proof}
At step $j$, remove $z_j$ from each of the $s_j\le h$ newly
completed atoms. The resulting $(t-1)$-sets are distinct
and already embedded, with common target type
$\operatorname{type}(z_j)$. For $s_j>0$, count their common targets
using \eqref{eq:typed-typicality} and \eqref{eq:full-neighborhood-exact}.
For $s_j=0$, the entire target part is available. Excluding previously
used images removes $O_{\cF}(1)$ choices, a relative error of
$O_{\cF}((p^hq)^{-1})$. Multiplying the bounds over the steps gives
the result since $\sum_j s_j=e(\cF)-e(\cF[Z])$.
\end{proof}

The two counts below determine the probability of deleting any
given atom in the next step of block removal.

\begin{lemma}\label{lem:available-counts}
If $h\ge Q$ and $0\le\eps\le1/2$, then every $(\eps,h)$-typical leave of density $p$ with
$p^h q\to\infty$ satisfies, with $\eta_G=\eps+(p^h q)^{-1}$,
\begin{align}
 |\cB(G)|&=(1\pm O(\eta_G))p^QRN,\label{eq:available-block-count}\\
 d_{\cB(G)}(A)&=(1\pm O(\eta_G))p^{Q-1}R
                  \quad(A\in G).\label{eq:available-atom-degree}
\end{align}
\end{lemma}
\begin{proof}
Apply \cref{lem:sequential-extension} to the atom complex of a block,
first without roots and then with $t$ positions fixed at $A$ to count
blocks through $A$. Choose the root positions to have the same
profile as $A$. Each step completes at most $Q$ atoms, and fixing
$A$ leaves $Q-1$ atoms to complete. In both counts the multiplicity
from labelling positions is the same as in the full atom set.
Comparing with the counts $RN$ and $R$ in \emph{(T1)} therefore
gives the factors $(1\pm O(\eta_G))p^Q$ and $(1\pm O(\eta_G))p^{Q-1}$.
\end{proof}

For the lower bound on completion counts, we continue block removal
from a typical leave of constant density to a sparse leave satisfying
\emph{(T4)}. Let $G_i$ be the leave after $i$ blocks, including any
initial prefix, and set $p_i=1-i/N$. For a family $\cF$ of size $s$,
we compare $Y_{\cF}(i)=|N_{G_i}(\cF)|$ with
$\widehat Y_{\cF}(i)=p_i^sn_{\cF}$, where
$n_{\cF}=|N_{\mathrm{full}}(\cF)|=\Theta(q)$.

\begin{theorem}\label{thm:dynamic-typicality}
Fix $h\ge\max\{Q,h_0\}$, $\alpha<1$, and
\[
 0<a<\tfrac14\min\{1,\chi\}.
\]
There are constants $C,\gamma,\lambda>0$ depending only on these
fixed data and \emph{(T4)}. If $m\le\alpha N$ and $G_m$ is
$(q^{-a},h)$-typical, then with probability at least
$1-\exp(-\Omega(q^{1-a}))$ the block-removal process from $G_m$
reaches
\[
 T_*=N-\lceil Nq^{-\gamma}\rceil
\]
and satisfies, at every $m\le i\le T_*$,
\begin{equation}\label{eq:dynamic-envelope}
 |Y_{\cF}(i)-\widehat Y_{\cF}(i)|
       \le e_i\widehat Y_{\cF}(i),
 \qquad e_i=q^{-a/2}p_i^{-C},\qquad |\cF|\le h.
\end{equation}
One may take $\lambda=a/2-C\gamma>\gamma L_{\mathrm{ext}}$ and
$\gamma<\gamma_0$.  In particular, the terminal leave is
$(q^{-\lambda},h)$-typical and, for sufficiently large $q$, meets the
error threshold $c_{\mathrm{ext}}p_{T_*}^{L_{\mathrm{ext}}}$ in
\emph{(T4)}.
\end{theorem}
\begin{proof}
Stop at the first failure of \eqref{eq:dynamic-envelope}, the first
time no block is available, or $T_*$, whichever comes first.
Choose $C>2h+10$ large enough to absorb the error in the drift and
then choose $\gamma$ so that
\begin{equation}\label{eq:dynamic-parameter-choice}
 0<\gamma<\min\left\{\gamma_0,\frac1{4h},
             \frac{\chi}{4\max\{Q-1,1\}},
             \frac{a}{4(C+L_{\mathrm{ext}}+1)}\right\}.
\end{equation}
Up to the stopping time, $e_i\le q^{-a/4}$, $(p_i^hq)^{-1}\le q^{-3/4}$
and $q^{-\chi}p_i^{1-Q}\le q^{-3\chi/4}$. The last two quantities
are $o(e_i)$. By \cref{lem:available-counts}, a block remains available
whenever \eqref{eq:dynamic-envelope} holds and $i<T_*$.

Condition on the history $\mathcal F_i$ through step $i$. A target
$z\in N_{G_i}(\cF)$ is lost precisely when the next block contains
at least one of its $s$ tested atoms. By \cref{lem:available-counts},
the probability of deleting a given tested atom is
$(1+O(e_i+(p_i^hq)^{-1}))/(p_iN)$. By \emph{(T2)}, the probability
of deleting a given pair of tested atoms together is
$O(q^{-\chi}p_i^{1-Q})/(p_iN)$. Applying the first two Bonferroni
inequalities at each target and summing gives
\begin{equation}\label{eq:dynamic-drift}
 \E[\Delta Y_{\cF}(i)\mid\mathcal F_i]
 =-\frac{sY_{\cF}(i)}{p_iN}
       +O\left(\frac{e_i p_i^{s-1}n_{\cF}}{N}\right).
\end{equation}
The implicit constant is independent of $C,\gamma$. Each lost target
lies in the chosen block, so a step removes at most $k$ targets.

Apply \cref{lem:decreasing-counts} without retirement, taking
$n=n_{\cF}$ and $\eta=q^{-a/2}$. The initial relative error is at most
$q^{-a}\le e_m/2$, and $(Np_i)^{-1}=o(e_i)$ by
\eqref{eq:dynamic-parameter-choice}. Summing over all families and
target parts bounds the probability of any violation by
$q^{O(h(t-1))}\exp(-\Omega(q^{1-a}))$. If none occurs, the process
reaches $T_*$ with $p_{T_*}\ge q^{-\gamma}$ and
$e_{T_*}\le q^{-\lambda}$. Since $\gamma<\gamma_0$ and
$\lambda>\gamma L_{\mathrm{ext}}$, the terminal leave meets the
density and error requirements in \emph{(T4)}.
\end{proof}

For the prefix comparison we need typicality throughout any fixed
initial fraction of the process.

\begin{corollary}\label{cor:greedy-common-class}
Fix $h,a$ as in \eqref{eq:common-typicality-parameters} and $\alpha_1<1$.
With probability $1-o(1)$, the block-removal process from the full
atom set reaches every time $i\le\alpha_1N$ and its leave is
$(q^{-a},h)$-typical at each of those times.
\end{corollary}
\begin{proof}
The full atom set is $(0,h)$-typical. Apply
\cref{thm:dynamic-typicality} with exponent $4a$, which lies in the
permitted range. Through time $\alpha_1N$, the relative error is at
most $O(q^{-2a})=o(q^{-a})$.
\end{proof}

For the ordered-design law, it suffices to control a random ordering
of an arbitrary fixed design.

\begin{lemma}\label{lem:random-prefix-typicality}
Fix any finite $h$, any $\alpha_1<1$, and
$0<a<\min\{1/2,\chi_0\}$.  For every complete design, a uniform ordering
of its blocks has $(q^{-a},h)$-typical leaves at all times
$m\le\alpha_1N$, except with probability
$\exp(-\Omega(q^{1-2a}))$.  All constants are uniform in the complete
design.
\end{lemma}
\begin{proof}
Fix a complete design and a time $m$. Select each block independently
with probability $\vartheta=m/N$. For a family $\cF$ of size $s\le h$,
a target survives if no selected block contains any of its tested
atoms. When these atoms lie in distinct blocks, the survival
probability is $(1-\vartheta)^s$. By \emph{(T3$^+$)}, the number of
surviving targets has expectation
$\E Y_{\cF}=(1-\vartheta)^s n_{\cF}+O(q^{1-\chi_0})$.
The error is $o(q^{1-a})$ since $a<\chi_0$.

The survival indicator of each target depends on at most $s$ block
indicators. Each block affects at most $k$ targets, all in that block.
Thus the dependency graph has maximum degree at most $s(k-1)$.
Since $m\le\alpha_1N$ and $n_{\cF}=\Theta(q)$, we have
$\mu=\E Y_{\cF}=\Theta(q)$ uniformly. For any fixed $c>0$,
\cref{lem:dependency-chernoff} with $\eps=cq^{1-a}/\mu$ gives
\[
 \Prb\bigl(|Y_{\cF}-\mu|>cq^{1-a}\bigr)\le\exp(-\Omega(q^{1-2a})).
\]
Taking $c$ sufficiently small gives the required relative error.

For $m>0$, conditioning on exactly $m$ selections gives a uniform
$m$-subset of the blocks, as in the first $m$ positions of a random
ordering. Since $m$ is a mode of $\operatorname{Bin}(N,m/N)$, this
conditioning increases the failure probability by a factor of at most
$N+1$. The case $m=0$ is deterministic. A union bound over the
polynomially many times, families and target parts preserves the
exponential rate.
\end{proof}

By \cref{cor:greedy-common-class,lem:random-prefix-typicality}, the
class $\Omega_m(a,h)$ has probability $1-o(1)$ under both laws
for $m\le\alpha_1N$.

\subsection{Completion counts and the transfer theorem}\label{sec:random-transfer}

We estimate the number of ordered completions of a typical prefix
and use this estimate to compare the two prefix laws.

For the upper bound on completion counts, we use Luria's entropy
argument~\cite{Luria} to count perfect matchings on the remaining atoms.

\begin{lemma}\label{lem:near-regular-entropy}
Fix $Q\ge2$.  Let $\cK$ be a $Q$-uniform hypergraph on $QM$ vertices.  Suppose that, for some $\Delta\to\infty$ and $\eps=o(1)$,
\[
 \Delta(\cK)\le(1+\eps)\Delta,
 \qquad
 \Delta_2(\cK)=o(\Delta).
\]
Then
\begin{equation}\label{eq:near-regular-entropy}
 \PM(\cK)
 \le
 \left((1+o(1))\frac{\Delta}{e^{Q-1}}\right)^M.
\end{equation}
\end{lemma}

\begin{proof}
If a perfect matching exists, choose one uniformly at random and
denote it by $\mathbf M$. Independently of $\mathbf M$, assign the
vertices independent uniform priorities $\alpha_v\in[0,1]$. Reveal
the matching edge through each vertex in decreasing order of priority.
If the edge through $v$ is already known, its contribution to the
entropy chain rule is zero. Given the matching and $\alpha_v=x$,
the probability that $v$ comes first in its matching edge is $x^{Q-1}$.
At a first exposure, the conditional entropy given the priorities and
earlier exposures is at most the logarithm of the number of edges
through $v$ disjoint from all previously revealed matching edges.

Fix a perfect matching $\mathcal M$. Call an edge bad if it meets
some matching edge in at least two vertices. Let $b_v$ count the
bad edges through $v$. Counting pairs in matching edges gives
\begin{equation}\label{eq:entropy-bad-average}
 \#\{\text{bad edges}\}\le M\binom Q2\Delta_2(\cK),
 \qquad \frac1{QM}\sum_v b_v\le\binom Q2\Delta_2(\cK).
\end{equation}
Every other edge through $v$ meets $Q-1$ distinct matching edges
apart from the one through $v$. It remains available only if all
$Q(Q-1)$ vertices of those edges have priority below $x$. Their
priorities are independent of whether $v$ comes first in its matching
edge. Hence, conditional on $\mathcal M$, $\alpha_v=x$ and $v$ coming
first in its matching edge, the expected number of choices is at most
$1+b_v+d_{\cK}(v)x^{Q(Q-1)}$. Applying Jensen's inequality first over
priorities and then over vertices and matchings, we obtain from
\eqref{eq:entropy-bad-average}
\[
 \log\PM(\cK)\le
 QM\int_0^1 x^{Q-1}\log\left(1+\binom Q2\Delta_2(\cK)
                 +(1+\eps)\Delta x^{Q(Q-1)}\right)\,dx,
\]
where we may assume $\eps\ge0$. With $y=x^Q$ and
$\theta=(1+\binom Q2\Delta_2(\cK))/\Delta=o(1)$, the right-hand side
becomes $M\log\Delta+M\int_0^1\log((1+\eps)y^{Q-1}+\theta)\,dy$.
The integrand lies between $(Q-1)\log y$ and $\log(1+\eps+\theta)$.
By dominated convergence the integral tends to
$\int_0^1(Q-1)\log y\,dy=-(Q-1)$. The error depends only on
$Q,\eps,\Delta_2(\cK)/\Delta$ and $1/\Delta$.
\end{proof}

To count completions we need typicality only at the end of the
prefix. Fix $h,a$ as in \eqref{eq:common-typicality-parameters}
and a constant $0\le\alpha<1$. Let $P$ be an ordered prefix of length
$m=\lfloor\alpha N\rfloor$ with a $(q^{-a},h)$-typical terminal leave.
This leave is integer-admissible by \cref{lem:leave-invariants}. Set
\[
 M=N-m,
 \qquad
 \rho=M/N.
\]

\begin{theorem}\label{thm:completion-ratio}
Uniformly over all such typical prefixes,
\begin{equation}\label{eq:completion-asymptotic}
 |\cO^*(P)|
 =
 \exp(o(N))F(M)=\exp(o(N))
 M!
 \left(\frac{\rho^{Q-1}R}{e^{Q-1}}\right)^M.
\end{equation}
Here $F(M)=\prod_{s=1}^M((s/N)^QRN)$, with the equalities understood
up to the indicated logarithmic errors. In particular, the completion
counts of two such prefixes of the
same length differ by a factor $\exp(o(N))$.
\end{theorem}

\begin{proof}
Form a $Q$-uniform hypergraph on the $QM$ remaining atoms, with one
edge for the atom set of each available block. Its degrees are
$(1\pm o(1))\rho^{Q-1}R$ by \eqref{eq:available-atom-degree} and its
codegrees are $o(\rho^{Q-1}R)$ by \emph{(T2)}. Its perfect matchings
are precisely the unordered completions. For the upper bound, apply
\cref{lem:near-regular-entropy} and multiply by $M!$ to order the blocks.

For the lower bound, run block removal from the leave of $P$ until
$Qr$ atoms remain or the process stops, where
$r=\lceil Nq^{-\gamma}\rceil$. Call a trajectory good if it reaches
this size and satisfies the bounds of \cref{thm:dynamic-typicality}
throughout. Good trajectories have total probability $1-o(1)$. By
\cref{lem:available-counts} and \eqref{eq:dynamic-parameter-choice},
along any good trajectory there are $(1\pm O(q^{-\lambda}))(s/N)^QRN$
choices when $Qs$ atoms remain. The probability of this trajectory
is at most $\exp(o(N))$ times the product of the reciprocals of the
main terms.
Consequently there are at least
$\exp(-o(N))\prod_{s=r+1}^M ((s/N)^QRN)$ good trajectories, uniformly
in $P$.

The terminal leave of each good trajectory is integer-admissible
by \cref{lem:leave-invariants}
and meets the density and typicality requirements of \emph{(T4)}
by \cref{thm:dynamic-typicality}. Fix one ordered completion for
each such leave. The first $M-r$ added blocks recover the trajectory,
so distinct trajectories give distinct ordered extensions. For the
omitted factors with $s\le r$, the sum of the absolute values of
their logarithms is $O(r\log q)=o(N)$. Hence
$|\cO^*(P)|\ge\exp(-o(N))F(M)$.

The logarithm of the full product is $Q\log(M!)+M\log(RN^{1-Q})$.
By Stirling's formula and $M=\rho N$, this equals
$\log(M!)+M\log(\rho^{Q-1}R/e^{Q-1})+O(\log N)$.
Together with the uniform upper bound, this gives
\eqref{eq:completion-asymptotic}.
\end{proof}

We adapt the arguments of Kwan~\cite{KwanSTS} for Steiner triple
systems and of Kwan, Sah and Sawhney~\cite{KwanSahSawhney} for
Latin squares. Under block removal,
the probability of a given prefix depends on the number of available
blocks at each step. Under the ordered-design law, it depends only
on the number of completions of the terminal leave.

\begin{theorem}\label{thm:typed-transfer}
Fix $h,a$ as in \eqref{eq:common-typicality-parameters}, $\alpha\in(0,1)$,
and a property $\cP$ of ordered prefixes of length $m=\lfloor\alpha N\rfloor$.
Let $\Omega=\Omega_m(a,h)$ be the class with $(q^{-a},h)$-typical leaves
at every step through $m$. Suppose that the block-removal process satisfies
\[
 \Prb(\mathbf R_m\notin\cP\mid \mathbf R_m\in\Omega)
 \le \exp(-cN)
\]
for some fixed $c>0$.  Then the prefix of a uniformly random ordered complete $\Sigma$-design has $\cP$ with probability $1-o(1)$.
\end{theorem}

\begin{proof}
With $F$ as in \cref{thm:completion-ratio}, fix $P\in\Omega$.
The probability of following this prefix under block removal is the
product of the reciprocals of the available block counts in
\eqref{eq:available-block-count} over the first $m$ steps. Since
$p_i\ge1-\alpha$, the total logarithmic error is $O(q^{-a}N)$, giving
\[
 \Prb(\mathbf R_m=P)=\exp(o(N))\,F(N-m)/F(N).
\]
All ordered complete designs are equiprobable. Applying
\cref{thm:completion-ratio} to $P$ and the empty prefix gives
\[
 \Prb(\mathbf D_m=P)
 =\frac{|\cO^*(P)|}{|\cO^*(\varnothing)|}
 =\exp(o(N))\,F(N-m)/F(N).
\]
Both logarithmic errors are uniform in $P$. Thus some $\xi_q=o(1)$
satisfies $\Prb(\mathbf D_m=P)\le e^{\xi_q N}\Prb(\mathbf R_m=P)$
for every $P\in\Omega$. Summing over $\mathcal B=\Omega\setminus\cP$
gives
\begin{align*}
 \Prb(\mathbf D_m\in\mathcal B)
 &\le e^{\xi_q N}\Prb(\mathbf R_m\in\mathcal B)\\
 &\le e^{\xi_q N}\Prb(\mathbf R_m\notin\cP\mid\mathbf R_m\in\Omega)
 \le \exp(-cN+o(N)).
\end{align*}
Outside the typical class, \cref{lem:random-prefix-typicality} gives
$\Prb(\mathbf D_m\notin\Omega)=o(1)$. Adding the two bounds yields
$\Prb(\mathbf D_m\notin\cP)=o(1)$.
\end{proof}

\subsection{The Proof of Theorem~\ref{thm:random-main}}\label{sec:template-packing}

We choose the two root blocks from an early prefix. For each root
pair, we pack edge-disjoint cores among the blocks added later.

Let $\alpha_0$ be the common prefix density in \emph{(T5$^*$)}.
Set $\alpha_1=(1+\alpha_0)/2$ and $m_j=\lfloor\alpha_j N\rfloor$
for $j\in\{0,1\}$. Each candidate has both root blocks in the
prefix of length $m_0$ and all $c$ core blocks available in its leave.
To apply \cref{thm:typed-transfer}, we need an exponential bound
on the probability that the process reaches $m_1$ and the blocks
added since $m_0$ fail to supply the required packings.

\begin{theorem}\label{thm:packed-template}
Assume the hypotheses of \cref{thm:random-main}. Fix a prefix $P$
of length $m_0$ whose terminal leave meets the typicality requirement
in \emph{(T5$^*$)}. For each ordered pair of distinct roots in one
part, seek at least $c_{\mathrm{pack}}q^t$ candidates with root
blocks in $P$ and pairwise disjoint cores among the added blocks.
The packings for different pairs need not be disjoint. For some fixed
$c_{\mathrm{pack}}>0$, conditional on $\mathbf R_{m_0}=P$, the
probability of reaching $m_1$ and failing for any pair is at most
$\exp(-\Omega(q^t))$. The same bound holds for failure among the
blocks accepted by the end of the marked scan below.
\end{theorem}

\begin{proof}
Fix an ordered pair of roots $x\ne y$ of the same type. Retain the
lexicographically first representation of each set of core blocks
to obtain the canonical family $\cC_{xy}(P)$ in \eqref{eq:T5-main-count}.
Set $\pi=\gamma_{\mathrm{samp}}q^{t-k}$. Since $R=\Theta(q^{k-t})$,
we can choose a constant $\gamma_{\mathrm{samp}}>0$ such that
$\pi RN\le(m_1-m_0)/4$.

Sample each available block independently with probability $\pi$.
Keep a sampled block if it is isolated, meaning that it shares no
atom with any other sampled block. Legality relative to $\Sigma$
(\cref{subsec:rooted-template-legality}) ensures that the core blocks
of each candidate have pairwise disjoint atom sets. By \emph{(T1)},
only $O(q^{k-t})$ other blocks share an atom with the core.
Thus the probability of keeping every block of a given core is
\begin{equation}\label{eq:core-isolation-prob}
 \pi^c(1-\pi)^{O(q^{k-t})}=\Theta(\pi^c).
\end{equation}

Form a graph on the candidates whose core blocks are all kept.
Two candidates are adjacent if they share a core block. Write
$X,Z,Y$ for the number of vertices, the number of edges and the
independence number, respectively. Put $b_*=\abexp(\cT)=A-c(k-t)\ge t$.
By \emph{(T5$^*$)} and \eqref{eq:core-isolation-prob},
\[
 \E X=\Theta(q^{b_*}),\qquad
 \E Z\le\sum_{\omega}O(q^{2A-\delta_\omega}\pi^{2c-s_\omega})
       =O(q^{2b_*-t}).
\]
The second bound sums over nonempty overlaps. For both candidates
to survive, all $2c-s_\omega$ distinct core blocks must be sampled.

In a uniformly random ordering of the vertices, those preceding
all their neighbours form an independent set. Each vertex $v$
belongs to this set with probability $1/(1+d(v))$. Averaging over
the ordering gives $Y\ge\sum_v(1+d(v))^{-1}$.
Cauchy--Schwarz now gives $X^2\le Y(X+2Z)$, also when $X=0$.
Applying Cauchy--Schwarz again, this time over the sample, yields
\begin{equation}\label{eq:EY-template}
 \E Y\ge\frac{(\E X)^2}{\E(X+2Z)}=\Omega(q^t).
\end{equation}

Changing one sampling indicator can affect the isolation of the
corresponding block and at most one other block through each of
its atoms. Two other sampled blocks through the same atom already
conflict with each other. Hence at most $Q+1$ blocks enter or leave
the isolated sample. Since each packing uses any given block at
most once, adding or removing one block changes $Y$ by at most one.

Expose the sampling indicators, at most $RN$ independent variables
$\xi_j$, one at a time. The Doob martingale of $Y$ has increments
$(\xi_j-\pi)\Delta_j$,
where $\Delta_j$ is the difference between the conditional means
of $Y$ for the two values of $\xi_j$ given the earlier indicators.
Using the same remaining draws in both cases gives $|\Delta_j|\le Q+1$.
Thus the predictable quadratic variation is at most
$(Q+1)^2RN\pi=O(q^t)$. By \eqref{eq:EY-template}, we can fix
$c_4>0$ with $2c_4q^t\le\E Y$. Freedman's inequality~\cite[Theorem~1.6]{Freedman}
gives a constant $c_5>0$ such that
\begin{equation}\label{eq:template-strong-tail}
 \Prb(Y<c_4q^t)\le\exp(-c_5q^t).
\end{equation}
Use one sample for all root pairs. A union bound over the $O(q^2)$
pairs and the finitely many templates preserves the exponential
bound. Take the smallest $c_4$ as $c_{\mathrm{pack}}$.

We use a coupling similar to those of Kwan~\cite{KwanSTS} and
Kwan, Sah and Sawhney~\cite{KwanSahSawhney}. Give each available
block an independent uniform priority in $[0,1]$. Mark the blocks with
priority at most $\pi$ and scan all blocks in increasing order of
priority, accepting each block that is still available. The marked blocks
form the independent sample above. Conditional only on
the order scanned so far, the remaining order is uniform.
Every scanned block is now unavailable, since acceptance removes its
atoms and rejection is permanent. Hence the next accepted block is
uniform among the available blocks. Every isolated marked block is
accepted, since all earlier blocks are marked and none shares an
atom with it.

Given $P$, the number of marks is binomial with mean at most
$(m_1-m_0)/4$. The probability of at least $m_1-m_0$ marks is at
most $(e/4)^{m_1-m_0}=\exp(-\Omega(q^t))$. With fewer marks,
any scan reaching $m_1$ has already accepted every isolated marked
block. Thus reaching $m_1$ and failing to pack
requires either too many marks or a failure in the isolated sample.
Failure at the end of the marked scan implies failure in the
isolated sample regardless of the number of marks. Both estimates
now follow from \eqref{eq:template-strong-tail}.
\end{proof}

\begin{proof}[Proof of Theorem~\ref{thm:random-main}]
By \cref{thm:packed-template} and $N=\Theta(q^t)$,
\[
 \Prb(\mathbf R_{m_1}\text{ exists and fails packing}
          \mid\mathbf R_{m_0}=P)\le e^{-c_{\mathrm{tail}}N}
\]
for some fixed $c_{\mathrm{tail}}>0$. This bound holds uniformly
over early prefixes whose terminal leave is $(q^{-a},h)$-typical,
as each such leave meets the requirement in \emph{(T5$^*$)}.

Let $\Omega=\Omega_{m_1}(a,h)$. Every prefix in $\Omega$ has a
typical leave at time $m_0$. To bound the probability of packing
failure jointly with $\mathbf R_{m_1}\in\Omega$, sum the preceding
bound over such early prefixes, weighting each by its probability.
Conditioning on membership in the typical class gives
\begin{equation}\label{eq:packing-conditioned-omega}
 \Prb(\text{packing fails}\mid\mathbf R_{m_1}\in\Omega)
 \le\frac{e^{-c_{\mathrm{tail}}N}}{\Prb(\mathbf R_{m_1}\in\Omega)}
 \le e^{-c_{\mathrm{tail}}N/2}
\end{equation}
by \cref{cor:greedy-common-class}. The factor $\exp(o(N))$ in
\cref{thm:typed-transfer} preserves the exponential bound on
$\Omega$. The ordered-design law assigns probability $o(1)$ to
the complement of $\Omega$. Forgetting the order, we obtain all
the required packings in a uniform complete design with probability
$1-o(1)$.

The fixed size of the templates gives \emph{(H3)}. For each root
pair the packing has disjoint cores, so the load bounds give
root-edge load $O(q)$ and internal-point load $O(d)$. The size
requirement in \emph{(H4)} follows from
$c_{\mathrm{pack}}q^t=\Theta(qd)$ by \cref{lem:scheme-regularity}.
Since \emph{(H1$^+$)} and \emph{(H2)} hold by assumption,
\cref{thm:deterministic-main,thm:deterministic-counting} give
resolvability and the asymptotic count on the same event.
\end{proof}

\section{Steiner systems and orthogonal arrays}\label{sec:design-applications}

Fix $2\le t<k<2t$. In this section we prove
\cref{thm:intro-steiner,thm:oa-main} by applying \cref{thm:random-main}
to two models.
For Steiner systems, write $n=kq$ and take the one-part profile $(k)$.
The atoms are all $t$-sets and the potential blocks are all $k$-sets.
For arrays, take the profile $(1,\ldots,1)$ with $k$ parts of size $q$
and restrict both families to crossing sets. We first construct a
common template and verify the estimates used in both applications.

\subsection{A common rooted template}\label{sec:shared-template}\label{app:high-girth}\label{subsec:shared-template-parts}

A bipartite graph records how the core blocks intersect. Its girth
controls the overlaps between copies. To attach the root blocks, we
need a graph of large girth with prescribed degrees at a bounded
number of vertices.

\begin{lemma}\label{lem:high-girth-degree-sequence}
Fix integers $\Delta\ge2$ and $g\ge3$. Let two bipartite degree
sequences have nonnegative entries at most $\Delta$ and equal sums.
In each sequence only $O(1)$ entries differ from $\Delta$. For all
sufficiently large equal side sizes, the sequences have a simple
bipartite realisation of girth at least $g$.
\end{lemma}

\begin{proof}
Pair the half-edges on the two sides. Among the resulting
multigraphs, choose one of maximum girth with as few shortest
cycles as possible. Count each parallel pair as a cycle of length
two. Suppose a shortest cycle has length $s<g$. Choose an edge
$xy$ on this cycle and an edge $uv$ with both endpoints at distance
greater than $g$ from $\{x,y\}$, taking $x,u$ on the same side.
The degree bound excludes only $O_{\Delta,g}(1)$ edges, whereas
the number of edges grows with the side size.

Replace $xy,uv$ by $xv,uy$. A new cycle containing a path of old
edges between the two endpoint pairs has length greater than $g$.
Every other new cycle uses both new edges and two old paths, one
from $x$ to $y$ and one from $u$ to $v$. Each path has length at
least $s-1$, since restoring the corresponding deleted edge closes
a cycle of length at least $s$ in the original graph. Hence the
new cycle has length at least $2s$. The switch destroys a shortest
cycle and creates no cycle of length at most $s$, contrary to our
choice.
\end{proof}

Since $2t-k>0$, we can choose an integer $g$ satisfying
\begin{equation}\label{eq:girth-choice}
 g\ge\max\left\{4,\left\lceil\frac{2(2k-t)}{2t-k}\right\rceil\right\},
\end{equation}
and seek a simple bipartite graph $\Gamma=(L,R;E)$ of girth at
least $g$ with $|L|=|R|=M$ for sufficiently large $M$. Choose
distinguished vertices $\ell_*\in L$ and $r_*\in R$ and sets
\[
 L_0\subseteq L\setminus\{\ell_*\},
 \qquad
 R_0\subseteq R\setminus\{r_*\},
 \qquad
 |L_0|=|R_0|=k-t,
\]
and prescribe the degrees
\begin{align}
 d_\Gamma(\ell_*)&=d_\Gamma(r_*)=k-t+1,\label{eq:core-degree-special}\\
 d_\Gamma(z)&=k-1\quad(z\in L_0\cup R_0),\label{eq:core-degree-L0}\\
 d_\Gamma(z)&=k\quad\text{otherwise}.
 \label{eq:core-degree-ordinary}
\end{align}
The degrees sum to $kM-(k-1)$ on each side, and only a bounded
number differ from $k$. Hence \cref{lem:high-girth-degree-sequence}
gives the required graph for every sufficiently large $M$.

Associate a red core block $A_\ell$ with each $\ell\in L$ and a
blue core block $B_r$ with each $r\in R$. For each edge $\ell r$
of $\Gamma$, put a new point $z_{\ell r}$ in both corresponding
blocks. Let the red root block $X$ share $t-1$ new points with
$B_{r_*}$ and one new point with each $B_r$ for $r\in R_0$.
Let the blue root block $Y$ share $t-1$ new points with $A_{\ell_*}$
and one new point with each $A_\ell$ for $\ell\in L_0$. Put the
root $x$ in $X$ and the root $y$ in $Y$, and set
\[
 \cR=\{X\}\cup\{A_\ell:\ell\in L\},
 \qquad
 \cB=\{Y\}\cup\{B_r:r\in R\}.
\]

We verify legality in the nonpartite model and compute the
exponent that controls the packing size.

\begin{lemma}\label{lem:steiner-template-legality}
The template $\cT=(\cR,\cB;x,y)$ is a rooted transporter legal relative
to the nonpartite clique scheme, in the sense of
\cref{subsec:rooted-template-legality}.
With $m=M+1$ blocks of each colour,
\begin{equation}\label{eq:steiner-template-sigma}
 \abexp(\cT)=m(2t-k)-1.
\end{equation}
In particular, $M$ may be chosen so that $\abexp(\cT)\ge t$.
\end{lemma}

\begin{proof}
By \eqref{eq:core-degree-special}--\eqref{eq:core-degree-ordinary},
the points shared with the root blocks bring each core block to
size $k$. Each root block has $1+(t-1)+(k-t)=k$ points. Every
internal point lies in exactly one block of each colour, and each
root lies only in its own block. The two colour classes are therefore
matchings with degree difference $\1_x-\1_y$. Blocks of opposite
colours meet in $0$, $1$ or $t-1$ points, so their atom sets are
disjoint. The red matching covers $mk$ points and misses only $y$.
Substituting $v=mk+1$ and $b=2m$ into \eqref{eq:template-exponents}
gives \eqref{eq:steiner-template-sigma}.
\end{proof}

In both applications, fix $M$ large enough that
\begin{equation}\label{eq:oa-template-exponent}
 (M+1)(2t-k)-1\ge t.
\end{equation}
For the array model we assign parts by edge-colouring a bipartite
multigraph on the red and blue blocks. Each internal point gives
an edge joining its two blocks. Add an edge between $X$ and $Y$,
the only vertices of degree $k-1$, to make the multigraph
$k$-regular. For each set $A$ of left vertices, the $k|A|$
incident edges end in $N(A)$, whose total degree is $k|N(A)|$.
Hall's theorem gives a perfect matching. Removing it leaves a
regular bipartite multigraph, so repetition gives a proper
$k$-edge-colouring.

Assign each internal point to the part corresponding to its edge
colour. Give both roots the colour of the added edge and delete
that edge. Permuting the colours puts the roots in the prescribed
part. Each block has one point in each part, so all its $t$-atoms
are crossing. Distinct blocks still have disjoint atom sets.
Thus the coloured template is legal relative to the fully partite
clique scheme in the sense of \cref{subsec:rooted-template-legality},
with the same incidences and exponent as in
\cref{lem:steiner-template-legality}.

For a fixed ordered root pair, a set of core blocks has at most
$(2M)!(k!)^{2M}$ representations. Indeed, it suffices to assign the
blocks to roles and their points to positions. Every internal point
lies in the core, so these assignments determine both root blocks.
Prescribing parts can only reduce the number of representations.

Fix a complete design, an eligible ordered root pair and any
core-edge-disjoint family of copies. Whenever a block serves as
a root block, the corresponding distinguished core block contains
a $(t-1)$-face of it. Each such face lies in
$(n-t+1)/(k-t+1)=O(q)$ Steiner blocks or exactly $q$ array blocks.
The root block has a bounded number of faces, and the distinguished
core blocks are distinct across copies. Thus the root block occurs
in $O(q)$ copies. For each copy using a given point internally,
choose a core block through it. These blocks are distinct, giving
at most $d$ such copies.

Fix a prefix $P$, an ordered root pair and a first candidate.
We count the candidates sharing at least one core block with it. Assume
$d_P(U)=O(q^{(t-|U|)_+})$ for each nonempty legal vertex set $U$,
with degree zero for incompatible sets. Here $q=n/k$ for Steiner
systems and $q$ is the part size for arrays.

Let $S\subseteq L\cup R$ be the nonempty set of roles of the
shared core blocks in the second copy. Write $s=|S|$ and
$e_S=e(\Gamma[S])$. For each root block we record how many of
its points lie in the shared blocks and by how much this number
exceeds $t-1$, taking the excess to be zero otherwise.
\begin{align}
 r_x(S)&=(t-1)\1_{\{r_*\in S\}}+|S\cap R_0|,\label{eq:rx}\\
 r_y(S)&=(t-1)\1_{\{\ell_*\in S\}}+|S\cap L_0|,\label{eq:ry}\\
 u_x(S)&=(r_x(S)-(t-1))_+,\qquad
 u_y(S)=(r_y(S)-(t-1))_+.\label{eq:uxuy}
\end{align}
The shared blocks fix $ks-e_S$ points, including $r_x+r_y$ leaves
of the root blocks. Let $\delta(S)$ denote the loss in the
extension exponent. To obtain the rank $\rho(S)$ we deduct the
saving from sampling $s$ fewer core blocks.
\begin{align}
 \delta(S)&=ks-e_S-u_x(S)-u_y(S),\label{eq:steiner-deltaS}\\
 \rho(S)&=\delta(S)-s(k-t)=ts-e_S-u_x(S)-u_y(S).
 \label{eq:steiner-rhoS}
\end{align}

The rank bound must hold even when shared blocks play different
roles or have different colours in the two copies.

\begin{lemma}\label{lem:steiner-rooted-balance}
For every nonempty $S\subseteq L\cup R$,
\[
 \rho(S)\ge t.
\]
For each consistent identification of the shared blocks indexed by
$S$, the first candidate has $O(q^{A-\delta(S)})$ possible partners.
\end{lemma}

\begin{proof}
For the rank bound we need $e_S+u_x+u_y\le t(s-1)$. If $s<g$,
then $\Gamma[S]$ is a forest. Since $k-t\le t-1$, a side contributes
to $u_x+u_y$ only if its distinguished vertex belongs to $S$.
Its contribution is then at most the number of other vertices of
$S$ on that side. If $S$ meets both sides, then $u_x+u_y\le s-2$
and $e_S\le s-1$. If $S$ meets only one side, then
$u_x+u_y\le s-1$ and $e_S=0$. Both cases give the bound since
$t\ge2$. For $s\ge g$, the maximum degree is at most $k$ and each excess
is at most $k-t$. Hence \eqref{eq:girth-choice} gives
$e_S+u_x+u_y\le ks/2+2(k-t)\le t(s-1)$.

Fix a consistent identification of the shared blocks indexed by
$S$ with blocks of the first copy, including the positions of
their points. Of the $ks-e_S$ points now fixed, $r_x$ are leaves
of $X$ and $r_y$ are leaves of $Y$. Each root block must contain
its root and the prescribed leaves. The prefix degree bound gives
$O(q^{(t-1-r_x)_++(t-1-r_y)_+})$ choices for the two root blocks,
each with a bounded number of labellings. Once these are fixed,
there are $O(q)$ choices for each of the
$v-2k-(ks-e_S-r_x-r_y)$ remaining positions. Since
$(t-1-r)_++r=t-1+(r-(t-1))_+$, the total is
$O(q^{A-\delta(S)})$. This exponent depends only on the roles in
the second copy. Inconsistent identifications of points or parts
give no extensions, and requiring the exact overlap can only
decrease the count.
\end{proof}

It remains to count candidates and combine this count with the
rank bound to verify \emph{(T5$^*$)}. The required prefix degree
estimates for both models are proved in \cref{app:external-inputs}.

\begin{lemma}
\label{lem:shared-rooted-extension}
Consider the template above in either model, and put $Q=\binom{k}{t}$.
Fix $0<\alpha_0<1$ and $c_*>0$. There exist fixed $h_T\ge2MQ$ and
sufficiently small fixed $\varepsilon_T>0$ such that \emph{(T5$^*$)} holds
uniformly for every prefix $P$ of length $\lfloor\alpha_0N\rfloor$
with $(\varepsilon_T,h_T)$-typical leave and
\[
 d_P(x)\ge c_*q^{t-1}\quad(x\in V),\qquad
 d_P(S)=O\bigl(q^{(t-|S|)_+}\bigr)
\]
for every nonempty legal set $S$, with a fixed implicit constant.
\end{lemma}

\begin{proof}
Choose the two root blocks from $P$. Each root lies in
$\Theta(q^{t-1})$ blocks by the point degree bounds. Discard the
$O(q^{t-2})$ blocks through $x$ that contain $y$. For each remaining
choice $E_x$, at most $\sum_{z\in E_x}d_P(\{y,z\})=O(q^{t-2})$
blocks through $y$ meet $E_x$. This leaves $\Theta(q^{2t-2})$
ordered pairs of disjoint root blocks. Each pair admits a fixed
positive number of leaf labellings in the Steiner model. In the
array model the parts determine the labelling uniquely.

The root blocks fix $2k$ positions. Each core block meets their
union in at most $t-1$ points, so no core atom is fully specified.
Apply \cref{lem:sequential-extension} to the $2MQ$ core atoms
with these positions fixed. Since $h_T\ge2MQ$, we may order the
remaining points arbitrarily. The leave density tends to
$1-\alpha_0>0$. For sufficiently small fixed $\varepsilon_T$,
we obtain $\Theta(q^{v-2k})$ extensions uniformly over the root
blocks and their leaf labellings. This gives
$\Theta(q^{2t-2+v-2k})$ labelled candidates. The representation
bound leaves $\Theta(q^A)$ candidates after we retain one per set
of core blocks.

For an exact nonempty overlap $\omega$, let $S$ index its
$s_\omega$ shared roles in the second copy. By
\cref{lem:steiner-rooted-balance}, each of the $O(q^A)$ first
candidates has $O(q^{A-\delta(S)})$ possible partners and
$\delta(S)-s_\omega(k-t)\ge t$. This gives both overlap bounds in
\emph{(T5$^*$)}.
\end{proof}

\subsection{Verifying the hypotheses of Theorem~\ref{thm:random-main}}\label{app:external-inputs}

We first check \emph{(T1)--(T3$^+$)}. Each potential block
contains $Q=\binom kt$ atoms. The number of potential blocks through
one atom and the total number of atoms give \emph{(T1)} with
\begin{equation}\label{eq:oa-scheme-parameters}
 (R,N)=
 \begin{cases}
 \bigl(\binom{n-t}{k-t},\binom nt/\binom kt\bigr) & \text{for Steiner systems},\\
 (q^{k-t},q^t) & \text{for arrays}.
 \end{cases}
\end{equation}
Let $u\ge t+1$ be the size of the union of two distinct atoms.
If the union fits in a potential block, it lies in
$\binom{n-u}{k-u}$ such blocks for Steiner systems and $q^{k-u}$
for arrays. Otherwise it lies in none. This proves \emph{(T2)} with
$\chi=1/2$ for Steiner systems and $\chi=1$ for arrays.

For \emph{(T3$^+$)}, two distinct tested $(t-1)$-sets have a union
of size at least $t$. At most one block of a complete design contains
the union, since any $t$-subset of it determines the block.
A target giving a collision must lie in this block. Thus $s$ tests
give at most $k\binom{s}{2}$ exceptional targets for Steiner systems
and at most $\binom{s}{2}$ for arrays, where the target part is
prescribed.
This gives $\chi_0=1$.

We use Keevash's decomposition theorems~\cite[Theorems~1.5 and~1.7]{KeevashDesignsII}
to verify \emph{(T4)} and to obtain complete designs at density one.

\begin{theorem}
\label{thm:external-completion}
For each fixed $2\le t<k$, there exist
$h_{\mathrm{ext}}\in\mathbb N$ and constants
$\gamma_{\mathrm{ext}},L_{\mathrm{ext}},c_{\mathrm{ext}}>0$ such that
for all sufficiently large $n$, an $n$-vertex $K_k^{(t)}$-divisible
$t$-graph of density $p\ge n^{-\gamma_{\mathrm{ext}}}$ that is
$(c_{\mathrm{ext}}p^{L_{\mathrm{ext}}},h_{\mathrm{ext}})$-typical
has a $K_k^{(t)}$-decomposition.
For the same $t,k$, the corresponding assertion holds for a
$K_k^{(t)}$-balanced partite blowup with $k$ equal parts of
sufficiently large size $q$ and common profile density
$p\ge q^{-\gamma_{\mathrm{ext}}}$. Test typicality separately in each target
part.
\end{theorem}

\begin{proof}
In both theorems of Keevash, take $F=K_k^{(t)}$ on $k$ vertices and set
\[
 H_F=2^{50k^3},\qquad \delta_F=2^{-1000k^5},\qquad
 h_{\mathrm{ext}}=H_F^k,\qquad L_{\mathrm{ext}}=H_F^{30k},\qquad
 \gamma_K=\delta_F/h_{\mathrm{ext}}.
\]
Write $x=n$ for the order in the nonpartite case and $x=q$ for the
part size in the partite case. The nonpartite theorem requires
$p>2x^{-\gamma_K}$. The partite theorem requires $q/H_F\le |V_a|\le q$
and all profile densities to exceed a common $p_0>2x^{-\gamma_K}$.
Our parts have size $q$ and all profile densities equal $p$, so we
take $p_0=p/2$.

For $s\le h_{\mathrm{ext}}$ constraints, both theorems allow a relative
error of at most $sc$ in the common neighbourhood size. The strict
upper bounds on $c$ are $c_0p^{L_{\mathrm{ext}}}$ and
$c_0p_0^{L_{\mathrm{ext}}}$, respectively, where $c_0>0$ depends only
on $k$. Choose
\[
 0<\gamma_{\mathrm{ext}}=\gamma_0<
 \min\{\gamma_K/4,1/(4L_{\mathrm{ext}})\},
 \qquad 0<c_{\mathrm{ext}}<c_0/2^{L_{\mathrm{ext}}+3},
\]
using the smaller of the two values of $c_0$ if they differ.
For $p\ge x^{-\gamma_0}$ and sufficiently large $x$, we have
$p/2>2x^{-\gamma_K}$ and $x^{-1}=o(p^{L_{\mathrm{ext}}})$.

For $s$ constraints in the partite case, \eqref{eq:typed-typicality}
uses the full neighbourhood size $q$ and the density product $p^s$.
In the nonpartite case, replacing $n-O_{h_{\mathrm{ext}},t}(1)$ by
$n$ adds $O(x^{-1})$ to the relative error. In both cases the error
is at most $\eps+O(x^{-1})$, strictly below
$c_0(p/2)^{L_{\mathrm{ext}}}$ whenever $\eps\le c_{\mathrm{ext}}p^{L_{\mathrm{ext}}}$.
\end{proof}

For an integer-admissible leave, \cref{lem:leave-invariants} gives
divisibility for Steiner systems and \eqref{eq:oa-leave-balance}
with a common profile density for arrays. Since $n=kq$ for Steiner
systems, the threshold $p\ge q^{-\gamma_0}$ suffices in both models.
This verifies \emph{(T4)} with $h_0=h_{\mathrm{ext}}$.

We next verify the degree and incidence conditions for complete
designs and the prefix estimates required by
\cref{lem:shared-rooted-extension}.

\begin{lemma}\label{lem:design-common-estimates}
In either model, suppose that a complete design exists. Then every
complete design satisfies \emph{(H1$^+$)} and \emph{(H2)} with
uniform constants. The templates of \cref{sec:shared-template}
satisfy \emph{(T5$^*$)} and the transporter load bounds.
\end{lemma}

\begin{proof}
Let $S$ be a $j$-set with $1\le j\le t$, crossing in the array case.
Each block through $S$ covers $b_j=\binom{k-j}{t-j}$ atoms through
$S$. The full atom set contains $\binom{n-j}{t-j}$ such atoms for
Steiner systems and $b_jq^{t-j}$ for arrays. Write $a(S)$ for this
number. Counting these atoms by their blocks in a complete design $H$
gives
\begin{equation}\label{eq:steiner-codegrees}
 d_H(S)=\frac{a(S)}{b_j}
 =\begin{cases}
 \binom{n-j}{t-j}/\binom{k-j}{t-j} & \text{for Steiner systems},\\
 q^{t-j} & \text{for arrays}.
 \end{cases}
\end{equation}
For $j>t$, any $t$-subset determines at most one block.
In arrays, noncrossing sets have degree zero. These bounds give
\emph{(H1$^+$)} in both models, with $e(H)=qd=N$ and
\begin{align}
 d&=\binom{n-1}{t-1}/\binom{k-1}{t-1}=\Theta(q^{t-1})
       &&\text{for Steiner systems},\label{eq:steiner-D}\\
 d&=q^{t-1} &&\text{for arrays}.\label{eq:oa-parameters}
\end{align}

To verify \emph{(H2)}, let $C$ be the point-block incidence matrix.
The pair degrees give
\begin{align}
 CC^{\mathsf T}&=(d-\lambda_2)I+\lambda_2J,\quad
 \lambda_2=d(k-1)/(n-1) &&\text{for Steiner systems},\label{eq:steiner-incidence}\\
 (CC^{\mathsf T})_{ab}&=
 \begin{cases}
 dI_q & a=b,\\
 (d/q)J_q & a\ne b
 \end{cases}
 &&\text{for arrays}.\label{eq:partite-incidence-matrix}
\end{align}
Write $y\in\mathcal W_{\bm\kappa}$ as $\mu\mathbf1+y_0$, where
$\mu$ is the common part mean. Since $y_0$ sums to zero in each part,
$CC^{\mathsf T}y_0=\lambda y_0$ with $\lambda=d-\lambda_2$ for
Steiner systems and $\lambda=d$ for arrays. In both models
$CC^{\mathsf T}\mathbf1=kd\mathbf1$. The operator
\[
 R_Hy=C^{\mathsf T}\left(\frac{\mu}{kd}\mathbf1+
                           \frac{y_0}{\lambda}\right)
\]
therefore satisfies $CR_Hy=y$. We have $\lambda=(1+o(1))d$ and
$\|y_0\|_\infty\le2\|y\|_\infty$. Each row of $C^{\mathsf T}$ has
sum $k$, so $\|R_Hy\|_\infty=O(\|y\|_\infty/d)$. Since each column
of $C$ lies in $\mathcal W_{\bm\kappa}$, this proves the image equality
as well.

To check the prefix degree bounds, fix $0<\alpha_0<1$ and choose
$c_*>0$ so that $2c_*q^{t-1}\le\alpha_0d$ for large $q$ in both
models. Choose $h_T\ge2MQ$ and $\eps_T>0$ as in
\cref{lem:shared-rooted-extension}, decreasing $\eps_T$ to at most
$\alpha_0/4$ if necessary.
Take any prefix $P$ of length $\lfloor\alpha_0N\rfloor$ with
$(\eps_T,h_T)$-typical leave $G$. Put $\alpha_q=|P|/N$ and
$p=1-\alpha_q$. Since the blocks of the prefix cover disjoint sets
of atoms, we have
\begin{equation}\label{eq:prefix-degree-identity}
 b_jd_P(S)=a(S)-d_G(S)\qquad(1\le j\le t).
\end{equation}
Here $P$ need not be contained in a complete design.
For $j<t$, sum the typicality estimates for a single test over all
$(t-1)$-sets containing $S$ and all legal target parts. Both in the
leave and in the full atom set, each atom through $S$ is counted
$t-j$ times, once for each possible target outside $S$.
Thus $d_G(S)=(1\pm\eps_T)p\,a(S)$ and
\begin{equation}\label{eq:steiner-prefix-lower}
 d_P(S)=(\alpha_q\pm p\eps_T)d_H(S)\qquad(1\le j<t).
\end{equation}
Our choice of constants gives $d_P(x)\ge c_*q^{t-1}$ at every point.
Atom disjointness also bounds $d_P(S)$ by $a(S)/b_j$ for $j\le t$.
For $j>t$, a $t$-subset determines at most one block of $P$.
Hence \cref{lem:shared-rooted-extension} gives
\emph{(T5$^*$)} uniformly over all eligible root pairs.
The transporter load bounds of \cref{subsec:shared-template-parts}
hold in every complete design.
\end{proof}

With the constants in \emph{(T4)} and \emph{(T5$^*$)} fixed, choose
$h,a$ as in \eqref{eq:common-typicality-parameters} and then
$C,\gamma$ as in \cref{thm:dynamic-typicality}. By
\eqref{eq:dynamic-parameter-choice} and the choice of $h$, we have
$h\ge h_{\mathrm{ext}}$, $\gamma<\gamma_0$ and $\lambda>\gamma L_{\mathrm{ext}}$.
At the stopping time, $p_{\mathrm{term}}\ge q^{-\gamma}$, so the ratio
of the terminal error to the threshold in \emph{(T4)} is at most
$c_{\mathrm{ext}}^{-1}q^{-\lambda+\gamma L_{\mathrm{ext}}}=o(1)$.

\subsection{The Proof of Theorem~\ref{thm:intro-steiner}}\label{sec:steiner-application}

\begin{proof}
The full set of $t$-sets is exactly typical at density one and is
$K_k^{(t)}$-divisible by \eqref{eq:design-divisibility-intro}.
Thus \cref{thm:external-completion} gives a complete design for
every sufficiently large admissible $n$.

Take $q=n/k$ and use the template of
\cref{lem:steiner-template-legality}. It is legal and has exponent
at least $t$ by \eqref{eq:oa-template-exponent}.
\Cref{app:external-inputs} gives \emph{(T1)--(T4)}, and
\cref{lem:design-common-estimates} gives the remaining conditions
of \cref{thm:random-main}. Thus with probability $1-o(1)$, $H$
is resolvable and $\log R(H)=qd(\log d-k+o(1))$. Since $qd=nd/k$
and $d$ is given by \eqref{eq:steiner-D}, the result follows.
\end{proof}

For $(t,k)=(2,3)$ we have $d=(n-1)/2$, so with probability $1-o(1)$,
\[
 \log R(H)=\frac{n(n-1)}6\left(\log\frac{n-1}2-3+o(1)\right)
          =\frac{n^2}6\left(\log\frac n2-3+o(1)\right).
\]
This proves \cref{cor:STS}.

The results of Hartman and Ji--Zhu~\cite{HartmanSQS,JiZhuSQS} give
a resolvable Steiner quadruple system for every $n\equiv4,8\pmod{12}$.
Taking $(t,k)=(3,4)$ in \cref{thm:intro-steiner} gives the following
result for a uniformly random system.

\begin{corollary}\label{cor:SQS}
Let $H$ be a uniformly random Steiner quadruple system of order
$n\equiv4,8\pmod{12}$. With probability $1-o(1)$, $H$ is resolvable and
\[
 \log R(H)=\frac{n(n-1)(n-2)}{24}
 \left(\log\frac{(n-1)(n-2)}6-4+o(1)\right).
\]
\end{corollary}

\subsection{The Proof of Theorem~\ref{thm:oa-main}}\label{sec:partite-application}\label{sec:oa}\label{subsec:frozen-transversal}

Recall that the words of an $\operatorname{OA}(q^t,k,q,t)$ form
the edges of a $k$-partite $k$-uniform hypergraph in which every
crossing $t$-set lies in exactly one edge. The results of Wang, Ji,
Li and Liang~\cite{WangJiLiLiang} imply the existence of a resolvable
array with these parameters for all sufficiently large $q$.

\begin{proof}[Proof of Theorem~\ref{thm:oa-main}]
The full set of crossing $t$-sets is exactly typical at density one.
For a crossing set $S$ of size at most $t$, each $t$-set of coordinates
containing its support gives $q^{t-|S|}$ atoms through $S$. This
gives balance, so \cref{thm:external-completion} yields an array for
every sufficiently large $q$. For $k=t+1$, the zero-sum tuples in
$\mathbb Z_q^{t+1}$ give arrays for every positive integer $q$.

Use the colouring in \cref{subsec:shared-template-parts}. The resulting
template is legal and has exponent at least $t$ by
\eqref{eq:oa-template-exponent}. Permuting the colours puts both
roots in any prescribed part. The conditions \emph{(T1)--(T4)}
hold by \cref{app:external-inputs}. Together with
\cref{lem:design-common-estimates}, this allows us to apply
\cref{thm:random-main}. With probability $1-o(1)$,
$H$ satisfies \emph{(H1$^+$)--(H4)}, admits a resolution and has
$\log R(H)=qd(\log d-k+o(1))$. By \eqref{eq:oa-parameters},
$d=q^{t-1}$. Hence each resolution consists of $q^{t-1}$ transversals,
and exponentiating gives \eqref{eq:oa-resolution-count}.
\end{proof}

Each axis-parallel line in $[q]^{t+1}$ fixes $t$ coordinates.
Thus the correspondence between $t$-dimensional Latin hypercubes
and arrays with $k=t+1$ is a bijection preserving both transversals
and the uniform distribution. Substituting $k=t+1$ in
\eqref{eq:oa-resolution-count} proves \cref{cor:Latin}.

We now consider the deletion of a single cell of a Latin square.
We need a resolution in which each factor meets a prescribed
transversal in exactly one edge.

\begin{lemma}\label{lem:frozen-transversal}
Fix the constants in \cref{thm:deterministic-main}. For all sufficiently large $n$, let $H$ be a three-partite three-uniform $n$-regular hypergraph with parts of size $n$, satisfying \emph{(H1$^+$)--(H4)}. For every perfect matching $T\subseteq H$ there is a resolution $M_1,\ldots,M_n$ of $H$ such that $|M_i\cap T|=1$ for every $i$.
\end{lemma}

\begin{proof}
Fix $T$ and put $q=d=n$. The setup may depend on $T$.
Draw the edge reserves only on $H-T$ and exclude $T$ from the
installation. Thus $T\subseteq Q$, and we use the full assignment
operator of $H$.

Deleting $T$ removes at most $n$ edges from each induced hypergraph
and at most one edge through each point. These losses are negligible
on the respective scales $n^2/(\log n)^{O(1)}$ and
$n/(\log n)^{O(1)}$ in \cref{lem:L1,lem:covering-supply}.
In particular, conditional on $v\notin S_i$, the covering count has
mean $p_{\rm cov}(\rho/2)^2(n-1)$ and its dependency degree does
not increase. A relative error of $1/3$ still yields the lower bound
in \cref{lem:covering-supply} for large $n$.

By \cref{lem:transporter-deletion}, at most $(1+2L)n$ transporters
per root pair use an edge of $T$. Discard these before applying
\cref{lem:filtered-transporters,lem:L2}, reducing the fixed supply
constant if necessary. Each anchor or seed loses at most one
choice of edge through its root.

Apply \cref{thm:uniform-reservoir} to $J_\phi=(H-T)[U_\phi]$.
It still has $(1+o(1))u^3n^2$ edges and maximum degree at most
$2u^2n$, so the same seven estimates apply. Conditional only on
the common sets, the protection indicators for the edges of $J_\phi$
have the required probabilities, are mutually independent and are
independent of the ending reservoirs. Intersect the good events as
in \cref{subsec:global-event} and fix the setup before choosing
any assignments.

Balancing the reserves uses their actual degrees, so
\eqref{eq:token-physical-identity} and \eqref{eq:surviving-profile}
still hold. The bounds on $E_0$ and $A$ in \eqref{eq:whole-reserve},
\eqref{eq:installer-size-degree} and \eqref{eq:installer-row-edge-count}
are unchanged. Thus
\cref{lem:local-loss,prop:positive-fractional,lem:sparsified-assignment}
apply to this setup.

We verify that every matching of allowed assignments extends in
this setup, provided it assigns all edges of $T$ and satisfies the
residual conditions of \cref{prop:completion-interface}, namely
\[
 |F_i\cap V_a|=f_i\quad(a\in[3]),\qquad 0\le f_i\le\beta n,\qquad
 \Delta(\mathcal L)\le\beta n,\qquad \sum_i\mathbf1_{F_i}=d_{\mathcal L}.
\]
Let $C$ be the union of the covering matchings. Then
\[
 H_{\rm left}=(E_0\setminus C)\dot\cup\mathcal L\subseteq H-T,
\]
since $E_0$ avoids $T$ and all edges of $T$ have already been assigned.
In \cref{sec:family-balancing}, we move only edges of $E_1$ between
families to balance edge counts and exchange only edges of $E_2$ to
correct degrees. Original reserve labels stay fixed, and each
$E_{4,\phi}$ remains in its original family.
The remaining graph of family $\phi$ therefore lies in $J_\phi$ and
contains $E_{4,\phi}$. The simultaneous reservoir event applies
to these graphs and quotas as in \cref{subsec:global-event}.
The final switches move only installed edges in $A$. All edges of
$P_i$, $C_i$ and $B_i$ stay in row $i$.

To construct such a matching, join each $e\in T$ to the rows $i$
with $e\subseteq X_i$. By \cref{lem:local-loss}, each edge misses
$O(\sqrt\sigma n)$ rows. Each row misses at most
$|V\setminus X_i|=O(\sigma n)$ edges since $T$ is a matching.
The minimum degree on both sides exceeds $n/2$. Hall's theorem
therefore gives an allowed assignment $\mathcal P_0$ with one edge
of $T$ in each row.

Take a sparsification as in \cref{lem:sparsified-assignment} and
restrict it to the vertices left uncovered by $\mathcal P_0$.
The sparsification need not retain the assignments in $\mathcal P_0$.
Each remaining edge vertex loses at most three assignments, since
each of the three points lies on an edge of $T$ in just one row.
Each remaining $(i,v)$ loses at most one assignment for the edge of $T$ through $v$.
By the pair codegree bound, it loses at most $3L$ further assignments
meeting one of the three prescribed points of row $i$. Thus all residual
degrees are $(1\pm 2d_*^{-1/4})d_*$ and codegrees do not increase.
Apply \cref{lem:weighted-residual-completion} with $\alpha=1$ and
$\zeta=2d_*^{-1/4}\le n^{-1/64}$. The resulting matching contains
$\mathcal P_0$ and meets all the residual conditions above.
Its completion keeps every edge of $T$ in its assigned row.
\end{proof}

\begin{corollary}\label{cor:latin-delete-cell}
Let $L$ be a uniformly random Latin square of order $n$. With
probability $1-o(1)$, for every cell $a$ of $L$, the cells of
$L\setminus\{a\}$ can be partitioned into $n+1$ partial transversals
of size $n-1$.
\end{corollary}

\begin{proof}
By the proof of \cref{thm:oa-main}, a uniformly random Latin square
satisfies \emph{(H1$^+$)--(H4)} with probability $1-o(1)$.
Fix such a square and take a resolution given by
\cref{thm:deterministic-main}. For any cell $a$, let $T$ be the
transversal containing $a$ in this resolution.
By \cref{lem:frozen-transversal}, there is a resolution $M_1,\ldots,M_n$
with $T=\{e_1,\ldots,e_n\}$ and $e_i\in M_i$. The sets
\[
 M_1\setminus\{e_1\},\ldots,M_n\setminus\{e_n\},
 \quad T\setminus\{a\}
\]
partition the remaining cells into partial transversals of size
$n-1$. Since $a$ was arbitrary, the same event
\emph{(H1$^+$)--(H4)} suffices for all cells.
\end{proof}

\section{Dirac conditions for regular hypergraphs}\label{sec:dirac-applications}\label{sec:dirac}

In this section we prove \cref{thm:dirac-main,thm:dirac-partite}
and show that the constant $1/2$ is asymptotically sharp in the
nonpartite case and, for $k\ge3$, in the partite case.
All constants and error terms are uniform for fixed $k,\ell,\eps$.
We first show how to construct the transporters and the incidence
right inverse from common links. We then use the $\ell$-sets of
positive degree to find these links.

\subsection{A common-link criterion}\label{subsec:packed-incidence}

A transporter gives a signed edge vector whose image under the
incidence matrix is the difference of the two root indicators.
Averaging over the transporters for each pair of roots gives a
right inverse with small coefficients.

\begin{lemma}
\label{lem:transporter-mean-inverse}
Let $H$ be a $d$-regular profile-$\bm\kappa$ hypergraph with $d>0$
satisfying \emph{(H4)} with constants $c,L$. Then
$\operatorname{im}C_H=\mathcal W_{\bm\kappa}$ and there is a linear right
inverse satisfying
\[
 \|R_Hy\|_\infty\le
 \frac{1+2k(1+2L)/c}{d}\|y\|_\infty.
\]
\end{lemma}
\begin{proof}
For each ordered pair of distinct points $x,z$ in the same part,
let $\tau_{xz}$ be the average of
$\mathbf1_{\mathcal R(T)}-\mathbf1_{\mathcal B(T)}$ over the family
$\mathfrak T(x,z)$ in \emph{(H4)}. Then
$C_H\tau_{xz}=\mathbf1_x-\mathbf1_z$. Write $n_a=\kappa_aq$.

Fix an edge $e$. It occurs at most once as a core edge for each
pair of roots. For $e$ to be a root edge, one of the roots must
lie in $e$. At most $2\kappa_an_a$ ordered pairs in $V_a$ have
this property, and each gives at most $Lq$ root occurrences.
Since every family has at least $cqd$ members,
\begin{equation}\label{eq:transporter-mean-edge-bound}
 \sum_{\substack{x,z\in V_a\\x\ne z}}|\tau_{xz}(e)|
 \le \frac{n_a^2+2\kappa_an_a Lq}{cqd}
 =\frac{\kappa_an_a(1+2L)}{cd}.
\end{equation}
For $y\in\mathcal W_{\bm\kappa}$, let $\mu$ be its common part mean and
set $y_0=y-\mu\mathbf1_V$. The operator
\begin{equation}\label{eq:transporter-mean-inverse}
 R_Hy=\frac\mu d\mathbf1_{E(H)}+
 \sum_a\frac1{n_a}\sum_{\substack{x,z\in V_a\\x\ne z}}y_0(x)\tau_{xz}
\end{equation}
is linear. By regularity, $C_H$ sends the first term to
$\mu\mathbf1_V$. The coordinates of $y_0$ sum to zero on each part,
so $C_H$ sends the summand for that part to the restriction of
$y_0$ to it. Thus $C_HR_Hy=y$. The reverse inclusion for the image
follows since every column of $C_H$ lies in $\mathcal W_{\bm\kappa}$.
Finally, \eqref{eq:transporter-mean-edge-bound}, $|\mu|\le\|y\|_\infty$
and $\|y_0\|_\infty\le2\|y\|_\infty$ give the norm bound.
\end{proof}

For distinct vertices $x,y$ in the same part of a profile-$\bm\kappa$
hypergraph with $k\ge2$, their common link is
$\mathcal L_H(x,y)=\{F\subseteq V\setminus\{x,y\}:
|F|=k-1,\ F\cup\{x\},F\cup\{y\}\in E(H)\}$.
Two large common links through one intermediate vertex supply
the four edges of a transporter. Varying the intermediate vertex
gives a packing large enough for \emph{(H4)}.

\begin{lemma}\label{lem:common-links-criterion}
Fix $c_0,L_0,\rho>0$. Let $H$ be a simple $d$-regular
profile-$\bm\kappa$ hypergraph satisfying \emph{(H1$^+$)} with constants
$c_0,L_0$. For every ordered pair $x\ne y$ in $V_a$, suppose there is a set
\begin{equation}\label{eq:common-link-intermediates}
 Z(x,y)\subseteq V_a\setminus\{x,y\},\qquad |Z(x,y)|\ge\rho q,
\end{equation}
such that, for every $z\in Z(x,y)$,
\begin{equation}\label{eq:two-step-common-link}
 |\mathcal L_H(x,z)|\ge\rho d,
 \qquad |\mathcal L_H(y,z)|\ge\rho d.
\end{equation}
Then, for all sufficiently large $q$, $H$ satisfies \emph{(H2)--(H4)}
with fixed constants. It therefore has a resolution, and
\[
 \log R(H)=qd(\log d-k+o(1)).
\]
All constants and error terms are uniform for the fixed data and
profile.
\end{lemma}
\begin{proof}
Put $K=L_0\max\{1,c_0^{-1}\}$, so $\Delta_2(H)\le Kd/q$.
Fix distinct roots $x,y$ and a point $z\in Z(x,y)$. We seek disjoint sets
$F\in\mathcal L_H(x,z)$ and $G\in\mathcal L_H(y,z)$ with $y\notin F$
and $x\notin G$. The codegree bound leaves at least
$\rho d-Kd/q\ge\rho d/2$ choices of $F$ avoiding $y$. For each
such $F$ it leaves at least $\rho d-kKd/q\ge\rho d/4$ choices of
$G$ avoiding $\{x\}\cup F$. Each triple $(z,F,G)$ gives a transporter
\begin{equation}\label{eq:four-edge-common-transporter}
 \mathcal R=\{\{x\}\cup F,\{z\}\cup G\},\qquad
 \mathcal B=\{\{z\}\cup F,\{y\}\cup G\}.
\end{equation}
The two sides are edge-disjoint matchings with degree difference
$\mathbf1_x-\mathbf1_y$. The two edges through $z$ are the core edges
and cover every internal vertex.

There are at least $\rho^3qd^2/8$ candidates. Whenever we select
one, discard all candidates sharing a core edge with it. For a
given core edge there are at most $2k$ choices for $z$ and the role
of the edge, and then at most $d$ choices for the other core edge
through $z$. Each selection therefore discards at most $4kd$
candidates, so the resulting packing has size at least $\rho^3qd/(32k)$.

Since each internal vertex belongs to a core edge and the cores
are edge-disjoint, each vertex is internal to at most $d$ selected
transporters. For fixed $z$, a root edge determines the corresponding
core edge, so it occurs in at most one selected transporter with
that intermediate vertex. There are at most $kq$ choices for $z$.
This proves \emph{(H3)--(H4)} with $h=\max\{4,2k-1\}$,
$c=\rho^3/(32k)$ and $L\ge k$. By \cref{lem:transporter-mean-inverse}
we obtain \emph{(H2)} after increasing $L$ if necessary. The two
deterministic theorems now apply.
\end{proof}

In a simple hypergraph of fixed profile with $d=\Theta(q^{k-1})$,
comparison with the complete hypergraph of that profile bounds every
$j$-degree by $O_{\bm\kappa}(q^{k-j})$. This proves \emph{(H1$^+$)}
even for $k=2$. To check the link conditions, it suffices that each
root in $V_a$ has a common link of size at least $\xi d$ with at
least $(1/2+\zeta)|V_a|$ other vertices of $V_a$, for fixed
$\xi,\zeta>0$. Indeed, for any two roots the intersection contains
at least $2\zeta|V_a|-2$ vertices other than the roots. This gives
\eqref{eq:common-link-intermediates} and \eqref{eq:two-step-common-link}
for some fixed $\rho>0$.

\subsection{The Proof of Theorems~\ref{thm:dirac-main} and~\ref{thm:dirac-partite}}\label{subsec:proof-dirac}

The next lemma supplies both the density and the common links needed
above, even when some $\ell$-sets lie in no edge.

\begin{lemma}\label{lem:positive-dirac-links}
Suppose that $H$ satisfies the positive-degree hypotheses of one of
\cref{thm:dirac-main,thm:dirac-partite}. Put $s=N$ in the nonpartite
case and $s=n$ in the partite case. There is a constant
$c=c(k,\ell,\eps)>0$ such that
\begin{equation}\label{eq:positive-dirac-density}
 c s^{k-1}\le d\le c^{-1}s^{k-1}.
\end{equation}
Let $U=V(H)$ in the nonpartite case and let $U$ be a part otherwise.
For any distinct $x,y\in U$, there are at least $cs$ vertices
$w\in U\setminus\{x,y\}$ such that
\begin{equation}\label{eq:positive-dirac-common-links}
 |\mathcal L_H(x,w)|,\ |\mathcal L_H(y,w)|\ge cs^{k-1}.
\end{equation}
\end{lemma}

\begin{proof}
Put $p=1/2+\eps$ and $a=1/2+\eps/2$. Let $F=\partial_\ell H$ be the
hypergraph of $\ell$-sets of positive degree. First consider any
$(\ell-1)$-set $A$ contained in an edge of $H$. We claim that at
least $as$ vertices extend $A$ to an edge of $F$, with this bound
holding in each missing part in the partite case.

In the nonpartite case, let $W$ consist of the vertices extending
$A$ to an edge of $F$ and choose $v_0\in W$. The remaining $r=k-\ell$
vertices of each edge containing $A\cup\{v_0\}$ lie in
$W\setminus\{v_0\}$. Thus $\binom{|W|-1}r\ge p\binom{N-\ell}r$.
The ratio of the two binomial coefficients is at most
$(|W|-1)/(N-\ell)$, so $|W|\ge as$ for sufficiently large $N$.

In the partite case, let $W_i$ be the set of extensions in a missing
part $V_i$. Since $\ell<k$, we may choose an edge containing $A$
and a vertex $v_0$ of this edge in a different missing part.
Every completion of $A\cup\{v_0\}$ uses a vertex of $W_i$, so
$pn^{k-\ell}\le |W_i|n^{k-\ell-1}$. This proves the claim.

Write $\mathcal L_F(x)=\{T:|T|=\ell-1,\ x\notin T,\
T\cup\{x\}\in E(F)\}$ and $m_x=|\mathcal L_F(x)|$. Since $d>0$,
we can choose an edge of $F$ through $x$. Order its other $\ell-1$
vertices and replace them in turn, keeping an edge of $F$ after
each replacement. The claim gives at least $as$ choices at each
step, within the original part in the partite case. The final tuple
records every choice, and the underlying set has at most $(\ell-1)!$
orderings. For $\ell=1$ no replacement is needed. In all cases,
\begin{equation}\label{eq:positive-shadow-root-size}
 m_x\ge\frac{(as)^{\ell-1}}{(\ell-1)!}.
\end{equation}
Fix $x\ne y$ in $U$. For each $T\in\mathcal L_F(x)$ and
$T'\in\mathcal L_F(y)$, at least $(2a-1)s-2$ points
$w\in U\setminus\{x,y\}$ extend both $T$ and $T'$ to edges of $F$.
Let $M=\binom{N-\ell}{k-\ell}$ in the nonpartite case and $M=n^{k-\ell}$
in the partite case. The sets of completions of $T\cup\{x\}$ and
$T\cup\{w\}$ each have size at least $pM$. Their union lies among
the $\binom N{k-\ell}=(1+o(1))M$ sets of size $k-\ell$ in the
nonpartite case, or in a common product of size $M$ in the partite
case. Their intersection therefore contains at least $\eps M$
completions. Each extends $T$ to a member of $\mathcal L_H(x,w)$.
The same argument applies to $T'$ and $y$.

For fixed $w$, each resulting pair of link members determines
$T,T'$ up to $\binom{k-1}{\ell-1}^2$ choices. Hence
\eqref{eq:positive-shadow-root-size} gives
\[
 \sum_{w\in U\setminus\{x,y\}}
 |\mathcal L_H(x,w)|\,|\mathcal L_H(y,w)|
 =\Omega(s m_xm_y M^2)=\Omega(s^{2k-1}).
\]
Each factor is at most $d=O(s^{k-1})$. Thus $\Omega(s)$ terms
have order $s^{2k-2}$, and in each of these terms both factors
are $\Omega(s^{k-1})$. This also gives the lower bound on $d$.
\end{proof}

\begin{proof}[Proof of Theorems~\ref{thm:dirac-main} and~\ref{thm:dirac-partite}]
Use profile $(k)$ with $q=N/k$ in the nonpartite case and
$(1,\ldots,1)$ with $q=n$ in the partite case.
\Cref{lem:positive-dirac-links} gives $d=\Theta(q^{k-1})$, hence
\emph{(H1$^+$)} by comparison with the complete hypergraph of the
same profile. It also gives \eqref{eq:common-link-intermediates}
and \eqref{eq:two-step-common-link} with a fixed
$\rho=\rho(k,\ell,\eps)>0$. By \cref{lem:common-links-criterion},
$H$ is resolvable and $\log R(H)=qd(\log d-k+o(1))$. Substituting
$q=N/k$ or $q=n$ and exponentiating gives
\eqref{eq:dirac-count-nonpartite} or \eqref{eq:dirac-count-partite},
respectively.
\end{proof}

\subsection{Sharpness and ordinary minimum \texorpdfstring{$\ell$}{\textell}-degrees}\label{subsec:dirac-sharpness}

The examples below have positive degree on every relevant $\ell$-set,
so they give the same lower bound for both notions of minimum degree.

\begin{proposition}\label{prop:dirac-sharpness}
For every fixed $k\ge2$ and $1\le\ell<k$, there are infinitely many
$N$ divisible by $k$ for which a regular $k$-uniform hypergraph $H$
on $N$ vertices has no resolution and satisfies
\begin{equation}\label{eq:nonpartite-dirac-lower}
 \delta_\ell(H)\ge(1/2-o(1))\binom{N-\ell}{k-\ell}.
\end{equation}
For every fixed $k\ge3$ and $1\le\ell<k$, there are infinitely many
$n$ for which a regular $k$-partite $k$-uniform hypergraph $H$ with $n$
vertices per part has no perfect matching and satisfies
\begin{equation}\label{eq:partite-dirac-lower}
 \delta'_\ell(H)\ge(1/2-o(1))n^{k-\ell}.
\end{equation}
All relevant $\ell$-sets have positive degree. Thus $1/2$ is
asymptotically sharp for ordinary and positive degrees in
\cref{thm:dirac-main}, and in \cref{thm:dirac-partite} for $k\ge3$.
\end{proposition}

\begin{proof}
For nonpartite $k\ge3$, Cheng, Glock and Lane~\cite[Proposition~41]{ChengGlockLane}
give regular hypergraphs of infinitely many admissible orders $N$
with no resolution and $\delta_{k-1}(H)\ge N/2-O_k(\sqrt N)$.
For any $\ell$-set $S$, count pairs consisting of an edge through
$S$ and a $(k-1)$-subset of that edge containing $S$. This gives
\[
 (k-\ell)d_H(S)
 =\sum_{\substack{T\supseteq S\\|T|=k-1}}d_H(T)
 \ge\binom{N-\ell}{k-\ell-1}\delta_{k-1}(H).
\]
Thus $\delta_\ell(H)/\binom{N-\ell}{k-\ell}\ge
\delta_{k-1}(H)/(N-k+1)$, giving \eqref{eq:nonpartite-dirac-lower}.
For $k=2$, two disjoint cliques of the same odd order give a
regular graph of degree $N/2-1$ with no perfect matching.

For the partite construction, take $k\ge3$ and $4\mid n$. Choose
$A_i\subseteq V_i$ of size $n/2$ for $i<k$ and $n/2+1$ for $i=k$.
Keep the crossing edges meeting $A=\bigcup_i A_i$ in an even number
of vertices. A perfect matching would cover an even number of
vertices in $A$, but $|A|=kn/2+1$ is odd.

For a crossing $\ell$-set that leaves at least two parts free,
one free part has exactly half its vertices in $A$. Fixing the
choices in all other free parts leaves exactly half the choices
in this part with the required parity. The degree is therefore
$n^{k-\ell}/2$. In particular, taking $\ell=1$ proves regularity.
Every crossing $(k-1)$-set has degree at least $n/2-1$, which
gives \eqref{eq:partite-dirac-lower}.
\end{proof}

We record the consequences for ordinary minimum degrees discussed
in \cref{subsec:intro-dirac}.

\begin{corollary}\label{cor:cgl-dirac-questions}
For every fixed $k\ge2$ and $1\le\ell<k$,
\eqref{eq:cgl-problem45-answer} holds. Moreover, Conjectures~49
and~50 of Cheng, Glock and Lane~\cite{ChengGlockLane} hold for
every fixed $k\ge2$.
\end{corollary}

\begin{proof}
The ordinary-degree case of \cref{thm:dirac-main} gives the upper
bound for every sufficiently large admissible $N$, and
\cref{prop:dirac-sharpness} gives the lower bound along an infinite
subsequence. Since $\binom{N-\ell}{k-\ell}/\binom{N}{k-\ell}
=1+O_k(N^{-1})$, taking the limsup in $N$ and then letting $\eps$
tend to zero gives \eqref{eq:cgl-problem45-answer} and answers
\cite[Problem~45]{ChengGlockLane}.

The ordinary crossing codegree case of \cref{thm:dirac-partite}
proves \cite[Conjecture~49]{ChengGlockLane}. With $\ell=k-1$, the
ordinary nonpartite codegree bound $(1/2+\eps)N$ implies
\eqref{eq:positive-dirac-nonpartite}. Thus
\eqref{eq:dirac-count-nonpartite} proves
\cite[Conjecture~50]{ChengGlockLane}.
\end{proof}

\begin{remark}\label{rem:dirac-scope}
For $k\ge3$, Cheng, Glock and Lane~\cite[Problem~46]{ChengGlockLane}
ask for the exact value of $\delta(N,k,k-1)$ for all sufficiently
large $N$ divisible by $k$.

For $k=2$, Ferber, Jain and Sudakov~\cite{FerberJainSudakov} proved
the asymptotically sharp lower bound in \cite[Conjecture~50]{ChengGlockLane}.
Every regular bipartite graph has a resolution by repeated
applications of Hall's theorem, so the existence threshold is
zero. For the dense bipartite count via permanent bounds,
see \cite[p.~316]{FerberJainSudakov}.
\end{remark}

\section{Further applications}\label{sec:common-links-applications}\label{sec:short-corollaries}

We apply \cref{lem:common-links-criterion} to quasirandom hypergraphs,
random regular hypergraphs and cyclic triangles in tournaments.
We then consider regular deletions and prescribed factors.

For the first two corollaries, fix a profile $\bm\kappa$ with
$k=\sum_a\kappa_a$ and $|V_a|=\kappa_a q$. Let $\mathcal K_{\bm\kappa}(q)$
be the complete hypergraph of this profile. Put
\begin{equation}\label{eq:complete-profile-size-degree}
 M=\prod_a\binom{\kappa_aq}{\kappa_a},\qquad
 \Delta_*=M/q.
\end{equation}
Here $M$ is the number of edges and $\Delta_*$ is the common degree,
since a vertex in $V_a$ lies in
$\binom{\kappa_aq-1}{\kappa_a-1}
 \prod_{b\ne a}\binom{\kappa_bq}{\kappa_b}=M/q$ edges.

\subsection{Quasirandom hypergraphs}\label{subsec:quasirandom-hypergraphs}

Let $\mathcal F_a$ consist of the $(k-1)$-sets of profile
$\bm\kappa-\mathbf1_a$. For a $d$-regular subhypergraph $H$ of
$\mathcal K_{\bm\kappa}(q)$, put $p_q=d/\Delta_*$. We measure the
discrepancy of the incidences between vertices and sets in
$\mathcal F_a$ by the cut condition
\begin{equation}\label{eq:dense-incidence-cut}
 \max_a\ \max_{\substack{X\subseteq V_a\\
                        \mathcal A\subseteq\mathcal F_a}}
 \left|\sum_{\substack{x\in X,\ F\in\mathcal A\\x\notin F}}
       \bigl(\mathbf1_{\{x\}\cup F\in E(H)}-p_q\bigr)\right|
 =o(q\Delta_*).
\end{equation}

\begin{corollary}
\label{cor:dense-incidence-quasirandom}
Fix $p\in(0,1)$. Let $(H_q)$ be a sequence of simple $d$-regular
profile-$\bm\kappa$ hypergraphs with $d/\Delta_*\to p$ satisfying
\eqref{eq:dense-incidence-cut}. For all sufficiently large $q$, $H=H_q$ has a resolution and
\[
 \log R(H)=qd(\log d-k+o(1)).
\]
\end{corollary}
\begin{proof}
Since $d=\Theta(q^{k-1})$, the dense codegree bound applies. Fix
$u\in V_a$ and take $\mathcal A$ to be the link of $u$, namely
$\{F\in\mathcal F_a:u\notin F,\ \{u\}\cup F\in E(H)\}$. Of its $d$
members, exactly $d_H(u,v)$ contain a given $v\in V_a\setminus\{u\}$.
The contribution of $v$ to the sum in \eqref{eq:dense-incidence-cut}
is therefore $|\mathcal L_H(u,v)|-p_q(d-d_H(u,v))$.
Since $d_H(u,v)=O(d/q)$, each $v$ with $|\mathcal L_H(u,v)|<pd/2$
contributes at most $-pd/8$ for large $q$. Taking $X$ to consist of
these vertices gives $|X|=o(q)$ uniformly in $u$. For any two roots
in $V_a$, at least $|V_a|-o(q)$ vertices have common links of size
at least $pd/2$ with both roots. Now apply
\cref{lem:common-links-criterion}.
\end{proof}

\subsection{Random regular hypergraphs}\label{subsec:random-regular-hypergraphs}

Conditioning the independent edge model on regularity gives the
uniform regular model. We first bound the cost of this conditioning.

\begin{lemma}
\label{lem:profile-regular-conditioning}
For each integer $0\le d\le\Delta_*$, $\mathcal K_{\bm\kappa}(q)$
contains a simple $d$-regular spanning subhypergraph. If $H_m$ is a
uniformly chosen $m$-edge subhypergraph with $m=qd$, then
\begin{equation}\label{eq:uniform-m-regular-lower-bound}
 \Pr(H_m\text{ is }d\text{-regular})\ge(\Delta_*+1)^{-kq}.
\end{equation}
If $H_{p_q}$ retains each legal edge independently with probability
$p_q=d/\Delta_*$, then
\begin{equation}\label{eq:binomial-regular-lower-bound}
 \Pr(H_{p_q}\text{ is }d\text{-regular})
 \ge\bigl((M+1)(\Delta_*+1)^{kq}\bigr)^{-1}
 =\exp[-O_{\bm\kappa}(q\log q)].
\end{equation}
\end{lemma}
\begin{proof}
Write $N_m(\mathbf d)$ for the number of $m$-edge subhypergraphs of
$\mathcal K_{\bm\kappa}(q)$ with degree vector $\mathbf d$. We show
that balancing two degrees in the same part cannot decrease this
number. More precisely, if $x,y$ lie in the same part and
$d_x\ge d_y+2$, then
\begin{equation}\label{eq:degree-vector-smoothing}
 N_m(\mathbf d-\mathbf1_x+\mathbf1_y)\ge N_m(\mathbf d).
\end{equation}
Partition the legal edges into orbits under the transposition
of $x$ and $y$. Fixing the number of chosen edges in each orbit
determines $m$, all degrees outside $\{x,y\}$ and the sum $d_x+d_y$.
Only the $s$ two-element orbits with one chosen edge leave a choice.
Each such orbit contributes one to exactly one of $d_x,d_y$, and
the other orbits together contribute the same amount $b$ to both.
There are $\binom{s}{j}$ choices with $d_x=b+j$ and $d_y=b+s-j$.
Since $2j-s\ge2$, transferring one unit from $d_x$ to $d_y$ gives
$\binom{s}{j-1}\ge\binom{s}{j}$ choices. Summing over the orbit
counts proves \eqref{eq:degree-vector-smoothing}.

The degree sum in $V_a$ is $\kappa_am=\kappa_aqd$. Unless all
degrees there equal $d$, some are above $d$ and some below it.
Balancing such a pair strictly decreases the sum of squared
deviations from $d$. Iteration therefore reaches $d\mathbf1_V$
without decreasing $N_m$. Thus $N_m(d\mathbf1_V)$ is maximal among
the counts for at most $(\Delta_*+1)^{kq}$ degree vectors. This
proves \eqref{eq:uniform-m-regular-lower-bound} and gives existence.

For $0<p_q<1$, the integer $m=p_qM$ is a mode of
$\operatorname{Bin}(M,p_q)$ and has probability at least $1/(M+1)$.
Conditional on this edge count, $H_{p_q}$ has the law of $H_m$.
This proves \eqref{eq:binomial-regular-lower-bound}. At $d=0$ and
$d=\Delta_*$ the model is deterministic.
\end{proof}

\begin{corollary}
\label{cor:uniform-dense-regular-profile}
Fix $k\ge3$, a positive integer profile $\bm\kappa$ of sum $k$, and
$p\in(0,1)$. Let $d=d(q)$ be any integer sequence with
$d/\Delta_*\to p$. A uniformly random simple $d$-regular
profile-$\bm\kappa$ hypergraph $H$ has, with probability
$1-\exp[-\Omega(q^{k-1})]$, a resolution and satisfies
\[
 \log R(H)=qd(\log d-k+o(1)).
\]
This includes the one-part profile.
\end{corollary}
\begin{proof}
In the binomial model with $p_q=d/\Delta_*$, fix distinct
$x,y\in V_a$. There are
$B_a=\binom{\kappa_aq-2}{\kappa_a-1}
\prod_{b\ne a}\binom{\kappa_bq}{\kappa_b}=(1-O(q^{-1}))\Delta_*$
possible members $F$ of their common link. Each requires two
edges, one containing $x$ but not $y$ and the other containing
$y$ but not $x$. Distinct sets $F$ require disjoint pairs of
edges. The common-link size therefore has distribution
$\operatorname{Bin}(B_a,p_q^2)$ with mean $(p+o(1))d$. By
Chernoff's inequality and a union bound over $O(q^2)$ pairs,
every such link has size at least $pd/4$ except with probability
$\exp[-\Omega(q^{k-1})]$.

Every $d$-regular hypergraph has $qd$ edges, so conditioning on
$d$-regularity gives the uniform regular model. By
\cref{lem:profile-regular-conditioning}, the failure probability
increases by a factor of at most $\exp[O_{\bm\kappa}(q\log q)]$.
Since $k\ge3$, it remains at most $\exp[-\Omega(q^{k-1})]$.
The density $d=\Theta(q^{k-1})$ gives the codegree bound, and
on the event above every other vertex of the part can serve as
an intermediate vertex in \cref{lem:common-links-criterion}.
\end{proof}

\begin{remark}\label{rem:uniform-regular-scope}
At $d=\Delta_*$ all possible common-link sets occur, so the same
criterion applies. For fixed $k\ge3$ and fixed $d\ge2$ with
$\log(d!)>\frac{d(k-1)}{k}\log d$, the uniform simple nonpartite
$d$-regular $k$-graph has a resolution with high probability as
$N$ tends to infinity through multiples of $k$. Indeed, by Frieze
and P\'erez-Gim\'enez~\cite[Theorem~1]{FriezePerezGimenez}, this model
is mutually contiguous with the multiset union of $d$ independent
uniform perfect matchings. The union is simple with probability
$1-o(1)$.
\end{remark}

\subsection{Cyclic triangle factors in tournaments}\label{subsec:cyclic-triangle-factors}

Write $e_T(A,B)$ for the number of arcs from $A$ to $B$ in a
tournament $T$, where $A,B\subseteq V(T)$. We use the cut condition
for quasirandomness (see Chung and Graham~\cite{ChungGrahamTournaments})
\begin{equation}\label{eq:tournament-cut-quasirandom}
 \max_{A,B\subseteq V(T)}
 \left|e_T(A,B)-\frac{|A||B|-|A\cap B|}{2}\right|=o(N^2),
 \qquad N=|V(T)|.
\end{equation}
The term $|A\cap B|$ excludes loops. Li and
Molla~\cite{LiMollaCyclic} proved that every sufficiently
large regular tournament of order divisible by three contains a
cyclic triangle factor.

\begin{corollary}
\label{cor:quasirandom-tournament-cyclic-resolution}
Let $T=T_N$ range over regular tournaments with $N\to\infty$, $3\mid N$,
satisfying \eqref{eq:tournament-cut-quasirandom}. Then all cyclic triangles of $T$ can be partitioned into exactly
\[
 d=\frac{N^2-1}{8}
\]
cyclic triangle factors. Let $R_\triangle(T)$ count these unordered
partitions. Then
\[
 \log R_\triangle(T)
 =\frac{N(N^2-1)}{24}
       \left(\log\frac{N^2-1}{8}-3+o(1)\right).
\]
Triangles in different factors may share a tournament arc.
\end{corollary}
\begin{proof}
Let $H$ be the $3$-graph of cyclic triples. Put $q=N/3$ and
$s=(N-1)/2$. For a vertex $v$ the sets $A=N_T^+(v)$ and $B=N_T^-(v)$
both have size $s$. Summing outdegrees over $A$ gives
$s^2=\binom s2+e_T(A,B)$ since no arc goes from $A$ to $v$.
Each arc from $A$ to $B$ gives exactly one cyclic triangle through
$v$, and every such triangle arises this way. Thus $H$ is
$d$-regular with $d=s(s+1)/2$ and satisfies the dense codegree bound.

Write the cut error in \eqref{eq:tournament-cut-quasirandom} as
$\eta_NN^2$ and put $\gamma_N=\sqrt{\eta_N}+N^{-1/2}$. For every
$S\subseteq V(T)$, all but at most $2\eta_NN/\gamma_N$ vertices $z$
satisfy
\begin{equation}\label{eq:tournament-cut-typical-vertex}
 \left|\,|N_T^+(z)\cap S|-\frac{|S|-\mathbf1_{z\in S}}2\right|
 \le\gamma_NN.
\end{equation}
Indeed, for each sign let $X$ consist of the vertices whose
deviations have that sign and absolute value greater than
$\gamma_NN$. Applying the cut bound from $X$ to $S$ gives
$|X|\gamma_NN\le\eta_NN^2$. The bound in
\eqref{eq:tournament-cut-typical-vertex} also holds for incoming arcs
at every nonexceptional vertex since the two counts sum to
$|S|-\mathbf1_{z\in S}$.

Fix $x$ and apply \eqref{eq:tournament-cut-typical-vertex} to
$S=N_T^+(x)$ and $S=N_T^-(x)$. For all but $o(N)$ vertices $z\ne x$,
the two sets $A_{xz}=N_T^+(x)\cap N_T^+(z)$ and
$B_{xz}=N_T^-(x)\cap N_T^-(z)$ both have size $(1/4+o(1))N$.
They are disjoint and avoid $x,z$. Each arc $a\to b$ from
$A_{xz}$ to $B_{xz}$ forms a cyclic triangle with each of $x,z$,
so $\{a,b\}\in\mathcal L_H(x,z)$. Applying the cut bound again gives
$|\mathcal L_H(x,z)|\ge e_T(A_{xz},B_{xz})
=(1/32+o(1))N^2\ge d/8$. The exceptional set has size $o(N)$
uniformly in $x$. Hence for any two roots $x,y$ there are
$N-o(N)$ vertices $z\notin\{x,y\}$ with both
$|\mathcal L_H(x,z)|$ and $|\mathcal L_H(y,z)|$ at least $d/8$.
Apply \cref{lem:common-links-criterion} to obtain the resolution
and count.
\end{proof}

\subsection{Regular deletions and prescribed factors}\label{subsec:regular-resilience}

The load bounds in \emph{(H4)} limit the number of transporters
lost in a regular deletion. Deleting prescribed perfect matchings
will then allow us to extend them to a resolution.

\begin{corollary}\label{cor:regular-resilience}
Fix the framework parameters. There is $\varepsilon>0$ such that
the following holds for all sufficiently large $q$ and every $H$
satisfying \emph{(H1$^+$)--(H4)}. Each spanning regular subhypergraph
$G\subseteq H$ of degree $d'\ge(1-\varepsilon)d$ has a resolution and
\[
 \log R(G)=qd'(\log d'-k+o(1)),
\]
uniformly over $G$. In particular, any $s\le\varepsilon d$ pairwise
edge-disjoint perfect matchings of $H$ lie in a common resolution.
If $F$ is their union, the number of unordered resolutions containing
all $s$ matchings is $R(H-F)$, with the same formula for $d'=d-s$.
\end{corollary}

\begin{proof}
Take $\varepsilon=\min\{1/2,1/(2L),c/[2(1+2L)]\}$.
For $F=H\setminus G$, we have $\Delta(F)\le\varepsilon d$ and
$|F|\le\varepsilon qd$. Apply \eqref{eq:transporter-deletion} with
no forbidden vertices. At least
$cqd-(1+2L)\varepsilon qd\ge(c/2)qd'$ transporters survive for each
root pair. They still satisfy \emph{(H3)} and the bounds on
core and root loads. Each vertex is internal to at most
$Ld\le2Ld'$ of them, giving \emph{(H4)}. Codegrees can only
decrease, so $d'\ge d/2$ gives \emph{(H1$^+$)} with adjusted
constants. The surviving transporters give \emph{(H2)} by
\cref{lem:transporter-mean-inverse}. Both deterministic theorems
therefore apply with constants independent of $F$.

The union $F$ of the $s$ prescribed factors is $s$-regular.
Adjoining these factors to a resolution of $H-F$ gives a bijection
onto the resolutions of $H$ containing all $s$ factors.
\end{proof}

Whenever a random host satisfies \emph{(H1$^+$)--(H4)}, the
corollary holds simultaneously for all admissible deletions and
all prescribed families, even those chosen after observing the
host. For example, a uniformly random Latin square has a Hamilton
transversal with high probability by Gould and
Kelly~\cite[Theorem~1.6]{GouldKelly}. By the proof of
\cref{thm:oa-main}, it also satisfies the four hypotheses with high probability. On
the intersection of these events, we may extend any such transversal
to a resolution.

\subsection*{Declaration of generative AI use}

In September 2026, a series of discussions between the authors and
OpenAI's ChatGPT 6 Pro led to a proof of the conjecture of Ferber and
Kwan~\cite[Conjecture~1.1]{FerberKwan} on the resolvability of random
Steiner triple systems. In further discussions with ChatGPT, the authors
explored other proof strategies and developed the unified approach to
the existence and enumeration of resolutions presented in this paper.

In November 2026, ChatGPT suggested applying these results to problems
posed by Cheng, Glock and Lane~\cite{ChengGlockLane}. Following this
suggestion, the authors developed the applications presented in
\cref{sec:dirac-applications}.

The authors also used Astra 6.2 and Astra 6.3 to help check the proofs
and improve the exposition. The authors have independently verified
all mathematical arguments and results and take full responsibility
for the entire content of this paper.

\end{document}